\documentclass[12pt]{article}

\usepackage{fullpage}
\usepackage[T1]{fontenc}
\usepackage[utf8]{inputenc}
\usepackage{lmodern}
\usepackage{microtype}
\usepackage{amsmath,amssymb,amsfonts,amsthm,mathtools}
\usepackage{enumitem}
\usepackage{tikz-cd}
\usepackage[hidelinks]{hyperref}
\usepackage{cite}

\newcommand{\Zz}{\mathbb{Z}}
\newcommand{\Rr}{\mathbb{R}}
\newcommand{\Id}{\operatorname{Id}}
\newcommand{\norm}[1]{\left\lVert #1\right\rVert}
\newcommand{\abs}[1]{\left|#1\right|}
\DeclareMathOperator{\Lip}{Lip}
\DeclareMathOperator{\dist}{dist}
\DeclareMathOperator{\ran}{ran}
\DeclareMathOperator{\codim}{codim}
\DeclareMathOperator{\Per}{Per}
\newcommand{\Tree}{\operatorname{Tree}}
\newcommand{\Eop}{\mathsf E}
\newcommand{\Rop}{\mathsf R}
\newcommand{\Coh}{\mathcal D}
\newcommand{\Pullop}{T}
\newcommand{\Cz}[1]{C^0(#1)}
\newcommand{\precomp}[1]{\Psi_{#1}}
\newcommand{\AAs}{\mathrm{AA}_{\mathrm s}}
\newcommand{\TCf}{\mathrm{TC}_{\mathrm{full}}}
\newcommand{\GH}{\mathrm{GH}}
\newcommand{\GHlift}{\mathrm{GH}_{\mathrm{lift}}}
\newcommand{\Bne}{\mathscr B_{\mathrm{ne}}}
\newcommand{\Kc}{\mathcal K}
\usepackage{mathrsfs}

\newtheorem{thm}{Theorem}[section]
\newtheorem{lem}[thm]{Lemma}
\newtheorem{prop}[thm]{Proposition}
\newtheorem{corr}[thm]{Corollary}
\theoremstyle{definition}
\newtheorem{defin}[thm]{Definition}
\newtheorem{example}[thm]{Example}
\newtheorem{remark}[thm]{Remark}
\newtheorem*{remark*}{Remark}
\theoremstyle{plain}
\newtheorem{mainthm}{Theorem}

\title{
  \vspace{-60pt}
  Structural Stability of Endomorphisms:\\
Generalized Hyperbolicity Approach}
\author{Sergey Tikhomirov\thanks{Institute of Mathematics and Statistics,
University of S\~ao Paulo (IME--USP), S\~ao Paulo, Brazil.
Corresponding author: sergey.tikhomirov@gmail.com.
ORCID: 0000-0002-0018-2356.}}

\begin{document}

\maketitle

\vspace{-30pt}
\begin{abstract}
We prove that a $C^1$ map of a closed connected smooth manifold
 is $C^1$ structurally stable if and only if it is
nonsingular, satisfies strong Axiom~A and the full transversality
condition.  The necessity of these conditions was established earlier. We prove sufficiency in arbitrary dimension.  This completes
the characterization of structural stability of $C^1$ maps initiated by
Shub (1969), Ma\~n\'e-Pugh (1975) and Przytycki (1976).
The proof is based on a new notion of locally liftable generalized
hyperbolicity for endomorphisms, which requires only inclusions in the
invariance conditions and allows the splitting to be discontinuous.
\end{abstract}


\section{Introduction}
\label{sec:main-theorem}

A celebrated theorem of hyperbolic dynamics states that a
diffeomorphism of a closed smooth manifold is $C^1$ structurally stable if
and only if it satisfies Axiom~A and the strong transversality
condition.  It goes back to the  definition of hyperbolicity by Anosov \cite{Anosov} and Smale \cite{Smale}. 
Palis and
Smale \cite{PalisSmale} formulated this statement as a conjecture. Robbin
\cite{Robbin} and Robinson \cite{Robinson} proved the sufficiency part. Ma\~n\'e \cite{ManeStability} completed the theorem by proving the necessity.
For noninvertible maps the analogous characterization was known in
dimension two \cite{IPR} and remained open in higher dimensions.
The present paper completes it in arbitrary dimension by proving the conjecture formulated in \cite{IPRsurvey,BergerLectures}.

\begin{mainthm}
\label{thm:equivalence}
Let $M$ be a closed connected smooth manifold and let
$f:M\to M$ be a $C^1$ map.  The following are equivalent:
\begin{enumerate}[label=\textup{(\roman*)},leftmargin=10mm]
\item $f$ is $C^1$ structurally stable \textup{(Definition~\ref{def:ss})};
\item $f$ is nonsingular and satisfies the strong Axiom~A and the
full transversality condition
\textup{(Definitions~\ref{def:AA} and~\ref{def:fullTC})}.
\end{enumerate}
If these conditions hold, then $f$ is structurally stable in the
near-identity sense:   there is a constant $M_0$ depending
only on $f$ such that, for every sufficiently $C^1$-close $g$, the
conjugacy~$H$ can be chosen with
$\dist_\infty(H,\Id)\leq M_0\dist_\infty(f,g)$.
\end{mainthm}

The study of the stability of endomorphisms was initiated by Shub
\cite{ShubEndomorphisms}, who proved that expanding maps are
structurally stable, and by Ma\~n\'e and Pugh
\cite{ManePughEndomorphisms} and Przytycki \cite{PrzytyckiAnosov},
who showed that Anosov endomorphisms which are neither expanding nor
invertible are not structurally stable.
In \cite{ManeAxiomA} Ma\~n\'e considered general $C^r$ self-maps and
proved that absolute $C^r$ stability implies strong Axiom~A.  
Having observed that Axiom~A alone does not imply stability,
he wrote:
``What is missing is a property playing the role of the strong
transversality condition in diffeomorphisms theory''
\cite{ManeAxiomA}.  Przytycki \cite{PrzytyckiOmega} obtained
further necessary conditions for structural stability under Axiom~A.

The conjecture that strong Axiom~A and the full transversality condition are
equivalent to structural stability for nonsingular endomorphisms
was posed explicitly in \cite[Problem~30.10]{IPRsurvey} and
\cite[Conjecture~3.15]{BergerLectures}. 
The strong Axiom~A \cite{ManeAxiomA} additionally assumes that $f$ is injective on every nonexpanding basic piece.  For a noninvertible map the unstable space
depends on a prehistory of a point, not only on the
point itself.  The full transversality condition requires that
the unstable spaces of all prehistories of a point and its stable
space are in general position; see Definition~\ref{def:fullTC}.
 
Iglesias, Portela and Rovella proved that $C^1$ structural stability implies nonsingularity, strong Axiom~A and transversality in
arbitrary dimension, and the converse implication in dimension two
\cite{IPR}.
We use the full transversality condition (Definition~\ref{def:fullTC}); under strong Axiom~A it is
equivalent to the condition of \cite{IPR} combined
with Przytycki's necessary condition \cite{PrzytyckiOmega};
see Lemma~\ref{lem:TC-comparison}.  The implication (i)$\rightarrow$(ii) of
Theorem~\ref{thm:equivalence} is a consequence of
 published results
\cite{AMS,IPRnosaddles,PrzytyckiOmega,IPR} (see Section~\ref{sec:necessity}). The new result is the sufficiency of these conditions.

A different notion of structural stability for endomorphisms considers inverse limits of the systems.  Anosov
endomorphisms are structurally stable in this sense \cite{PrzytyckiAnosov}
(see also \cite{QuandtAnosov, QuandtInverseLimit}).
Berger and Rovella \cite{BergerRovella} conjectured that
inverse-limit stability is equivalent to Axiom~A
together with their transversality condition~(T).
Berger and Kocsard \cite{BergerKocsard} proved the
sufficiency of these conditions.
Their conclusion is a conjugacy on the inverse limit;
Theorem~\ref{thm:equivalence} proves a conjugacy on $M$.

Examples of structurally stable endomorphisms are discussed in Subsection~\ref{sec:examples}.

The main technical tool of the paper is the notion of a locally
liftable generalized hyperbolic structure, introduced in
Section~\ref{sec:plan}, which, to the best of the author's knowledge, is a new concept.
The main difference between a generalized hyperbolic structure
(Definition~\ref{def:GH}) and classical hyperbolicity is that in the invariance condition for the splitting $T_xM=E^s_x\oplus E^u_x$,
$x\in M$, we assume only inclusions, not equalities:
$$
 Df(x)E^s_x\subseteq E^s_{f(x)},\qquad
 (Df(x))^{-1}E^u_{f(x)} \subseteq E^u_x .
$$
The inclusions may be strict, and the dimensions of $E^{s, u}_x$ need not be constant along an orbit. Note that this notion implies neither continuity of the splitting nor expansivity.

An important precursor of generalized hyperbolicity is Pilyugin's $(C,\lambda)$-structure for
sequences of linear operators, which characterizes bounded solvability
of inhomogeneous linear equations \cite{PilyuginCL}.
Generalized hyperbolicity for nonlinear diffeomorphisms of Banach
spaces was introduced by the author
\cite{TikhomirovGH,TikhomirovDiscontinuousGH}; on closed manifolds
it is equivalent to Axiom~A and the strong transversality
condition \cite{TikhomirovGH}.
Generalized hyperbolicity for linear operators on Banach spaces was
introduced earlier in \cite{Puj2018,PujAdv}.  For a related notion
on Fr\'echet spaces see \cite{BernPeris}, and for structural stability
properties of linear operators (an analogue of the Grobman--Hartman theorem) see \cite{BernPAMS}.  For related
notions of hyperbolicity for noninvertible nonlinear dynamics in
the context of delay equations see
\cite{LaniWayda,SteinleinWaltherShadowing,SteinleinWalther}.
Definition~\ref{def:GH} extends the nonlinear diffeomorphism notion
to noninvertible maps.

Local liftability (Definition~\ref{def:local-liftability}) requires an
additional compatibility between unstable spaces of the preimages of a point. It encapsulates the difference between transversality conditions for diffeomorphisms and endomorphisms. It allows us to extend the method of Perron sums to inhomogeneous linear equations on preimage trees (Section~\ref{sec:joint-finite-trees}).

We prove that a nonsingular map with a locally
liftable generalized hyperbolic structure is structurally stable in
the near-identity sense (Theorem~\ref{thm:main}). We do not use strong Axiom~A and full transversality in its proof.  The proof has three new features.

The first is the solution of inhomogeneous linear equations on finite preimage trees.
The tree equations extend the inhomogeneous linear equation
along a single orbit
\cite{Maizel,Coppel,Pliss,PilyuginCL,TikhomirovHolder}:
branches with a common image must use the same value of the unknown.
Local liftability allows us to prove the solvability with bounds
independent of the tree depth.

The second is the passage from a discontinuous structure to
continuous solution operators.  This allows us to
solve the cohomological equation for endomorphisms,
\begin{equation}\label{eq:coh-intro}
 v\circ f-Df\,v=w.
\end{equation}
For diffeomorphisms, solvability of this equation on continuous
vector fields is infinitesimal stability
\cite{Robbin,Robinson,ManeInfinitesimal,ManeAS}. For a discussion of endomorphisms, see \cite{BergerLectures}.
The splitting and the right
inverses in (GH-Lift) have no continuity in the point, and we use
them only to solve the tree equation.
In \cite{TikhomirovDiscontinuousGH}, for diffeomorphisms of Banach
spaces, the author used Michael's continuous selection 
\cite{MichaelI, MichaelII} to construct a continuous solution of the cohomological equation.  The key new idea in the present paper is to combine solutions on finite trees with a Lipschitz partition of unity to obtain an approximate solution of \eqref{eq:coh-intro}.  

The third is compatibility of the selected solution operators for
the linear equations on finite trees and for the cohomological equations.
We use the latter operators to construct two semiconjugacies and
normalize their displacement fields in the corresponding ranges.
Generalized hyperbolicity does not imply expansivity, so uniqueness
of semiconjugacies is not available.  
Compatibility allows us to apply a uniqueness argument to show that
the composition of the two semiconjugacies is the identity.
This combines the range normalizations of \cite{TikhomirovGH,TikhomirovDiscontinuousGH} with a compatible choice of approximate solutions.

Sections~\ref{sec:setting} and~\ref{sec:plan} introduce the definitions and the scheme of the proof.
Section~\ref{sec:necessity} proves the necessary conditions.
Section~\ref{sec:hyperbolic-tools} collects geometric and hyperbolic
preliminaries. 
In Section~\ref{sec:ghlift-construction} we construct a
locally liftable generalized hyperbolic structure for maps satisfying strong Axiom~A and the full transversality condition.
In Sections~\ref{sec:joint-finite-trees}--\ref{sec:cancellation-completion}
we prove structural stability for maps admitting a locally liftable generalized hyperbolic structure.

Propositions are results quoted from the literature or short consequences
of such results; lemmas are statements which belong to this
paper.

\section{General setting and main results}
\label{sec:setting}

Let $M$ be a closed connected smooth manifold of dimension $d\geq1$ with a Riemannian metric.
We write $\dist(p,q)$ for the Riemannian distance and $\abs{v}$ for the
norm of a tangent vector.  We fix a smooth embedding of $M$ into some
$\Rr^n$ and define, for $C^1$ maps $f,g:M\to M$,
$$
 \dist_\infty(f,g):=\sup_{x\in M}\dist(f(x),g(x)),\qquad
 \norm{g-f}_{C^1}:=\dist_\infty(f,g)+\sup_{x\in M}\norm{Dg(x)-Df(x)},
$$
where, through the embedding $M\subset\Rr^n$,
$Dg(x)-Df(x):T_xM\to\Rr^n$.  Write $C^1(M,M)$ for the space of
$C^1$ self-maps of $M$.  The induced $C^1$ topology is independent
of the embedding.

We call a $C^1$ map $f:M\to M$ \emph{nonsingular}, or an
\emph{endomorphism} of $M$, if $Df(x):T_xM\to T_{f(x)}M$ is invertible
for every $x\in M$; a general $C^1$ map may have singularities.
The following proposition is a consequence of the covering-space
results \cite[Ch.~4]{LeeSmoothManifolds} and the compactness and
connectedness of $M$.

\begin{prop}
\label{lem:covering}
A nonsingular $C^1$ map $f:M\to M$ is a finite covering map.  Its fibers
$f^{-1}(y)$ all have the same cardinality $q=q(f)\geq1$.  Moreover,
there exists $\delta_f>0$ such that $\dist(x',x'')\geq\delta_f$ for
any two distinct points $x',x''$ with $f(x')=f(x'')$.
\end{prop}

\subsection{Structural stability}
\label{sec:def-ss}

\begin{defin}
\label{def:ss}
A $C^1$ map $f:M\to M$ is \emph{$C^1$ structurally stable} if there is
a neighborhood $\mathcal U$ of $f$ in $C^1(M,M)$ such that every
$g\in\mathcal U$ admits a homeomorphism $H:M\to M$ with
$g\circ H=H\circ f$.  
We call $f$ structurally stable \emph{in the
near-identity sense} if, moreover, for every $\varepsilon>0$ the
neighborhood $\mathcal U$ can be chosen so that $H$ can be taken with
$\dist_\infty(H,\Id)<\varepsilon$.
\end{defin}

\subsection{Strong Axiom A}
\label{sec:def-AA}

Let $f$ be a nonsingular $C^1$ map.  The nonwandering set $\Omega(f)$
consists of the points $x$ such that every neighborhood $U$ of $x$
satisfies $f^n(U)\cap U\neq\emptyset$ for some $n\geq1$, and
$\Per(f)$ is the set of periodic points.  A \emph{prehistory} of a
point $x$ is a sequence
\[
 \beta=(\ldots,x_{-2},x_{-1},x_0),\quad x_0=x,\quad
 f(x_{-n-1})=x_{-n},\qquad n \geq 0.
\]
A point has, in general, uncountably many prehistories.  

A set $\Lambda\subset M$ is called \emph{invariant} if
$f(\Lambda)=\Lambda$.  Invariance allows points of $\Lambda$ to have
preimages outside $\Lambda$.
We use the quotient formulation of hyperbolicity from
\cite{BergerKocsard}, with exponential estimates in the
fixed Riemannian metric.  When $\Lambda=M$, this corresponds to the
notion of a \emph{weakly Anosov endomorphism} used by Ma\~n\'e and Pugh
\cite{ManePughEndomorphisms}.

\begin{defin}
\label{def:hyperbolic}
A compact invariant set $\Lambda\subset M$ is
\emph{hyperbolic} if there are a continuous subbundle
$\mathcal E^s\subset TM|_\Lambda$ and constants $C\geq1$, $0<\lambda<1$ such
that $Df(x)\mathcal E^s_x=\mathcal E^s_{f(x)}$ and, for all $x\in\Lambda$, $n\geq1$ and
$v\in T_xM$,
\[
 \abs{Df^n(x)v}\leq C\lambda^n\abs v, \quad v\in \mathcal E^s_x;
\]
\[
 \dist\bigl(Df^n(x)v,\mathcal E^s_{f^n(x)}\bigr)\geq
 C^{-1}\lambda^{-n}\dist(v,\mathcal E^s_x), \quad v \in T_xM.
\]
The set is \emph{expanding} if $\mathcal E^s=0$.
\end{defin}

\begin{defin}
\label{def:axiom-A}
A nonsingular $C^1$ map $f$ satisfies \emph{Axiom~A} if
\begin{enumerate}[label=\textup{(AA\arabic*)},leftmargin=12mm]
\item $\Omega(f)$ is a hyperbolic set;
\item periodic points are dense in $\Omega(f)$: $\overline{\Per(f)}=\Omega(f)$.
\end{enumerate}
\end{defin}

Under Axiom~A, the nonwandering set is a finite disjoint union
$
 \Omega(f)=\Lambda_1\sqcup\cdots\sqcup\Lambda_m
$
of compact invariant sets on which $f$ is topologically transitive,
called \emph{basic pieces} \cite{PrzytyckiAnosov, PrzytyckiOmega}.  The dimension
$s_i:=\dim \mathcal E^s|_{\Lambda_i}$ is the \emph{stable index} of
$\Lambda_i$; the piece is \emph{expanding} if $s_i=0$, in accordance
with Definition~\ref{def:hyperbolic}, and \emph{nonexpanding} if
$s_i\geq1$.
A basic piece $\Lambda$ is \emph{attracting} if it has an open
neighborhood $V$ with $f(\overline V)\subset V$ and
$\bigcap_{n\geq0}f^n(V)=\Lambda$; a basic piece which is neither
attracting nor expanding is of \emph{saddle type}.
If $s_i=d$, then $\Lambda_i$ is an attracting periodic orbit, a
\emph{periodic sink}.
However, an attracting basic piece may have positive unstable
dimension, with the unstable directions lying ``inside'' the basic
piece, so attraction does not imply $s_i=d$.

The following stronger condition goes back to Ma\~n\'e
\cite{ManeAxiomA}, who used the name Axiom~A.
We use the formulation in terms of basic pieces of
\cite{IPR}.

\begin{defin}
\label{def:AA}
A nonsingular $C^1$ map $f$ satisfies the \emph{strong Axiom~A},
denoted $\AAs$, if it satisfies Axiom~A and the following additional
condition:
\begin{enumerate}[label=\textup{(AA\arabic*)},start=3,leftmargin=12mm]
\item every basic piece is expanding, or the restriction of $f$ to it
is injective.
\end{enumerate}
\end{defin}

Berger~\cite{BergerLectures} calls this condition
Axiom~A in the sense of Przytycki.
Przytycki \cite{PrzytyckiOmega} proved that condition~(AA3) is necessary
for the $\Omega$-stability of a map satisfying Axiom~A.

Under $\AAs$, the restriction of $f$ to a nonexpanding basic piece
$\Lambda_i$ is a continuous bijection of a compact space, by
invariance and (AA3), hence a homeomorphism.  Every $x\in\Lambda_i$
therefore has exactly one prehistory contained in $\Lambda_i$, called
its \emph{native prehistory}.

The following is a consequence of \cite{BergerKocsard,BergerRovella}.

\begin{prop}
\label{prop:basic-piece-splitting}
Let $f$ be a nonsingular $C^1$ map satisfying strong Axiom~A
with hyperbolicity constant  $\lambda\in(0, 1)$.
Then every basic piece $\Lambda_i$ admits a continuous $Df$-invariant
splitting
\[
 TM|_{\Lambda_i}=\mathcal E^s\oplus\mathcal E^u,
 \quad Df(x)\mathcal E^u_x=\mathcal E^u_{f(x)},
 \qquad x\in\Lambda_i,
\]
and there is a constant $C_u\geq1$ such that, for every basic piece
$\Lambda_i$, 
\[
 \abs{Df^n(x)v}\geq C_u^{-1}\lambda^{-n}\abs v, \qquad x \in \Lambda_i, v \in \mathcal E^u_x, n \geq 1.
\]
On an expanding piece, $\mathcal E^u_x=T_xM$.  On a nonexpanding
piece the unstable bundle is unique.
\end{prop}

\subsection{Full transversality}
\label{sec:def-TC}

Throughout this subsection, we assume that a nonsingular $C^1$
map $f$ satisfies $\AAs$.

\begin{defin}
\label{def:stable-sets}
For $p\in\Omega(f)$, the \emph{stable set} of $p$ is
\[
 W^s(p):=\{x\in M:\dist(f^n(x),f^n(p))\longrightarrow0
 \text{ as }n\to\infty\}.
\]
\end{defin}

\begin{defin}
\label{def:local-unstable}
Let $\Lambda_i$ be a nonexpanding basic piece, $p\in\Lambda_i$ and
$\varepsilon>0$.  Let $\beta_p=(p_{-n})_{n\geq0}$ be the native
prehistory of $p$, with $p_0=p$, and define the \emph{local unstable
set} of $p$ by
\[
 W^u_\varepsilon(p):=
 \left\{z_0\in M:\begin{array}{l}
 \text{there is a prehistory }(z_{-n})_{n\geq0}\text{ of }z_0,\\
 \dist(z_{-n},p_{-n})<\varepsilon\quad\text{for every }n\geq0
 \end{array}\right\}.
\]
The points $z_{-n}$ need not lie in $\Lambda_i$.
\end{defin}

The following fact is the local unstable manifold theorem for
hyperbolic sets of endomorphisms~\cite{PrzytyckiAnosov,HPS}.

\begin{prop}
\label{prop:local-unstable}
There is $\varepsilon_0>0$ with the following property.  If
$\Lambda_i$ is nonexpanding, $p\in\Lambda_i$ and
$0<\varepsilon\leq\varepsilon_0$, then $W^u_\varepsilon(p)$ is a $C^1$
embedded disc of dimension $d-s_i$, tangent to $\mathcal E^u_p$ at
$p$.
\end{prop}
  
We fix $\varepsilon:=\varepsilon_0$, common to all nonexpanding basic
pieces, and call $W^u_\varepsilon(p)$ the \emph{local unstable
manifold} of $p$; this value of $\varepsilon$ is used throughout.

For $p\in\Lambda_i$, each path component of the stable set $W^s(p)$ is an
injectively immersed $C^1$ manifold of dimension $s_i$ \cite{IPR}.
There may be infinitely many such components.  Every $x\in M$ belongs to
$W^s(p)$ for some $p\in\Omega(f)$
\cite{GrinesKurenkov, PrzytyckiAnosov, PrzytyckiOmega}.
Although $p$ need not be unique, the stable set containing $x$ is
unique.  Indeed, if $x\in W^s(p)\cap W^s(q)$, then $\dist(f^n(p),f^n(q))\to0$, and hence $W^s(p)=W^s(q)$.
Thus
\[
 \mathcal E^s_x:=T_xW^s(p),\qquad x\in W^s(p),\quad p\in\Omega(f),
\]
is well defined.  This family agrees with the hyperbolic stable
bundle on $\Omega(f)$.

We use the following property of Axiom~A
endomorphisms \cite{PrzytyckiAnosov}
(see also \cite{BergerRovella, GrinesKurenkov}).

\begin{prop}
\label{prop:backward-asymptotics}
For Axiom~A endomorphisms, every prehistory
$\beta=(x_{-n})_{n\geq0}$ of $x$ is \emph{backward asymptotic} to a
unique basic piece $\Lambda_i$, meaning that
$\dist(x_{-n},\Lambda_i)\to0$ as $n\to\infty$.
Different prehistories of one point may be backward asymptotic to
different basic pieces.
Under strong Axiom~A, if $\Lambda_i$ is nonexpanding, then for
sufficiently large $N$ one
can choose $p\in\Lambda_i$ with $x_{-N}\in W^u_\varepsilon(p)$ such
that the prehistory of $x_{-N}$ in
Definition~\ref{def:local-unstable} is precisely the tail
$(x_{-N-n})_{n\geq0}$ of $\beta$.
\end{prop}

\begin{defin}
\label{def:unstable-spaces}
The \emph{unstable space} of a prehistory $\beta$ of $x$ is the
subspace of $T_xM$ defined by
\[
 \mathcal E^u_\beta(x):=
 \begin{cases}
 Df^N(x_{-N})\bigl(T_{x_{-N}}W^u_\varepsilon(p)\bigr),
   & \text{if }\Lambda_i\text{ is nonexpanding},\\
 T_xM,
   & \text{if }\Lambda_i\text{ is expanding},
 \end{cases}
\]
where $\Lambda_i$ is the basic piece to which $\beta$ is backward
asymptotic, $W^u_\varepsilon(p)$ is the disc of
Proposition~\ref{prop:local-unstable}, and $N$ and $p$ in the
nonexpanding case are chosen as in
Proposition~\ref{prop:backward-asymptotics}.
\end{defin}

In the nonexpanding case, nonsingularity of $f$ implies that $f^N$
sends a sufficiently small neighborhood of $x_{-N}$ in
$W^u_\varepsilon(p)$ to a local unstable branch through $x$
corresponding to $\beta$.

The uniqueness of local unstable manifolds along a fixed
prehistory implies the following well-definedness property
\cite{PrzytyckiAnosov}.

\begin{prop}
\label{prop:unstable-well-defined}
Let $\beta$ be a prehistory of $x$ backward asymptotic to
$\Lambda_i$.  The space $\mathcal E^u_\beta(x)$ is independent of the
admissible choices of $N$ and $p$, and of the sufficiently small
value of $\varepsilon$; decreasing $\varepsilon$ may require
increasing $N$.  In the nonexpanding case
it is tangent at $x$ to the local unstable branch corresponding to
$\beta$ and has dimension $d-s_i$.
If $\beta$ is contained in a basic piece $\Lambda_i$, then
$\mathcal E^u_\beta(x)=\mathcal E^u_x$, where $\mathcal E^u_x$ is
the space given by Proposition~\ref{prop:basic-piece-splitting}.
On a nonexpanding piece, $\beta$ is the native prehistory of $x$.
\end{prop}

We use the following description of the stable and unstable spaces \cite{PrzytyckiAnosov, BergerKocsard}.

\begin{prop}
\label{prop:bounded-iterates}
For every $x\in M$, the space $\mathcal E^s_x$ consists of the vectors
$v\in T_xM$ whose forward iterates $Df^n(x)v$, $n\geq0$, are bounded.
For every prehistory $\beta=(x_{-n})_{n\geq0}$ of $x$, the space
$\mathcal E^u_\beta(x)$ consists of the vectors $v\in T_xM$ whose
backward iterates $(Df^n(x_{-n}))^{-1}v$, $n\geq0$, are bounded.
\end{prop}

The following condition is a version of the strong transversality
condition of Iglesias, Portela and Rovella \cite{IPRsurvey,IPR}.\footnote{In
item~2 of Definition~30.4 of \cite{IPRsurvey} the sum is printed as $\oplus$.}
The detailed comparison is in Lemma~\ref{lem:TC-comparison}.
For a formulation through multi-transversality of stable and unstable
manifolds, see \cite{BergerLectures}.

\begin{defin}
\label{def:fullTC}
Let $f$ satisfy $\AAs$.  For $x\in M$ let $\mathscr B(x)$ be the set
of all prehistories of~$x$. The map $f$ satisfies the \emph{full transversality
condition} $\TCf$ if, for every $x\in M$ and every finite family
$\mathcal F\subset\mathscr B(x)$ of pairwise distinct prehistories, the following holds:
\begin{align}
 \codim\bigcap_{\beta\in\mathcal F}\mathcal E^u_\beta(x)
 &=\sum_{\beta\in\mathcal F}\codim \mathcal E^u_\beta(x),
 \tag{TC1}\label{eq:TC1}\\
 \mathcal E^s_x+\bigcap_{\beta\in\mathcal F}\mathcal E^u_\beta(x)&=T_xM .
 \tag{TC2}\label{eq:TC2}
\end{align}
\end{defin}

The family is indexed by prehistories: two different prehistories
with the same unstable space are two entries.  If $\beta$ is backward
asymptotic to an expanding piece, then
$\mathcal E^u_\beta(x)=T_xM$ and
$\codim\mathcal E^u_\beta(x)=0$, so it imposes no restriction in
\eqref{eq:TC1} or \eqref{eq:TC2}.  If $\beta$ is backward asymptotic
to a nonexpanding piece $\Lambda_i$, then
$\codim\mathcal E^u_\beta(x)=s_i\geq1$.
In particular, \eqref{eq:TC1} implies that two distinct prehistories
in $\mathscr B(x)$ with the same unstable space must both be backward
asymptotic to expanding basic pieces.
Let $\Bne(x)\subset\mathscr B(x)$ be the set of prehistories
backward asymptotic to nonexpanding basic pieces.  Under $\TCf$,
this set is finite and satisfies
$
 \#\Bne(x)\leq\dim\mathcal E^s_x\leq d.
$
Indeed, for every finite family $\mathcal F\subset\Bne(x)$,
\begin{equation}
\label{eq:prehistory-count}
 \#\mathcal F
 \leq\sum_{\beta\in\mathcal F}\codim\mathcal E^u_\beta(x)
 =\codim\bigcap_{\beta\in\mathcal F}\mathcal E^u_\beta(x)
 \leq\dim\mathcal E^s_x,
\end{equation}
where the equality is \eqref{eq:TC1} and the last inequality follows
from \eqref{eq:TC2}.  Since this bound holds for every finite
subfamily, it also bounds the cardinality of $\Bne(x)$.

For a prehistory $\beta$ of a point $y$ and $h\geq0$, let $\beta^{+h}$
be the prehistory of $f^h(y)$ obtained by appending
$f(y),\ldots,f^h(y)$ to $\beta$, and for a set $\mathcal F$
of prehistories of $y$ let
$\mathcal F^{+h}:=\{\beta^{+h}:\beta\in\mathcal F\}$.
The map
$\beta\mapsto\beta^{+h}$ is injective, and $\beta^{+h}\in\Bne(f^h(y))$ if
and only if $\beta\in\Bne(y)$, since the two prehistories have the
same tail.  Definition~\ref{def:unstable-spaces} and
Proposition~\ref{prop:unstable-well-defined} imply
\begin{equation}
\label{eq:transport-h}
 \mathcal E^u_{\beta^{+h}}(f^h(y))=Df^h(y)\,\mathcal E^u_\beta(y),
 \qquad\beta\in\mathscr B(y) .
\end{equation}
Indeed, for $\beta\in\Bne(y)$ we can choose for $\beta^{+h}$ the same
point $p$ and $N+h$ in place of $N$; for $\beta\notin\Bne(y)$ both sides
are the whole tangent space.

\subsection{Examples and obstructions}
\label{sec:examples}

Expanding maps are $C^1$ structurally stable \cite{ShubEndomorphisms},
and $\TCf$ is automatic because all unstable spaces are the full
tangent spaces.
For an extension of Shub's theorem to a neighborhood of a compact
expanding set $K$ satisfying $f^{-1}(K)=K$, see Berger~\cite{BergerLaminations}.
Nonexpanding circle examples were studied in
\cite{NiteckiCircle,JakobsonCircle}; a circle example is discussed in
Subsection~\ref{sec:circle-example}.

Ordinary Axiom~A does not suffice: consider the endomorphism of
$\mathbb T^2=\Rr^2/\Zz^2$ induced by the matrix
$
 \begin{pmatrix}3&1\\1&1\end{pmatrix}.
$
Its eigenvalues are $2-\sqrt2$ and $2+\sqrt2$, and its degree is two.
The whole torus is a hyperbolic basic piece, but it is neither
expanding nor injective.  Hence condition~(AA3) fails.

The noninvertible $DA$-endomorphisms of Grines, Zhuzhoma and Kurenkov
\cite{GrinesZhuzhomaKurenkovDA} have strictly invariant contracting
repellers which fail (AA3): the stable direction is nontrivial and
every point has multiple preimages within the repeller.
For related constructions and structure results on basic sets,
attractors and repellers, see
\cite{GrinesKurenkovSurfaces,GrinesKurenkov,GrinesZhuzhomaCantor,GrinesMintsRepellers,IPRXattractors}.

On $\mathbb T^2$, noninvertible, nonexpanding $C^1$ structurally
stable maps include Przytycki's example \cite{PrzytyckiOmega,IPR}
and maps homotopic to expanding maps \cite{IPRXtorus}.
In Przytycki's structurally stable example, unstable manifolds of
saddle-type pieces intersect transversally in the basin of a sink
\cite{IPR}.
In \cite{PrzytyckiOmega}
 Przytycki constructed a modification of this example which is not structurally stable: the unstable set of a nonexpanding basic piece meets another basic piece.

In dimensions greater than two, Iglesias, Portela and Rovella
\cite{IPRnosaddles} constructed noninvertible, nonexpanding
$C^1$ structurally stable maps whose basic pieces are all expanding
or attracting.
These include examples on $S^1\times S^q$, $q\geq2$, with a solenoid
attractor.
The phrase \emph{without saddles} refers to the types of basic pieces:
the solenoid attractor still has both stable and unstable directions.

Theorem~\ref{thm:equivalence} concerns the $C^1$ topology.  For
perturbations of higher regularity, structural stability does not
imply nonsingularity: Iglesias, Portela and Rovella
\cite{IPRpolynomials} constructed $C^3$ structurally stable maps of
the Riemann sphere with critical points, and Berger
\cite{BergerAttractorRepellor} obtained sufficient conditions for
$C^\infty$ structural stability of attractor-repellor maps with
singularities.

\section{Locally liftable generalized hyperbolic structures}
\label{sec:plan}

The proof of Theorem~\ref{thm:equivalence} passes through one
intermediate property: a locally liftable
generalized hyperbolic structure, defined in this section.
Subsection~\ref{sec:circle-example} illustrates the structure on a
circle map.  Subsection~\ref{sec:implications} states the three
implications which compose the proof.

For the definitions and examples preceding
Subsection~\ref{sec:implications}, let $f:M\to M$ be a nonsingular
$C^1$ map.  Strong Axiom~A and full transversality are not assumed.

\begin{defin}
\label{def:GH}
A \emph{generalized hyperbolic structure} for $f$ is a family of
subspaces $E^s_x,E^u_x\subset T_xM$, $x\in M$, together with constants
$C\geq1$, $\lambda\in(0,1)$, such that, for every $x\in M$,
\begin{enumerate}[label=\textup{(GH\arabic*)},leftmargin=12mm]
\item \textbf{Splitting:} $T_xM=E^s_x\oplus E^u_x$, and the projections
$P_x$ onto $E^s_x$ along $E^u_x$ and $Q_x:=\Id-P_x$ onto $E^u_x$ along
$E^s_x$ satisfy $\norm{P_x},\norm{Q_x}\leq C$;
\item \textbf{Inclusions:} $Df(x)E^s_x\subset E^s_{f(x)}$ and
$(Df(x))^{-1}E^u_{f(x)}\subset E^u_x$;
\item \textbf{Exponential estimates:} for every $n\geq1$,
\[
 \norm{Df^n(x)|_{E^s_x}}\leq C\lambda^n,
 \qquad
 \norm{(Df^n(x))^{-1}|_{E^u_{f^n(x)}}}\leq C\lambda^n .
\]
\end{enumerate}
We say that $f$ is \emph{generalized hyperbolic}, or satisfies $\GH$,
if it has a generalized hyperbolic structure.
\end{defin}

The inclusions in (GH2) may be strict: in that case the dimension of $E^s_x$ may
increase along an orbit, and the dimension of $E^u_x$ decreases. No continuous or measurable dependence of $E^{s, u}_x$ is assumed or follows from the definition.
The spaces $E^s_x,E^u_x$ of a generalized hyperbolic structure should not
be confused with the geometric tangent spaces $\mathcal E^s_x$ and
$\mathcal E^u_\beta(x)$.

For diffeomorphisms, Definition~\ref{def:GH} is analogous to the notion
considered in \cite{TikhomirovGH,TikhomirovDiscontinuousGH}.
The restriction of a generalized hyperbolic structure to a full orbit
$(x_n)_{n\in\mathbb Z}$ is equivalent to a $(C,\lambda)$-structure for the sequence $A_n=Df(x_n)$ in the sense of \cite{PilyuginCL}.
In Definition~\ref{def:GH} we assign a single splitting to each point of $M$, shared by all full orbits through it.
For diffeomorphisms, a related structure of the compatible families of stable and unstable subbundles was constructed in \cite{Robbin, Robinson, Carvalho}.  
For a similar construction for a linear cocycle over the inverse limit of an endomorphism see \cite{BergerKocsard}.

For an endomorphism, the equations on distinct incoming branches
also involve the same unknown at their common image.
Local liftability, defined below, addresses this issue in terms of a quantitative notion of general position.
For general position of finite families of subspaces, see
\cite{GolubitskyGuillemin}; for related approaches to quantitative
transversality, see
\cite{IoffeMetricRegularity}.

\begin{defin}
\label{def:general-position}
Let $(U_l)_{l=1}^n$ be a finite family of subspaces of a
finite-dimensional Euclidean space $V$.  Consider the quotient map
\begin{equation}
\label{eq:Theta}
 \Theta=\Theta_{U_1,\ldots,U_n}:V\longrightarrow\prod_{l=1}^nV/U_l,
 \qquad \Theta(t):=(t+U_l)_{l=1}^n .
\end{equation}
Each factor carries the quotient norm
$\abs{t+U_l}=\inf_{u\in U_l}\abs{t-u}$, and the product carries the
maximum norm. We say that $(U_l)_{l=1}^n$ is
\begin{itemize}
\item \emph{transverse with constant
$\sigma>0$}, or \emph{in general position with constant $\sigma$},
if $\Theta$ has a linear right inverse $R$ with
$
 \Theta R=\Id$, satisfying $\norm R\leq\frac1\sigma .
$
\item \emph{in general position} if
$
 \codim\bigcap_{l=1}^nU_l=\sum_{l=1}^n\codim U_l
$
with codimensions taken in~$V$.
\end{itemize}
\end{defin}

General position is equivalent to transversality
with some constant.
The properties of this notion used in the present paper are stated in
Subsection~\ref{sec:general-position}.

\begin{defin}
\label{def:local-liftability}
Let $(E^s_x,E^u_x)$ be a generalized hyperbolic structure for
$f$ with constants $C$ and $\lambda$.  For $x\in M$ define the
\emph{control space}
\[
 \Kc_x:=E^s_{f(x)}\cap Df(x)E^u_x\subset E^s_{f(x)} .
\]
Note that $\Kc_x$ is a subspace of the stable space at the image point
$f(x)$, not at $x$.
We call the structure \emph{locally liftable} if the following
condition holds.
\begin{enumerate}[label=\textup{(GH-Lift)},leftmargin=22mm]
\item For every $y\in M$, the family
$(\Kc_x)_{x\in f^{-1}(y)}$ is transverse in $E^s_y$ with constant
$1/C$.
\end{enumerate}
Equivalently, for every $y\in M$, the quotient map
\begin{equation}
\label{eq:star-map}
 \Upsilon_y:E^s_y\longrightarrow
 \prod_{x\in f^{-1}(y)}E^s_y/\Kc_x,
 \qquad
 \Upsilon_y(s):=\bigl(s+\Kc_x\bigr)_{x\in f^{-1}(y)},
\end{equation}
admits a linear right inverse $\Sigma_y$ satisfying
$
 \Upsilon_y\Sigma_y=\Id$, and $\norm{\Sigma_y}\leq C.
$
Whenever (GH-Lift) holds, we fix such a right inverse for
each $y$.  No continuous or measurable dependence of $\Sigma_y$ on $y$ is assumed or implied by the definition.

We say that $f$ satisfies $\GHlift$ if it has a locally
liftable generalized hyperbolic structure.
Enlarging $C$ preserves (GH1)--(GH3), so requiring the same constant
in (GH-Lift) does not impose an additional restriction.
\end{defin}

\begin{example}
\label{ex:lift}
Let $y\in M$ have exactly two preimages $x_1,x_2$.

If $\dim E^s_y=1$ and $\Kc_{x_1}=\Kc_{x_2}=0$, then
$\Upsilon_y(s)=(s,s)$ is not onto, so (GH-Lift) fails.

If $\dim E^s_y=2$ and $\Kc_{x_1},\Kc_{x_2}$ are different lines with angle $\alpha\in(0,\pi/2]$, then
$\Upsilon_y$ is invertible and
$\norm{\Sigma_y}=\norm{\Upsilon_y^{-1}}
=\frac{1}{\sin(\alpha/2)}\to\infty$ as $\alpha\to0$.
A uniform positive lower bound on these angles provides the
uniform bound on right inverses required by (GH-Lift).
\end{example}

Since $\ker\Upsilon_y=\bigcap_{x\in f^{-1}(y)}\Kc_x$, the map
$\Upsilon_y$ is onto if and only if
\begin{equation}
\label{eq:lift-codim}
 \sum_{x\in f^{-1}(y)}\codim\Kc_x
 =\codim\bigcap_{x\in f^{-1}(y)}\Kc_x,
\end{equation}
where the codimensions are taken in $E^s_y$.
This equality means that the family $(\Kc_x)_{x\in f^{-1}(y)}$ is in
general position; (GH-Lift) additionally requires a uniform bound on the right
inverses as $y$ varies.
Denote
$U_x:=Df(x)E^u_x$ for $x\in f^{-1}(y)$.  By (GH2),
$E^u_y\subset U_x$, and hence
\[
 U_x=\Kc_x\oplus E^u_y,\qquad
 \bigcap_{x\in f^{-1}(y)}U_x
 =\left(\bigcap_{x\in f^{-1}(y)}\Kc_x\right)\oplus E^u_y.
\]
Thus \eqref{eq:lift-codim} is equivalent to
$
 \codim_{T_yM}\bigcap_{x\in f^{-1}(y)}U_x
 =\sum_{x\in f^{-1}(y)}\codim_{T_yM}U_x,
$
which is similar to \eqref{eq:TC1}.
The difference is in the spaces: \eqref{eq:TC1} uses the geometric
unstable spaces $\mathcal E^u_\beta(y)$ of the prehistories of $y$, and
local liftability uses the spaces $Df(x)E^u_x$ of a chosen generalized
hyperbolic structure, one for each preimage $x$ of $y$.

Denote $d^s(x):=\dim E^s_x$ and call it the \emph{index} of the structure
at $x$.  
For $y=f(x)$, we have
\begin{equation}
\label{eq:control-decomposition}
 E^s_y=Df(x)E^s_x\oplus\Kc_x,
 \qquad\text{hence}\qquad
 \codim_{E^s_y}\Kc_x=d^s(x).
\end{equation}
Thus (GH-Lift) implies
\begin{equation}
\label{eq:index-budget}
 \sum_{x\in f^{-1}(y)}d^s(x)\leq d^s(y)\leq d ,
\end{equation}
with equality on the left if and only if
$\bigcap_{x\in f^{-1}(y)}\Kc_x=0$.
By \eqref{eq:control-decomposition}, the factor $E^s_y/\Kc_x$ in
\eqref{eq:star-map} has dimension $d^s(x)$.  If at most one preimage of
$y$ has positive index, then at most one factor is nonzero, and
$\Upsilon_y$ admits a right inverse of norm at most $1$, so (GH-Lift)
holds at $y$.  This is always the case for diffeomorphisms and expanding
maps.

\subsection{A circle example}
\label{sec:circle-example}

The following example shows that the complexity of the nonwandering set is not necessarily reflected in the generalized hyperbolic structure.  
Consider the nonsingular
degree-two circle map $f$ constructed by Przytycki 
\cite{PrzytyckiOmega}; see also \cite{IPR}.  Its nonwandering set consists of a
hyperbolic attracting fixed point $p$ and an expanding Cantor set $\Lambda$.
Denote by $q_-$ and $q_+$ the repelling fixed points at the endpoints
of the immediate basin of $p$.

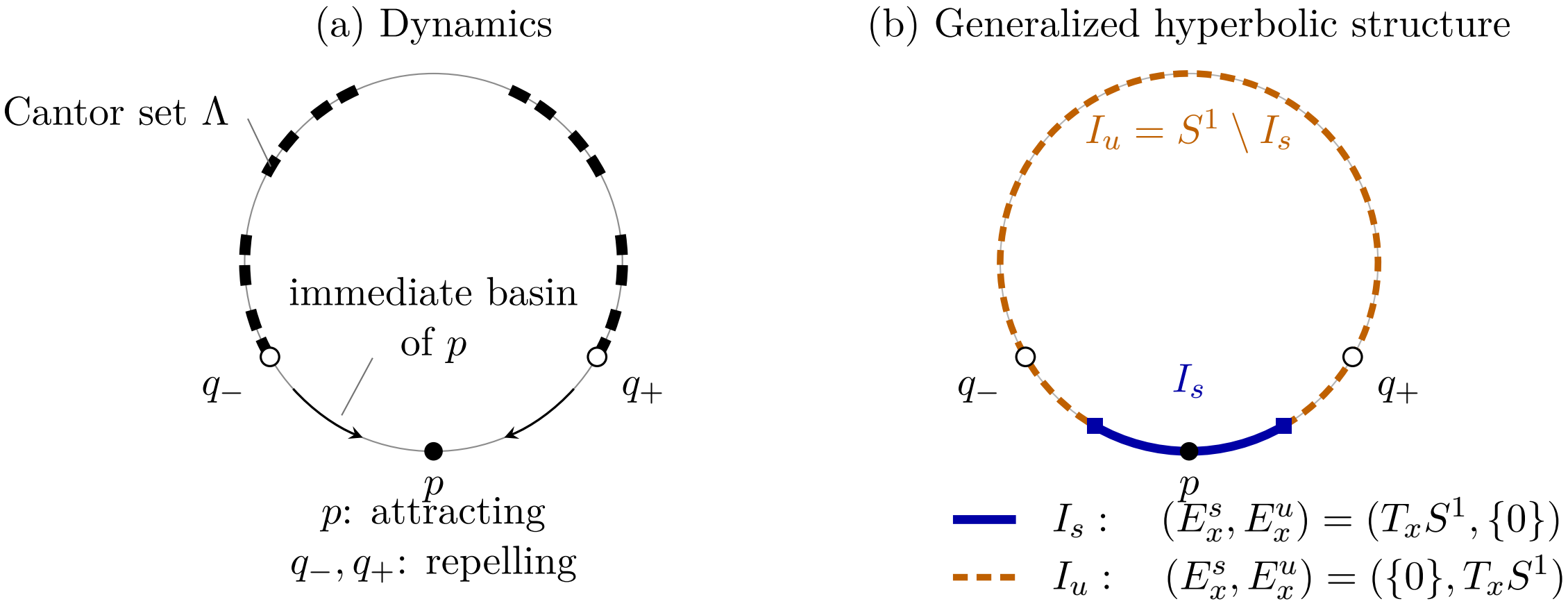
\begin{figure}[ht]
\centering
\begin{tikzpicture}[x=1cm,y=1cm,
  every node/.style={font=\small},
  orbit/.style={->,>=stealth,semithick},
  stable/.style={draw=blue!65!black,line width=2.4pt},
  unstable/.style={draw=orange!75!black,line width=1.8pt,
    dash pattern=on 4pt off 2.4pt}]
 \draw[black!45] (0,0) circle (1.8);
\foreach \a/\b in {330.0000/336.1440,
    339.2160/345.3600,
    353.0400/359.1840,
    362.2560/368.4000,
    387.6000/393.7440,
    396.8160/402.9600,
    410.6400/416.7840,
    419.8560/426.0000,
    474.0000/480.1440,
    483.2160/489.3600,
    497.0400/503.1840,
    506.2560/512.4000,
    531.6000/537.7440,
    540.8160/546.9600,
    554.6400/560.7840,
    563.8560/570.0000} {
  \draw[line width=3pt] (\a:1.8)
    arc[start angle=\a,end angle=\b,radius=1.8];
 }
 \draw[orbit] (222:1.8) arc[start angle=222,end angle=248,radius=1.8];
 \draw[orbit] (318:1.8) arc[start angle=318,end angle=292,radius=1.8];
 \fill (270:1.8) circle (2.5pt);
 \node[below] at (0,-1.9) {$p$};
 \foreach \a in {210,330}
  \draw[fill=white,semithick] (\a:1.8) circle (2.5pt);
 \node[below left] at (210:1.9) {$q_-$};
 \node[below right] at (330:1.9) {$q_+$};
 \node[align=center] at (0,-0.55) {immediate basin\\of $p$};
 \draw[black!55] (-0.58,-0.91)--(239:1.7);
 \node[anchor=east] at (-1.8,1.45) {Cantor set $\Lambda$};
 \draw[black!55] (-1.77,1.37)--(149.5:1.8);
 \node at (0,2.25) {(a) Dynamics};
 \node[align=center] at (0,-2.65)
  {$p$: attracting\\$q_-,q_+$: repelling};

 \begin{scope}[xshift=7.2cm]
  \draw[black!30] (0,0) circle (1.8);
  \draw[unstable] (300:1.8)
    arc[start angle=300,end angle=600,radius=1.8];
  \draw[stable] (240:1.8)
    arc[start angle=240,end angle=300,radius=1.8];
  \foreach \a in {240,300}
   \fill[blue!65!black] (\a:1.8)
     ++(-2.1pt,-2.1pt) rectangle ++(4.2pt,4.2pt);
  \fill (270:1.8) circle (2.5pt);
  \node[below] at (0,-1.9) {$p$};
  \foreach \a in {210,330}
   \draw[fill=white,semithick] (\a:1.8) circle (2.5pt);
  \node[below left] at (210:1.9) {$q_-$};
  \node[below right] at (330:1.9) {$q_+$};
  \node[text=orange!75!black] at (0,1.25) {$I_u=S^1\setminus I_s$};
  \node[text=blue!65!black] at (0,-1.13) {$I_s$};
  \node at (0,2.25) {(b) Generalized hyperbolic structure};
  \draw[stable] (-2.25,-2.45)--(-1.65,-2.45);
  \node[anchor=west] at (-1.45,-2.45)
   {$I_s:\quad(E^s_x,E^u_x)=(T_xS^1,\{0\})$};
  \draw[unstable] (-2.25,-3.0)--(-1.65,-3.0);
  \node[anchor=west] at (-1.45,-3.0)
   {$I_u:\quad(E^s_x,E^u_x)=(\{0\},T_xS^1)$};
 \end{scope}
\end{tikzpicture}
\caption{The circle map (a) and its generalized hyperbolic structure (b).
Thick arcs in (a) represent the Cantor set $\Lambda$; the arrows show the
dynamics in the immediate basin of $p$.}
\label{fig:circle-gh}
\end{figure}

Choose a closed arc $I_s$ containing $p$ in its interior, compactly
contained in its immediate basin, such that
$f(I_s)\subset\operatorname{int}I_s$, $f|_{I_s}$ is injective, and
$\abs{f'(x)}\geq\mu>1$ on the complementary open arc
$I_u:=S^1\setminus I_s$.  Such a choice is possible with the endpoints
of $I_s$ sufficiently close to the repelling endpoints of the
immediate basin.  Define
\[
 (E^s_x,E^u_x):=
 \begin{cases}
  (T_xS^1,\{0\}),&x\in I_s,\\
  (\{0\},T_xS^1),&x\in I_u.
 \end{cases}
\]
The map and this splitting are shown in Figure~\ref{fig:circle-gh}.

Forward invariance of $I_s$ implies (GH2).  Separation of $I_s$ from $q_{\pm}$ and hyperbolicity of $p$ imply that there are
$C\geq1$ and $\rho\in(0,1)$ such that $\abs{(f^n)'(x)}\leq C\rho^n$ for all $x\in I_s$ and $n\geq1$. If $f^n(x)\in I_u$, the
preceding orbit segment stays in $I_u$, so
$\abs{(f^n)'(x)}^{-1}\leq\mu^{-n}$.  This proves (GH3) with
$\lambda:=\max\{\rho,\mu^{-1}\}<1$.

Finally, injectivity on $I_s$ implies that every point has at most one
preimage with positive stable index.  Hence (GH-Lift) holds with
$\norm{\Sigma_y}\leq1$.
The entire structure is therefore specified by two arcs, even though
$\Omega(f)$ contains a Cantor set.

\subsection{The three implications}
\label{sec:implications}

In order to prove  Theorem~\ref{thm:equivalence} we consider the following three implications.
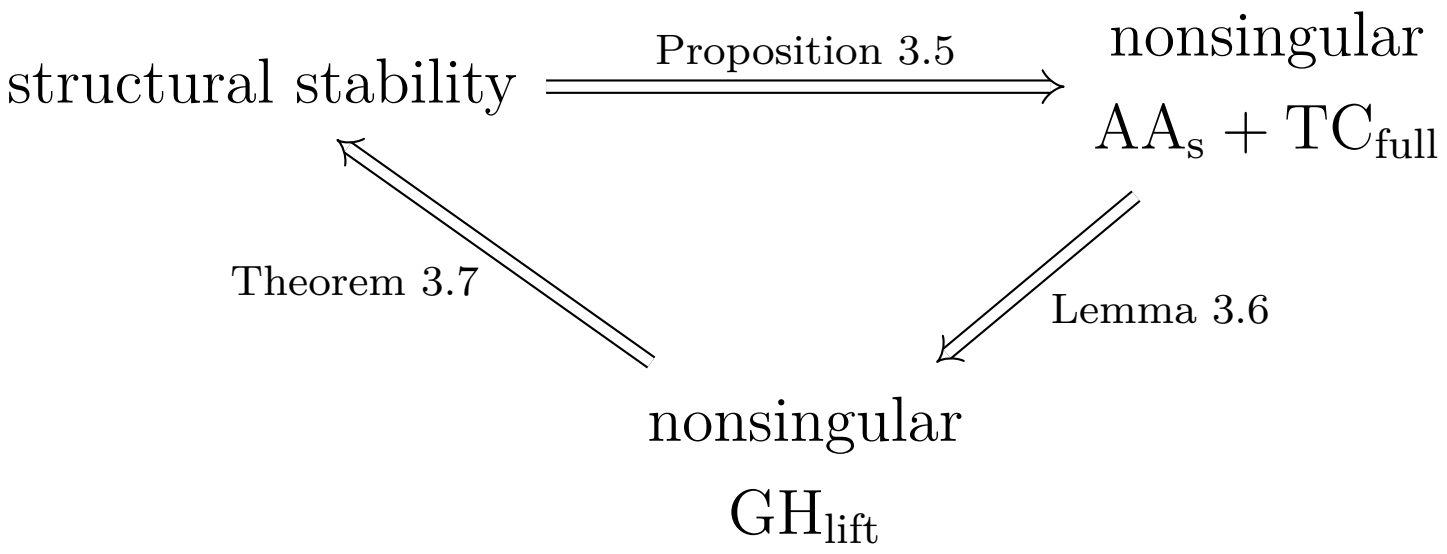
\begin{center}
\begin{tikzcd}[column sep=small, row sep=large]
 \text{structural stability}
 \arrow[rr, Rightarrow, "\text{Proposition~\ref{lem:necessity}}"]
 & & \begin{gathered}\text{nonsingular}\\\AAs+\TCf\end{gathered}
 \arrow[dl, Rightarrow, "\text{Lemma~\ref{lem:AA-TC-GHlift}}"]\\
 & \begin{gathered}\text{nonsingular}\\\GHlift\end{gathered}
 \arrow[ul, Rightarrow, "\text{Theorem~\ref{thm:main}}"]
 &
\end{tikzcd}
\end{center}
In this subsection we state the three statements of the diagram.

\begin{prop}
\label{lem:necessity}
Let $f:M\to M$ be a $C^1$ structurally stable map.  Then $f$ is
nonsingular and satisfies the strong Axiom~A and the full
transversality condition.
\end{prop}

This proposition follows from published necessary conditions
\cite{AMS, IPRnosaddles, PrzytyckiOmega, IPR}; a detailed exposition
is given in Section~\ref{sec:necessity}.

The next lemma is the geometric step of the proof.

\begin{lem}
\label{lem:AA-TC-GHlift}
Let $f:M\to M$ be a nonsingular $C^1$ map satisfying $\AAs$ and
$\TCf$.  Then $f$ satisfies $\GHlift$.
\end{lem}

The lemma is proved in Section~\ref{sec:ghlift-construction}, after
general preliminaries in Section~\ref{sec:hyperbolic-tools}.

\begin{thm}
\label{thm:main}
Let $f:M\to M$ be a nonsingular $C^1$ map satisfying $\GHlift$.
Then $f$ is $C^1$ structurally stable in the near-identity sense.
More precisely, there is a constant $M_0>0$, depending only on $f$,
such that, for every $\varepsilon>0$, there is a $C^1$-neighborhood
$\mathcal U$ of $f$ for which every $g\in\mathcal U$ admits a
homeomorphism $H:M\to M$ satisfying
\begin{equation}
\label{eq:main-conclusion}
 g\circ H=H\circ f,
 \qquad
 \dist_\infty(H,\Id)<\varepsilon,\qquad
 \dist_\infty(H,\Id)\leq M_0\dist_\infty(f,g).
\end{equation}
\end{thm}

The proof of this theorem is given in 
Sections~\ref{sec:joint-finite-trees}--\ref{sec:cancellation-completion}.

\paragraph{Scheme of the proof of Theorem~\ref{thm:main}.}
\label{scheme:conjugacy}
Denote $H=\exp h$ and $K=\exp k$ for maps close to the identity.
The proof consists of six steps, corresponding to
Sections~\ref{sec:joint-finite-trees}--\ref{sec:cancellation-completion}.
\begin{enumerate}[label=\textbf{\arabic*.},leftmargin=10mm]
\item \textbf{Linear solvability on finite preimage trees.}
We construct linear right inverses for the inhomogeneous equations on
full finite preimage trees, with bounds independent of the depth
(Section~\ref{sec:joint-finite-trees}).
\item \textbf{Compatible approximate solutions.}
We transport finitely many reference solvers to nearby trees and glue
them with a partition of unity.  This allows us to obtain continuous approximate solutions
compatible under semiconjugacies, with Lipschitz dependence on the
displacement field of $K$
(Section~\ref{sec:compatible-tree-solvability}).
\item \textbf{Compatible cohomological operators.}
Averaging these fields, we obtain approximate right inverses $B_{g,K}$
and establish their range estimate, compatibility and Lipschitz
dependence.  Using a Neumann correction, we construct an exact right inverse
$S_f$ with $\ran S_f=\ran B_{f,\Id}$
(Section~\ref{sec:compatible-local-selection}).
\item \textbf{The forward semiconjugacy.}
A contraction using $S_f$ produces $H$ satisfying $g\circ H=H\circ f$,
with $h\in\ran S_f$ and a linear bound on the displacement of $H$
(Section~\ref{sec:forward}).
\item \textbf{The normalized reverse semiconjugacy.}
A contraction on the displacement field and an auxiliary field
produces $K$ satisfying $f\circ K=K\circ g$ and the range normalization
$b_K\in\ran B_{g,K}$, where $b_K(x):=-\log_{K(x)}x$
(Section~\ref{sec:reverse}).
\item \textbf{Completion of the proof.}
We prove that $H\circ K=\Id_M$ or, equivalently, that the field
$h\circ K+b_K$ vanishes.  The inclusions $h\in\ran S_f$ and
$b_K\in\ran B_{g,K}$ from Steps~4 and~5 and compatibility imply that this
field belongs to $\ran B_{g,K}$, and the range estimate of Step~3
implies that it vanishes (Lemma~\ref{lem:cancellation}).  Since $K$ is
close to the identity, it is also surjective.  Hence $K$ is a
homeomorphism with inverse $H$, and the displacement bound from Step~4
implies the estimate in the theorem
(Section~\ref{sec:cancellation-completion}).
\end{enumerate}

\begin{proof}[Proof of Theorem~\ref{thm:equivalence}]
The implication \textup{(i)$\Rightarrow$(ii)} is
Proposition~\ref{lem:necessity}. 
The implication \textup{(ii)$\Rightarrow$(i)} together with the estimate
$\dist_\infty(H,\Id)\leq M_0\dist_\infty(f,g)$ is a consequence of Lemma~\ref{lem:AA-TC-GHlift} and Theorem~\ref{thm:main}.
\end{proof}

\section{Necessity of strong Axiom A and full transversality}
\label{sec:necessity}

We prove Proposition~\ref{lem:necessity} by combining the published
necessary conditions \cite{IPR, PrzytyckiOmega} and Lemma~\ref{lem:TC-comparison}.

For a nonsingular $C^1$ map $f:M\to M$ satisfying $\AAs$, denote
by $\mathcal A$ the union of the attracting basic pieces, by
$\mathcal E$ the union of the expanding basic pieces, and by
$
 \Gamma:=\Omega(f)\setminus(\mathcal A\cup\mathcal E)
$
the union of the saddle-type basic pieces.
For a basic piece $\Lambda$, denote by $W^u(\Lambda)$ the set of points having
a prehistory backward asymptotic to $\Lambda$.  Define
$
 W^u(\Gamma):=\bigcup_{\Lambda_i\subset\Gamma}W^u(\Lambda_i).
$
We do not claim or use manifold structure on $W^u(\Lambda)$.
Denote by $\mathscr B_\Gamma(x)\subset\mathscr B(x)$ the set of
prehistories of $x$ backward asymptotic to  $\Gamma$.

\begin{defin}[{\cite{IPR}}]
\label{def:TC-Gamma}
Let $f:M\to M$ be a nonsingular $C^1$ map satisfying $\AAs$.
The map $f$ satisfies $\mathrm{TC}_\Gamma$ if
\eqref{eq:TC1} and \eqref{eq:TC2} hold for every $x\in M$ and every
finite family $\mathcal F\subset\mathscr B_\Gamma(x)$ of pairwise
distinct prehistories.
\end{defin}

\begin{thm}
\label{thm:necessary-conditions}
Let $f:M\to M$ be a $C^1$ structurally stable map.  Then $f$ is
nonsingular and satisfies strong Axiom~A and $\mathrm{TC}_\Gamma$.
Moreover, $W^u(\Gamma)\cap\mathcal A=\emptyset$.
\end{thm}

\begin{proof}
Nonsingularity, strong Axiom~A and $\mathrm{TC}_\Gamma$ for structurally stable maps were proved in
\cite[Theorem~1]{IPR}.  For
distinct basic pieces $\Lambda$ and $\Lambda'$, the condition
$W^u(\Lambda)\cap\Lambda'\neq\emptyset$ implies that $\Lambda$ is
expanding \cite[Theorem~C]{PrzytyckiOmega}.  
Hence
$W^u(\Gamma)\cap\mathcal A=\emptyset$.
Theorem~\ref{thm:necessary-conditions} is proved.
\end{proof}

The Axiom~A condition in \cite{IPR} includes (AA3), and its
transversality condition implies $\mathrm{TC}_\Gamma$.
The conclusions from \cite[Theorem~1]{IPR} used in the present paper hold in arbitrary dimension.
For the earlier results concerning the necessity of strong Axiom~A, see
\cite{AMS}.  Iglesias, Portela and Rovella  studied
structural stability modulo singular sets \cite{IPRsingular}.  For versions of the $C^1$
closing lemma for endomorphisms, see Wen~\cite{WenClosing,WenClosingSingular}
and the discussion in \cite{IPRnosaddles}.

In Lemmas~\ref{lem:attracting-histories}--\ref{lem:TC-comparison},
let $f:M\to M$ be a nonsingular $C^1$ map satisfying $\AAs$.
The difference between $\mathrm{TC}_\Gamma$ and $\TCf$ concerns the
native prehistories of nonexpanding attracting pieces.
Prehistories asymptotic to expanding
pieces enter the conditions \eqref{eq:TC1} and \eqref{eq:TC2} as the
whole space $T_xM$ and impose no additional
restriction.  

The following lemma is a consequence of the definition of an attracting set.

\begin{lem}
\label{lem:attracting-histories}
Let $\Lambda$ be an attracting basic piece of $f$.  Every prehistory
backward asymptotic to $\Lambda$ is contained in $\Lambda$.
In particular, a point outside $\Lambda$ has no such prehistory.
\end{lem}

The next lemma describes $\Bne(z)$ for points $z$ in basic pieces
when $\TCf$ holds.

\begin{lem}
\label{lem:native}
Assume $f$ satisfies $\TCf$, and let $z\in\Lambda_i$.  If $\Lambda_i$ is
nonexpanding and $\beta_z$ is the native prehistory of $z$, then
$
 \Bne(z)=\{\beta_z\} .
$
If $\Lambda_i$ is expanding, then $\Bne(z)=\emptyset$.
\end{lem}

\begin{proof}
For every finite $\mathcal F\subset\Bne(z)$, inequality
\eqref{eq:prehistory-count} implies
\[
 \sum_{\beta\in\mathcal F}\codim\mathcal E^u_\beta(z)
 \leq\dim\mathcal E^s_z .
\]
If $\Lambda_i$ is nonexpanding, its
native prehistory satisfies
$\codim\mathcal E^u_{\beta_z}(z)=\dim\mathcal E^s_z$, so the
inequality excludes any other element of $\Bne(z)$.  If $\Lambda_i$
is expanding, then $\mathcal E^s_z=0$, and the inequality excludes
every element of $\Bne(z)$.  Lemma~\ref{lem:native} is proved.
\end{proof}

\begin{lem}
\label{lem:TC-comparison}
Under $\AAs$,
\begin{equation}
\label{eq:TC-comparison}
 \TCf
 \quad\Longleftrightarrow\quad
 \mathrm{TC}_\Gamma
 \ \text{ and }\ W^u(\Gamma)\cap\mathcal A=\emptyset.
\end{equation}
\end{lem}

\begin{proof}
Assume $\TCf$.  Restricting the families in
Definition~\ref{def:fullTC} to $\mathscr B_\Gamma(x)$ implies
$\mathrm{TC}_\Gamma$.  By Lemma~\ref{lem:native}, a point of a
nonexpanding basic piece has only its native prehistory in $\Bne(x)$,
and a point of an expanding piece has none.  Hence no point of an
attracting piece has a prehistory asymptotic to a saddle-type piece,
so $W^u(\Gamma)\cap\mathcal A=\emptyset$.

Conversely, assume $\mathrm{TC}_\Gamma$ and
$W^u(\Gamma)\cap\mathcal A=\emptyset$.  
Prehistories asymptotic to expanding
pieces have unstable space $T_xM$ and may be omitted.  If
$x\notin\mathcal A$, Lemma~\ref{lem:attracting-histories} implies
that every remaining prehistory belongs to $\mathscr B_\Gamma(x)$,
so both conditions follow from $\mathrm{TC}_\Gamma$.  If
$x\in\mathcal A$, the condition $W^u(\Gamma)\cap\mathcal A = \emptyset$ and
Lemma~\ref{lem:attracting-histories} imply that the only possible
remaining prehistory is the native prehistory of $x$.  
For the native prehistory, \eqref{eq:TC1} is automatic and \eqref{eq:TC2} follows from
$
 \mathcal E^s_x\oplus\mathcal E^u_x=T_xM,
$
which proves \eqref{eq:TC-comparison}.
\end{proof}

\begin{proof}[Proof of Proposition~\ref{lem:necessity}]
Let $f:M\to M$ be a $C^1$ structurally stable map.
By Theorem~\ref{thm:necessary-conditions}, $f$ is nonsingular and
satisfies $\AAs$, $\mathrm{TC}_\Gamma$ and
$W^u(\Gamma)\cap\mathcal A=\emptyset$.
Lemma~\ref{lem:TC-comparison} implies that $f$ satisfies $\TCf$.
Proposition~\ref{lem:necessity} is proved.
\end{proof}

\section{Geometric and hyperbolic preliminaries}
\label{sec:hyperbolic-tools}

This section collects general geometric and dynamical statements used in the paper. Let $f$ be a nonsingular $C^1$ map.
Subsection~\ref{sec:geometry} collects geometric estimates.
Subsection~\ref{sec:general-position} collects quantitative
transversality properties.
Subsection~\ref{sec:preimage-trees} introduces finite preimage trees
and the correspondence of nodes of nearby full preimage trees.
In Subsections~\ref{sec:birkhoff}--\ref{sec:orbit-segments} we assume
that $f$ satisfies $\AAs$ and collect the properties of $f$ near its
basic pieces.
Denote
\begin{equation}\label{eq:a*}
 a_*:=\max\Bigl\{\sup_{x\in M}\norm{Df(x)},\ \sup_{x\in M}\norm{(Df(x))^{-1}}\Bigr\} \geq 1.
\end{equation}
Then
\begin{equation}
\label{eq:f-lipschitz}
 \dist(f(p),f(q))\leq a_*\dist(p,q)\qquad\text{for all }p,q\in M .
\end{equation}
For subspaces $E_1,E_2\subset T_xM$ of the same dimension we define
$
 \dist(E_1,E_2):=\norm{\pi_{E_1}-\pi_{E_2}},
$
where $\pi_{E_r}$ is the orthogonal projection of $T_xM$ onto $E_r$.
Convergence of subspaces attached to
converging base points is understood in the Grassmann bundles of
$TM$.

\subsection{Geometric estimates}
\label{sec:geometry}

For $x\in M$ and $r>0$ denote 
$B(x,r):=\{p\in M:\dist(p,x)<r\}$.
Let $r_{\mathrm{inj}}>0$ be the injectivity radius of $M$.  For $\dist(p,q)<r_{\mathrm{inj}}$, the inverse
exponential map $\log_p(q)\in T_pM$ and the parallel transport
$
 \tau_{p,q}:T_pM\longrightarrow T_qM
$
along the unique minimizing geodesic from $p$ to $q$ are well defined
and depend smoothly on $(p,q)$.  The logarithm satisfies
$\exp_p(\log_p(q))=q$ and $\abs{\log_p(q)}=\dist(p,q)$.

\begin{remark}
\label{rem:transport-composition}
Even when all three transports are defined, the identity
$\tau_{q,r}\tau_{p,q}=\tau_{p,r}$ need not hold, since parallel
transport depends on the path.
\end{remark}

The following proposition collects classical geometrical properties
\cite{BuragoZalgaller,LeeRiemannianManifolds}.  

\begin{prop}
\label{prop:geometry}
There is $r_0\in(0,r_{\mathrm{inj}}/8]$, such that the following holds.
\begin{enumerate}[label=\textup{(G\arabic*)},leftmargin=12mm]
\item The maps $(p,q)\mapsto\log_p(q)$ and $(p,q)\mapsto\tau_{p,q}$ are
smooth on $\{\dist(p,q)<4r_0\}$; each $\tau_{p,q}$ is a linear
isometry, $\tau_{q,p}=\tau_{p,q}^{-1}$ and $\tau_{p,p}=\Id$.
\item For $\xi,\xi'\in T_xM$ with $\abs\xi,\abs{\xi'}\leq2r_0$ we have
$
 \tfrac12\abs{\xi-\xi'}\leq\dist(\exp_x\xi,\exp_x\xi')\leq2\abs{\xi-\xi'}.
$
\item For $v\in T_xM$ with $\abs v\leq2r_0$ we have
$
 -\log_{\exp_xv}(x)=\tau_{x,\exp_xv}\,v .
$
\item For every
$\varepsilon>0$ there are $r\in(0,r_0)$ and a
$C^1$-neighborhood $\mathcal U$ of $f$ such that, for every
$g\in\mathcal U$ and $a,y\in M$ with $\dist(y,f(a))\leq r$, the map
$\log_y\circ g\circ\exp_a$ is defined on a neighborhood of the
closed ball $\{v\in T_aM:\abs v\leq r\}$ and
$$
 \norm{D(\log_y\circ g\circ\exp_a)(v)-\tau_{f(a),y}Df(a)}
 \leq\varepsilon
 \qquad\text{for }\abs v\leq r .
$$
\end{enumerate}
\end{prop}

\subsection{Quantitative transversality}
\label{sec:general-position}

Let $U_1,\ldots,U_n$ be subspaces of a finite-dimensional
Euclidean space $V$, and let $\Theta$ be the quotient map
\eqref{eq:Theta}.  The following proposition records elementary properties
of quantitative general position; for related statements see
\cite{GolubitskyGuillemin,IoffeMetricRegularity}.

\begin{prop}
\label{lem:general-position}
\begin{enumerate}[label=\textup{(\alph*)},leftmargin=10mm]
\item \emph{Characterization.}  The family is in general position if
and only if $\Theta$ is onto, and if and only if it is in general
position with some constant.
\item \emph{Monotonicity.}  If the family is in general position with
constant $\sigma$, then so is every subfamily, and so is every family
$U_1',\ldots,U_n'$ with $U_l'\supset U_l$ for all $l$.
\item \emph{Limits.}  Let $U_l^{(k)}\to U_l$ as $k\to\infty$, with
$\dim U_l^{(k)}$ independent of $k$.  If every family $(U_l^{(k)})_l$
is in general position with constant $\sigma$, then so is the limit
family.  If the limit family is in general position with constant
$\sigma$, then the families $(U_l^{(k)})_l$ are in general position
with constant $\sigma/2$ for all large $k$.
\item \emph{Intersections.}  Let $U_l^{(k)}\to U_l$ as $k\to\infty$,
with $\dim U_l^{(k)}$ independent of $k$, and let the family $\{U_l\}$ be
in general position.  Then $\bigcap_lU_l^{(k)}\to\bigcap_lU_l$, and
$\dim\bigcap_lU_l^{(k)}=\dim\bigcap_lU_l$ for all large $k$.
\end{enumerate}
\end{prop}

Parts (c) and (d) also apply to subspaces $U_l^{(k)}\subset T_{y_k}M$
with $y_k\to y$ and $U_l\subset T_yM$: we identify the tangent spaces
by a local orthonormal frame.

\begin{corr}
\label{cor:reduction}
Let $(E^s_x,E^u_x)_{x\in M}$ be a generalized hyperbolic structure
for $f$ with constants $C$, $\lambda$.  If, for every $y\in M$,
the indexed family $(Df(x)E^u_x)_{x\in f^{-1}(y)}$ is transverse
in $T_yM$ with the same constant $\sigma>0$, then \textup{(GH-Lift)}
holds with $C/\sigma$ in place of $C$ and $f$ satisfies
$\GHlift$.
\end{corr}

\subsection{Finite preimage trees}
\label{sec:preimage-trees}

In this paper we use two tree models: finite preimage trees and
full preimage trees of a fixed depth.
This subsection defines them and states their basic properties.

\begin{defin}
\label{def:preimage-tree}
\begin{enumerate}[label=\textup{(\roman*)},leftmargin=10mm]
\item 
A \emph{finite preimage tree} is a finite rooted tree with
parent map $a\mapsto p(a)$ and labels $x_a\in M$ such that
$f(x_a)=x_{p(a)}$ for every nonroot node $a$, and different children
of one node have different labels.  Labels of nodes which are not
siblings may coincide.  By Proposition~\ref{lem:covering}, every node has
at most $q$ children.
A \emph{path} of length $n$ is a sequence of nodes $a_n,\ldots,a_0$
with $p(a_j)=a_{j-1}$.  Its labels form the orbit segment
$x_{a_n},f(x_{a_n}),\ldots,f^n(x_{a_n})=x_{a_0}$.
For a node $c$ of a tree $T$, denote by $T(c)$ the subtree
consisting of $c$ and all its descendants.

\item 
Let $\alpha:M\to M$ be a finite covering, $N\geq1$ and
$y\in M$.  The \emph{full preimage tree of depth $N$} of $y$ is
$$
 \Tree_N^\alpha(y):=
 \{(j,x):j\in\{0,\ldots,N\},\ x\in M,\ \alpha^j(x)=y\}.
$$
Its root is $(0,y)$, and the level of $(j,x)$ is $j$.  For
$j\geq1$, the edge $(j,x)\to(j-1,\alpha(x))$ leads to the
parent of $(j,x)$.  The point $x$ is the
\emph{location} of the node $(j,x)$.
The level is part of the node: if $y$ is periodic, the same point of
$M$ may occur at different levels and then represents different nodes.
For $\alpha=f$, this is a finite preimage tree with
the locations as labels.

\end{enumerate}
\end{defin}

\begin{lem}
\label{lem:nearby-trees}
Let $f:M\to M$ be a nonsingular $C^1$ map and $N\geq1$.  There is
$r_N>0$ such that $f^j$ is injective on every ball $B(z,r_N)$, for
$z\in M$ and $1\leq j\leq N$.  For every $\eta\in(0,r_N/2)$ there are
$\delta>0$ and a $C^1$-neighborhood $\mathcal U$ of $f$ with the
following properties.  Every $g\in\mathcal U$ is a nonsingular covering
of degree $q=q(f)$.  For all $y,y_0\in M$ with $\dist(y,y_0)<\delta$ and
every node $(j,x)\in\Tree_N^g(y)$, there is a unique point
$a\in f^{-j}(y_0)$ with $\dist(x,a)<\eta$.  The map
$(j,x)\mapsto(j,a)$ is a bijection of $\Tree_N^g(y)$ onto
$\Tree_N^f(y_0)$, and it maps the parent $(j-1,g(x))$ of $(j,x)$ to the
parent $(j-1,f(a))$ of $(j,a)$.  We call it the \emph{correspondence of
nodes}.  For a fixed node $(j,a)$, the corresponding point $x$ depends
continuously on $y\in B(y_0,\delta)$.
\end{lem}

The lemma follows from the inverse function theorem and compactness
applied to the finitely many iterates $f,\ldots,f^N$.

\subsection{Birkhoff numbers and hyperbolic neighborhoods}
\label{sec:birkhoff}
\label{sec:hyperbolic-nbhds}

Our terminology is similar to \cite[Theorem~3.3]{PilyuginSpaces}.

\begin{defin}
\label{def:birkhoff}
Let $V$ be an open neighborhood of $\Omega(f)$.  We call a \emph{Birkhoff number} of $V$ an integer $\tau(V)$ such that every orbit segment
$x,f(x),\ldots,f^n(x)$, of any length, has at most $\tau(V)$ points
outside $V$.
\end{defin}

\begin{lem}
\label{lem:birkhoff}
For a continuous map $f:M\to M$, every open neighborhood
of the nonwandering set $\Omega(f)$ has a Birkhoff number.
\end{lem}

\begin{proof}
For a point $ x \notin \Omega(f)$ there is an open neighborhood $O_x$ with
$f^n(O_x)\cap O_x=\emptyset$ for all $n\geq1$.  Consider a finite covering of $M\setminus V$ by such sets $O_x$.  An orbit meets each of them at
most once, so the number of sets is a Birkhoff number.
\end{proof}

On a basic piece $\Lambda_i$ let $\mathcal E^s\oplus\mathcal E^u$ be
the splitting provided by Proposition~\ref{prop:basic-piece-splitting}. 
We use an adapted metric constructed, for instance, in \cite{PrzytyckiAnosov, GrinesKurenkov, CrovisierPotrie}.

\begin{prop}
\label{lem:adapted-metric}
Let $f$ satisfy $\AAs$.  There are a continuous Riemannian metric
$\abs{\cdot}_*$ on $TM|_{\Omega(f)}$ and constants $0<\rho<1$,
$c_0\geq1$ such that, for every basic piece $\Lambda_i$ and every
$x\in\Lambda_i$, the summands $\mathcal E^s_x$ and $\mathcal E^u_x$
are $\abs{\cdot}_*$-orthogonal,
$c_0^{-1}\abs v\leq\abs v_*\leq c_0\abs v$, and
\[
 \abs{Df(x)v}_*\leq\rho\abs v_*\quad(v\in\mathcal E^s_x),\qquad
 \abs{Df(x)v}_*\geq\rho^{-1}\abs v_*\quad(v\in\mathcal E^u_x).
\]
\end{prop}

We use the local cone construction near
a hyperbolic set; see
\cite{ShubGlobal, KatokHasselblatt, FisherHasselblatt, CrovisierPotrie}.

\begin{prop}
\label{lem:nbhds}
Let $\rho$ and $\abs{\cdot}_*$ be given by
Proposition~\ref{lem:adapted-metric}.  There are open neighborhoods $V_i$
of the basic pieces $\Lambda_i$, continuous splittings
$T_xM=D^s_i(x)\oplus D^u_i(x)$ for $x\in\overline V_i$, a continuous
extension of $\abs{\cdot}_*$ to a Riemannian metric on
$TM|_{\overline V_i}$, denoted by the same symbol, and constants
$c\geq1$, $0<\vartheta<1$, $0<\kappa<1$ and $c_1>0$ with the following
properties.
\begin{enumerate}[label=\textup{(N\arabic*)},leftmargin=12mm]
\item The closures $\overline V_i$ are pairwise disjoint,
$\Omega(f)\cap\overline V_i=\Lambda_i$, and
$f(\overline V_i)\cap\overline V_j=\emptyset$ for $i\neq j$.
\item On $\Lambda_i$ we have $D^s_i=\mathcal E^s$ and
$D^u_i=\mathcal E^u$; $\dim D^s_i=s_i$; the two summands are
$\abs{\cdot}_*$-orthogonal on $\overline V_i$, and
$c^{-1}\abs v\leq\abs v_*\leq c\abs v$.
\item Define the cones
$\mathcal C^u_x=\{v_s+v_u:\abs{v_s}_*\leq\kappa\abs{v_u}_*\}$ and
$\mathcal C^s_x=\{v_s+v_u:\abs{v_u}_*\leq\kappa\abs{v_s}_*\}$, where
$v_s\in D^s_i(x)$, $v_u\in D^u_i(x)$.  If $x,f(x)\in\overline V_i$,
then
\[
 Df(x)\mathcal C^u_x\subset\mathcal C^u_{f(x)},\qquad
 (Df(x))^{-1}\mathcal C^s_{f(x)}\subset\mathcal C^s_x,
\]
$\abs{Df(x)v}_*\geq\vartheta^{-1}\abs v_*$ for $v\in\mathcal C^u_x$ and
$\abs{Df(x)v}_*\leq\vartheta\abs v_*$ for $Df(x)v\in\mathcal C^s_{f(x)}$.
\item For every $i$ and $x\in\overline V_i$,
\begin{equation}
\label{eq:cone-transversality}
 \abs{a+b}_*\geq c_1\bigl(\abs a_*+\abs b_*\bigr)
 \qquad(a\in\mathcal C^s_x,\ b\in\mathcal C^u_x).
\end{equation}
If $T_xM=S\oplus U$ with $S\subset\mathcal C^s_x$ and
$U\subset\mathcal C^u_x$, then either projection $\pi$ onto one
summand along the other satisfies
\begin{equation}
\label{eq:cone-projection}
 \abs{\pi w}_*\leq c_1^{-1}\abs w_*\quad(w\in T_xM).
\end{equation}
\item If $f^n(z)\in\overline V_i$ for all $n\geq0$, then
$\dim\mathcal E^s_z=s_i$.  If $\beta=(x_{-n})_{n\geq0}$ is a prehistory
with $x_{-n}\in\overline V_i$ for all $n\geq0$, then $\beta$ is backward
asymptotic to $\Lambda_i$ and $\dim\mathcal E^u_\beta(x_0)=d-s_i$.
\end{enumerate}
\end{prop}

We use the following version of
\cite[Proposition~3.2]{BattelliFrancaPalmer} for finite orbit segments.

\begin{prop}
\label{lem:transported-complements}
In the setting of Proposition~\ref{lem:nbhds}, there is a constant $K\geq1$ with the
following property.  Let $h\geq1$ and let
$x_j=f^j(x_0)\in\overline V_i$ for $0\leq j\leq h$, with one fixed
$i$.  Suppose that subspaces $U_j\subset T_{x_j}M$ satisfy
$U_j\subset\mathcal C^u_{x_j}$ and $\dim U_j=d-s_i$ for $0\leq j\leq h$,
and $Df(x_j)U_j=U_{j+1}$ for $0\leq j<h$.
Choose any complement $S_h$ of $U_h$, and put
\[
 S_j:=\bigl(Df^{h-j}(x_j)\bigr)^{-1}S_h,
 \qquad 0\leq j\leq h.
\]
Then $T_{x_j}M=S_j\oplus U_j$.  Denote by $P_j$ the projection onto
$S_j$ along $U_j$, and set $A:=Df^h(x_0)$.  The following holds
\begin{equation}
\label{eq:run-estimates}
 \norm{P_0}_*\leq K(1+\norm{P_h}_*), \qquad
 \norm{A|_{S_0}}_*\leq K\norm{P_h}_*\vartheta^h,
 \qquad
 \norm{A^{-1}|_{U_h}}_*\leq\vartheta^h.
\end{equation}
The constant $K$ is independent of $h$, $U_j$, $S_h$, and the orbit segment.
\end{prop}

\subsection{Unstable intersections and their limits}
\label{sec:orbit-segments}

\begin{defin}
\label{def:unstable-intersection}
For $x\in M$ denote by
$
 \mathcal I^u_x:=\bigcap_{\beta\in\mathscr B(x)}\mathcal E^u_\beta(x)
$
the intersection of the unstable spaces of all prehistories of $x$.
We call $\mathcal I^u_x$ the \emph{unstable intersection} at $x$.
\end{defin}

Only the prehistories $\beta\in\Bne(x)$ contribute to
$\mathcal I^u_x$.  For $y\in M$ and $h\geq0$, the
prehistories $\beta^{+h}$, $\beta\in\mathscr B(y)$, belong to
$\mathscr B(f^h(y))$.  Hence \eqref{eq:transport-h} and injectivity
of $Df^h(y)$ imply
\begin{equation}
\label{eq:intersection-transport}
 Df^h(y)\,\mathcal I^u_y
 =\bigcap_{\beta\in\mathscr B(y)}\mathcal E^u_{\beta^{+h}}(f^h(y))
 \supset\mathcal I^u_{f^h(y)},\qquad h\geq0 .
\end{equation}

\begin{lem}
\label{lem:preimage-limits}
Let $f:M\to M$ be a nonsingular $C^1$ map satisfying $\AAs$ and
$\TCf$.  Let $m\geq0$.  For every $k\geq1$, let
$x_{1,k},\ldots,x_{m,k}$ be distinct preimages of a point $y_k\in M$,
and let $E_{l,k}\subset T_{x_{l,k}}M$ be subspaces whose dimensions do
not depend on $k$.  Assume that
$$
 y_k\to z,\qquad x_{l,k}\to z_l,\qquad E_{l,k}\to F_l,
 \qquad 1\leq l\leq m,
$$
and denote
$
 I_k:=\bigcap_{l=1}^mDf(x_{l,k})E_{l,k}$,
$ J:=\bigcap_{l=1}^mDf(z_l)F_l.
$
If $F_l\supset\mathcal I^u_{z_l}$ for $1\leq l\leq m$, then the
following holds.
\begin{enumerate}[label=\textup{(\alph*)},leftmargin=10mm]
\item There is $\sigma_\infty>0$ such that, for all large $k$, the
spaces $Df(x_{l,k})E_{l,k}$, $1\leq l\leq m$, are in general position
with constant $\sigma_\infty$.
\item We have $I_k\to J$ and $J\supset\mathcal I^u_z$.
\item If $z\in\Lambda_i$, then $\mathcal I^u_z=\mathcal E^u_z$,
$\dim I_k\geq d-s_i$ for all large $k$, and
$$
 \min\{\dist(E,D^u_i(y_k)):E\subset I_k,\ \dim E=d-s_i\}\to0 .
$$
If additionally spaces
$E_k\subset I_k$ have dimension $d-s_i$ nearest to
$D^u_i(y_k)$, then $E_k\to\mathcal E^u_z$.
\end{enumerate}
\end{lem}

\begin{proof}
By Proposition~\ref{lem:covering}, the points $z_l$ are distinct.
Thus the finite families $\Bne(z_l)^{+1}\subset\Bne(z)$ are pairwise
disjoint.  By \eqref{eq:intersection-transport}, the intersection of
the unstable spaces in each family is $Df(z_l)\mathcal I^u_{z_l}$.
Applying \eqref{eq:TC1} to the union and to each family separately
shows that these intersections are in general position.  By
Proposition~\ref{lem:general-position}(b), the larger spaces
$Df(z_l)F_l$ are in general position as well.  Hence items (a) and (b) follow from continuity of $Df$,
Proposition~\ref{lem:general-position}(a),(c),(d) and
\eqref{eq:intersection-transport}.

If $z\in\Lambda_i$, Lemma~\ref{lem:native} implies
$\mathcal E^u_z=\mathcal I^u_z\subset J$.  Since $I_k\to J$, for all
large $k$ there exist subspaces $\widetilde E_k\subset I_k$ of dimension
$d-s_i$ such that $\widetilde E_k\to\mathcal E^u_z$.
Since $D^u_i(y_k)\to\mathcal E^u_z$, this proves item~(c).
\end{proof}

The next lemma states that the derivative along orbit segments of
arbitrary length and the passage to the limit preserve an inclusion of
the form $E\supset\mathcal I^u_z$.  Step~1 of its proof adapts the
classical inclination argument near hyperbolic sets
\cite{NewhousePalis}, see also \cite{BrinPesin, BergerKocsard, CrovisierPotrie}.

\begin{lem}
\label{lem:long-segments}
Let $f:M\to M$ be a nonsingular $C^1$ map satisfying $\AAs$ and
$\TCf$.  Let $z_k\in M$, let $n_k\geq0$ be
integers, and let $E_k\subset T_{z_k}M$ be subspaces of the same
dimension less than $d$.  Assume that
$$
 z_k\to z,\qquad E_k\to E,\qquad
 f^{n_k}(z_k)\to t,\qquad Df^{n_k}(z_k)E_k\to G .
$$
If $E\supset\mathcal I^u_z$, then $G\supset\mathcal I^u_t$.
\end{lem}

\begin{proof}

\textbf{Step 1.} We first consider the case $n_k\to\infty$ with
a fixed index $i$ such that $f^j(z_k)\in\overline V_i$ for
$0\leq j\leq n_k$.
Condition \eqref{eq:TC2} and $E\supset\mathcal I^u_z$ imply
$E+\mathcal E^s_z\supset\mathcal I^u_z+\mathcal E^s_z=T_zM$.
The forward orbit of $z$ lies in $\overline V_i$, so
condition (N5) implies
$\dim\mathcal E^s_z=s_i$.  Since $\dim E<d$, we conclude that $s_i\geq1$; hence $\Lambda_i$ is nonexpanding.

Denote
$$
 t_k:=f^{n_k}(z_k),\qquad A_k:=Df^{n_k}(z_k),\qquad
 S_k:=A_k^{-1}D^s_i(t_k),\qquad U_k:=A_kD^u_i(z_k).
$$
Passing to a subsequence, we may assume that
$$
 f^{n_k-j}(z_k)\to x_{-j}\quad(j\geq0),\qquad
 S_k\to S,\qquad U_k\to U .
$$
The sequence $\beta:=(x_{-j})_{j\geq0}$, with $x_0=t$, is a
prehistory in $\overline V_i$, hence $\beta\in\Bne(t)$ by (N5).  The cone estimates
(N2)--(N3) imply estimates of the norms of the forward derivative iterates on
$S_k$ and the inverse derivative iterates on $U_k$:
\begin{equation}
\label{eq:seg-iterate-bounds}
 \norm{Df^j(z_k)|_{S_k}}\leq c^2\vartheta^j,\qquad
 \norm{(Df^j(f^{n_k-j}(z_k)))^{-1}|_{U_k}}\leq c^2\vartheta^j,
 \qquad 0\leq j\leq n_k.
\end{equation}
Passing to the limit for fixed $j$ and using
Proposition~\ref{prop:bounded-iterates} and the dimensions provided by
(N5), we obtain
\begin{equation}
\label{eq:seg-SU}
 S=\mathcal E^s_z,\qquad U=\mathcal E^u_\beta(t) .
\end{equation}

Choose $H\subset E$ complementary to $\mathcal E^s_z$ and
$H_k\subset E_k$ with $H_k\to H$.  Condition (N3) implies
$S_k\subset\mathcal C^s_{z_k}$.  Hence, by \eqref{eq:cone-transversality}
and \eqref{eq:seg-SU}, for large
$k$ the spaces $H_k$ are graphs of uniformly bounded maps
$\varphi_k:D^u_i(z_k)\to S_k$.  The spaces $A_kH_k$ are graphs of the maps
$$
 \varphi'_k:=(A_k|_{S_k})\,\varphi_k\,
              (A_k|_{D^u_i(z_k)})^{-1}:U_k\to D^s_i(t_k).
$$
By \eqref{eq:seg-iterate-bounds} with $j=n_k$, we obtain
$
 \norm{\varphi'_k}\leq c^4\vartheta^{2n_k}\norm{\varphi_k}
 \to 0 .
$
Thus $A_kH_k\to\mathcal E^u_\beta(t)$.
Since $A_kH_k\subset A_kE_k$ and $A_kE_k\to G$, we obtain
$$
 G\supset\mathcal E^u_\beta(t)\supset\mathcal I^u_t .
$$

\textbf{Step 2.} Let us prove the lemma for arbitrary orbit segments.
We subdivide each segment into passages near basic pieces and
intervening steps (compare \cite{BrinPesin}).
Put $V:=\bigcup_iV_i$ and let $\tau(V)$ be a Birkhoff number
(Lemma~\ref{lem:birkhoff}).  Subdivide $[0,n_k]$ at every index $j$
with $f^j(z_k)\notin V$ and at its adjacent indices in $[0,n_k]$.
Denote the subdivision points, including the endpoints, by
$
 0=c_k^0<\cdots<c_k^{\nu_k}=n_k .
$
There are at most $3\tau(V)+1$ pieces.  By (N1), for every piece
of length at least two there is $i$ such that $f^j(z_k)\in V_i$ for
$c_k^{l-1}\leq j\leq c_k^l$; see Figure~\ref{fig:long-segment}.

\begin{figure}[ht]
\centering
\begin{tikzpicture}[x=0.5cm,y=1cm,
  cut/.style={circle,fill=black,inner sep=1.5pt},
  pt/.style={circle,draw=black,fill=white,inner sep=1.5pt},
  nbhd/.style={fill=black!10,rounded corners=5pt},
  every node/.style={font=\small}]
 \fill[nbhd] (-0.5,-0.45) rectangle (4.5,0.45);
 \fill[nbhd] (7.5,-0.45) rectangle (11.5,0.45);
 \fill[nbhd] (12.5,-0.45) rectangle (21.5,0.45);
 \node at (2,0.75) {$V_1$};
 \node at (9.5,0.75) {$V_2$};
 \node at (17,0.75) {$V_3$};
 \draw (0,0)--(15.4,0) (18.6,0)--(21,0);
 \node at (17,0) {$\cdots$};
 \foreach \x in {0,4,5,6,7,8,11,12,13,21} \node[cut] at (\x,0) {};
 \foreach \x in {1,2,3,9,10,14,15,19,20} \node[pt] at (\x,0) {};
 \node[below] at (0,-0.5) {$z_k$};
 \node[below] at (21,-0.5) {$f^{n_k}(z_k)$};
\end{tikzpicture}
\caption{An orbit segment and its subdivision points (filled).  The
shaded regions are the neighborhoods $V_i$.}
\label{fig:long-segment}
\end{figure}
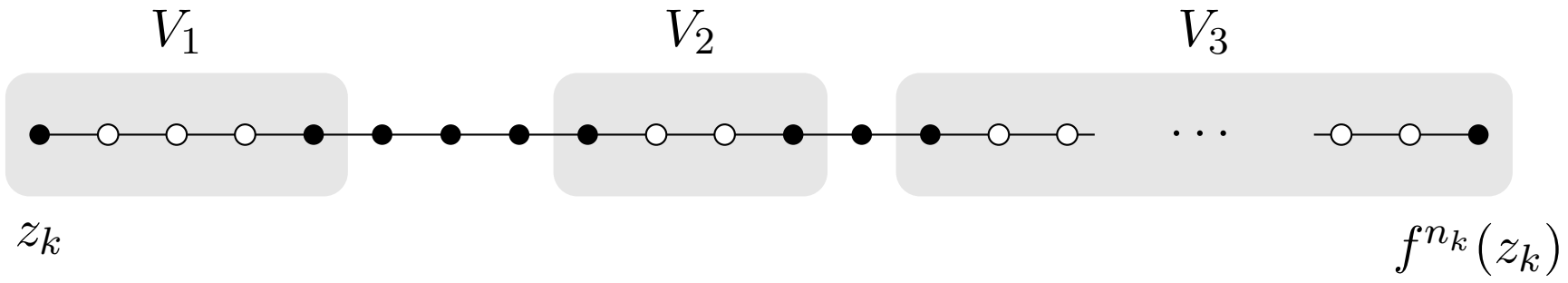

After passing to a subsequence, $\nu_k=\nu$, each piece length
is constant or tends to infinity, and the corresponding index $i$
is fixed in the latter case.  Compactness of the Grassmann bundles
also implies
$$
 y_k^l:=f^{c_k^l}(z_k)\to y^l,\qquad
 F_k^l:=Df^{c_k^l}(z_k)E_k\to F^l,\qquad 0\leq l\leq\nu .
$$

We prove by induction on $l$ that
$
 F^l\supset\mathcal I^u_{y^l}$, for $0\leq l\leq\nu .
$
The case $l=0$ is the hypothesis, since $y^0=z$ and $F^0=E$.
For a piece of constant length $h$, continuity, the induction
hypothesis and \eqref{eq:intersection-transport} imply
$$
 F^l=Df^h(y^{l-1})F^{l-1}
 \supset Df^h(y^{l-1})\,\mathcal I^u_{y^{l-1}}
 \supset\mathcal I^u_{y^l} .
$$
For a piece whose length tends to infinity, we apply Step~1 to the
orbit segments from $y_k^{l-1}$ to $y_k^l$ with initial spaces
$F_k^{l-1}$.  By the induction hypothesis,
$F^{l-1}\supset\mathcal I^u_{y^{l-1}}$, so Step~1 implies
$F^l\supset\mathcal I^u_{y^l}$.
Since $y^\nu=t$ and $F^\nu=G$, the induction proves
$G\supset\mathcal I^u_t$.
\end{proof}

\section{Strong Axiom A and full transversality imply \texorpdfstring{$\GHlift$}{GH-lift}}
\label{sec:ghlift-construction}

In this section we prove Lemma~\ref{lem:AA-TC-GHlift}.
Let $f$ be a nonsingular $C^1$ map satisfying $\AAs$ and $\TCf$.  We use the neighborhoods $V_i$, the
splittings $D^s_i\oplus D^u_i$, the cones and the constants $c$ and
$\vartheta$ provided by Proposition~\ref{lem:nbhds}.

First, in Subsection~\ref{sec:tree-unstable}, we construct the unstable
spaces from the
leaves to the root.  The idea is to choose at each node an unstable
space of the largest dimension allowed by (GH2) and the local
hyperbolic structure near the basic pieces.  By (GH2), the unstable
space at a node must lie in the intersection of the images under $Df$
of the unstable spaces assigned to its children.  Enlarging the
unstable space of a child can only enlarge this intersection and
preserves transversality with the same constant.
Outside the neighborhoods of the basic pieces, we take the entire
intersection.  Near $\Lambda_i$, we choose in it a subspace of
dimension $d-s_i$ nearest to $D^u_i$.

Then, in Subsection~\ref{sec:tree-splittings}, we choose a stable
complement at the root and proceed toward the leaves.  Each child's stable space is chosen inside the
pullback of its parent's stable space and complementary to its
unstable space.  
In what
follows, we prove that these choices are possible on every finite
tree and that the resulting estimates are independent of the tree.

In Subsection~\ref{sec:descent}, we use compactness to construct a
family on $M$ satisfying (GH1)--(GH3) and uniform general position,
which implies (GH-Lift).

\subsection{Unstable spaces on finite trees}
\label{sec:tree-unstable}

We use the finite preimage trees, paths and subtrees of
Subsection~\ref{sec:preimage-trees}.  For subspaces
$E^u_a\subset T_{x_a}M$ attached to the nodes $a$ of a tree, denote
$$
 I_b:=\bigcap_{p(a)=b}Df(x_a)E^u_a,\qquad
 r_a:=\codim E^u_a .
$$
For a leaf $b$ the family is empty, and $I_b=T_{x_b}M$.  We call
$r_a$ the \emph{codimension} of the node $a$.

\begin{lem}
\label{prop:tree-unstable}
Assume $f$ satisfies $\AAs$ and $\TCf$.  Then for every $\delta>0$ there are open
neighborhoods $O_i$ of $\Lambda_i$ with $\overline O_i\subset V_i$ and
a constant $\sigma>0$ such that every finite preimage
tree carries subspaces $E^u_a\subset T_{x_a}M$ with the following
properties.
\begin{enumerate}[label=\textup{(\roman*)},leftmargin=10mm]
\item For every node $a$ other than
the root, the inclusion $(Df(x_a))^{-1}E^u_{p(a)}\subset E^u_a$ holds; equivalently, $E^u_b\subset I_b$ for every node $b$.
\item For every node $b$, the
spaces $Df(x_a)E^u_a$ ($p(a)=b$) are in general position with
constant~$\sigma$.
\item If $x_a\in O_i$, then
$\dim E^u_a=d-s_i$ and $\dist(E^u_a,D^u_i(x_a))\leq\delta$.
\item If $x_a\in\Lambda_i$, then
$E^u_a=\mathcal E^u_{x_a}$.
\end{enumerate}
\end{lem}

\begin{proof}
Fix $\delta>0$.  Choose $k_0\geq1$ such that
$\{x:\dist(x,\Lambda_i)\leq1/k_0\}\subset V_i$ for every $i$.  For
$k\geq k_0$ denote
$$
 O_i^{(k)}:=\{x:\dist(x,\Lambda_i)<1/k\},\qquad
 O^{(k)}:=\bigcup_iO_i^{(k)},\qquad \sigma_k:=1/k .
$$

\textbf{Step 1.} We define the algorithm and prove (i)--(iii)
conditional on its success.  Fix $k\geq k_0$ and a finite
preimage tree $T$.  We define $E^u_b$, $b\in T$, from the
leaves to the root.  Let $b$ be a node such that $E^u_a$ is defined
for every child $a$ of $b$; every leaf is such a node.  Consider the
conditions
\begin{enumerate}[label=\textup{(T\arabic*)},leftmargin=12mm]
\item the spaces $Df(x_a)E^u_a$, $p(a)=b$, are in general position
with constant $\sigma_k$;
\item if $x_b\in O_i^{(k)}$, then $\dim I_b\geq d-s_i$;
\item if $x_b\in O_i^{(k)}$ and (T2) holds, then
$
 \min\{\dist(E,D^u_i(x_b)):E\subset I_b,\ \dim E=d-s_i\}
 \leq\delta.
$
\end{enumerate}
The algorithm \emph{succeeds} at $b$ if (T1)-(T3) hold,
and \emph{fails} otherwise.  If it succeeds at $b$, denote
\begin{equation}
\label{eq:choice-rule}
 E^u_b:=\begin{cases}
 I_b & \text{if }x_b\notin O^{(k)},\\
 \text{a subspace of }I_b\text{ of dimension }d-s_i\text{ nearest
 to }D^u_i(x_b) & \text{if }x_b\in O_i^{(k)};
 \end{cases}
\end{equation}
the minimum in (T3) is attained by compactness of the Grassmannian.
For fixed $k$, if the minimizer is not unique, we fix one by a rule depending only on $x_b$ and $I_b$.
The algorithm succeeds at every leaf $b$: the product in
\eqref{eq:Theta} has no factors, so (T1) holds, and $I_b=T_{x_b}M$
implies (T2) and (T3).  At a leaf it defines $E^u_b=D^u_i(x_b)$ if
$x_b\in O_i^{(k)}$ and $E^u_b=T_{x_b}M$ otherwise.  

We say that the algorithm
\emph{succeeds on $T$} if it succeeds at every node of $T$.
Then the spaces $E^u_a$,
$a\in T$, satisfy (i)--(iii) with $O_i:=O_i^{(k)}$ and
$\sigma:=\sigma_k$.  Indeed, (i) is the inclusion $E^u_b\subset I_b$
in the definition of $E^u_b$, (ii) is (T1), and (iii) follows from
the definition of $E^u_b$ and (T3).  We first prove that there exists
$k\geq k_0$ such that the algorithm succeeds on every finite
preimage tree, and then establish (iv).

\textbf{Step 2.} We prove the following lemma on limits of subspaces satisfying
\eqref{eq:choice-rule}.

\begin{lem}
\label{lem:chosen-limits}
For each $k\geq k_0$, let $b_k$ be a node of a finite preimage tree
$T_k$, and let $E^u_a\subset T_{x_a}M$ be subspaces defined by
\eqref{eq:choice-rule} with parameter $k$ at every node $a\neq b_k$ of
$T_k(b_k)$.  Assume that the number $m$ of the children
$a_{1,k},\ldots,a_{m,k}$ of $b_k$ and their codimensions do not depend
on $k$, that either $x_{b_k}\notin O^{(k)}$ for every $k$, or
$x_{b_k}\in O_i^{(k)}$ for every $k$, with one fixed $i$, and that, as
$k\to\infty$,
\begin{equation}
\label{eq:claim-limits}
 x_{b_k}\to z,\qquad x_{a_{l,k}}\to z_l,\qquad
 E^u_{a_{l,k}}\to F_l,\qquad 1\leq l\leq m.
\end{equation}
Then the following holds.
\begin{enumerate}[label=\textup{(\alph*)},leftmargin=10mm]
\item $F_l\supset\mathcal I^u_{z_l}$ for $1\leq l\leq m$.
\item The algorithm with parameter $k$ succeeds at $b_k$ for all large
$k$.
\item If, in addition, $E^u_{b_k}$ is defined by \eqref{eq:choice-rule}
and $E^u_{b_k}\to E'$, then $E'\supset\mathcal I^u_z$.
\end{enumerate}
\end{lem}

Every node has at most $q$ children.  Hence, by compactness of $M$, for arbitrary nodes $b_k$ with subspaces as
in the first sentence of the lemma, the remaining assumptions hold
along a subsequence.

\begin{proof}[Proof of Lemma~\ref{lem:chosen-limits}]
We first prove that (a) implies (b) and (c).  By (a),
Lemma~\ref{lem:preimage-limits} applies to the points $x_{b_k}$, their
preimages $x_{a_{l,k}}$ and the subspaces $E^u_{a_{l,k}}$; in its
notation, $I_k=I_{b_k}$.  By Lemma~\ref{lem:preimage-limits}(a), the
spaces $Df(x_a)E^u_a$, $p(a)=b_k$, are in general position with
constant $\sigma_\infty$ for all large $k$.  Since
$\sigma_k=1/k<\sigma_\infty$ for all large $k$, \textup{(T1)} holds.
If $x_{b_k}\notin O^{(k)}$ for every $k$, then \textup{(T2)} and
\textup{(T3)} hold, $E^u_{b_k}=I_{b_k}$ in (c), and
Lemma~\ref{lem:preimage-limits}(b) implies $E'\supset\mathcal I^u_z$.
Let $x_{b_k}\in O_i^{(k)}$ for every $k$.  Then $z\in\Lambda_i$, and
Lemma~\ref{lem:preimage-limits}(c) implies \textup{(T2)} and
\textup{(T3)} for all large $k$, since $\delta>0$ is fixed.  In (c),
$E^u_{b_k}$ is a subspace of $I_{b_k}$ of dimension $d-s_i$ nearest to
$D^u_i(x_{b_k})$, and Lemma~\ref{lem:preimage-limits}(c) implies
$E'=\mathcal E^u_z=\mathcal I^u_z$.

We prove (a) by induction on the codimension $r$ of
the nodes $a_{l,k}$.  For $r=0$, the assertion is immediate, since
$F_l=T_{z_l}M$.  The containment in (a) concerns the
limit space at the limit point; no containment
$E^u_{a_{l,k}}\supset\mathcal I^u_{x_{a_{l,k}}}$ is assumed at finite $k$.

\emph{Induction step.} Let $1\leq r\leq d$, assume that
(a) holds for children of codimension less than $r$,
and let $a_{l,k}$ be children of codimension $r$.  By
\eqref{eq:choice-rule}, $E^u_b\subset I_b$ for every node $b$ of
$T_k(a_{l,k})$.  Hence, for every child $a$ of $b$,
\begin{equation}
\label{eq:tree-codim}
 E^u_b\subset Df(x_a)E^u_a,\qquad r_a\leq r_b ,
\end{equation}
\begin{equation}
\label{eq:equal-codim}
 E^u_b=Df(x_a)E^u_a\qquad\text{if }r_a=r_b .
\end{equation}
In each finite tree, starting from $a_{l,k}$, follow children of
codimension $r$ until reaching a node $q_k$ with no child of
codimension $r$.
Denote by $n_k$ the length of the path from $q_k$ to $a_{l,k}$.
All nodes on this path have codimension $r$, so
\eqref{eq:equal-codim} implies
\begin{equation}
\label{eq:path-transport}
 E^u_{a_{l,k}}=Df^{n_k}(x_{q_k})E^u_{q_k}.
\end{equation}
By \eqref{eq:tree-codim} and the choice of $q_k$, every child of $q_k$
has codimension less than $r$.  Passing to a subsequence, we may assume
that the nodes $q_k$ satisfy the assumptions of the lemma in place of
$b_k$, with $x_{q_k}\to y$, and that $E^u_{q_k}\to E'$.  By the
induction hypothesis, (a) holds for the nodes $q_k$.  Hence (c) implies
$E'\supset\mathcal I^u_y$.

Finally, we apply Lemma~\ref{lem:long-segments} to the orbit segments
from $x_{q_k}$ to $x_{a_{l,k}}$.  Their initial spaces have dimension
$d-r<d$ and converge to $E'\supset\mathcal I^u_y$.  Relations \eqref{eq:path-transport} and
\eqref{eq:claim-limits} imply
$$
 Df^{n_k}(x_{q_k})E^u_{q_k}=E^u_{a_{l,k}}\to F_l,
 \qquad x_{a_{l,k}}\to z_l.
$$
Consequently, $F_l\supset\mathcal I^u_{z_l}$, including the case when the lengths
$n_k$ are unbounded.  This completes the induction step and proves
Lemma~\ref{lem:chosen-limits}.
\end{proof}

\textbf{Step 3.} We prove that there is $k\geq k_0$ such that the
algorithm succeeds on every finite preimage tree.  Assume the contrary.
Then for every $k\geq k_0$ there are a finite preimage tree $T_k$ and a
node $o_k$ of $T_k$ such that the algorithm fails at $o_k$ and succeeds
at every other node of $T_k(o_k)$.  Passing to a subsequence, we may
assume that the nodes $b_k:=o_k$ satisfy the assumptions of
Lemma~\ref{lem:chosen-limits}.  By Lemma~\ref{lem:chosen-limits}(b),
the algorithm succeeds at $o_k$ for all large $k$, which contradicts
the choice of $o_k$.
Hence there is $k\geq k_0$ for which the algorithm succeeds on every
finite preimage tree.  

\textbf{Step 4.} We prove (iv) by induction from the leaves.
At a leaf $b$ with $x_b\in\Lambda_i$, the algorithm defines
$E^u_b=D^u_i(x_b)$, and (N2) implies $E^u_b=\mathcal E^u_{x_b}$.

Let $b$ be a non-leaf node with $x_b\in\Lambda_i$.  If there is a child $a$
of $b$ satisfying $x_a\in\Lambda_i$, then the induction hypothesis,
Proposition~\ref{prop:basic-piece-splitting}, and (i) imply
$
 E^u_b\subset Df(x_a)E^u_a=\mathcal E^u_{x_b}.
$
By (iii), both spaces have dimension $d-s_i$, so they are equal.

Suppose that $x_a\notin\Lambda_i$ for every child $a$ of $b$.
Since $x_b\in\Lambda_i=f(\Lambda_i)$, there is $x_c\in\Lambda_i$
with $f(x_c)=x_b$.  Add a new leaf $c$, labelled by $x_c$,
as a child of $b$.
Its label differs from those of the existing children, so the
enlarged tree is a finite preimage tree.  By Step~3, the
algorithm succeeds on the enlarged tree.  It makes the same choices
on the original child subtrees, and (T2) holds at $b$.  The leaf case of (iv) and the
$Df$-invariance of $\mathcal E^u$ on $\Lambda_i$ imply
$Df(x_c)E^u_c=\mathcal E^u_{x_b}$.  Denote
by $I_b$ the intersection for the original tree.  Then the
intersection for the enlarged tree is $I_b\cap\mathcal E^u_{x_b}$,
and (T2) implies
$\dim(I_b\cap\mathcal E^u_{x_b})\geq d-s_i=\dim\mathcal E^u_{x_b}$.
Hence $\mathcal E^u_{x_b}\subset I_b$.  By (N2),
$D_i^u(x_b)=\mathcal E^u_{x_b}$.  Therefore, on the original tree,
the algorithm defines $E^u_b=\mathcal E^u_{x_b}$.
This proves (iv) and completes the proof of
Lemma~\ref{prop:tree-unstable}.
\end{proof}

\begin{remark}
\label{rem:where-TC-used}
The trees $T_k$ in Steps~2--3 do not need to converge;
Lemma~\ref{lem:long-segments} handles unbounded path lengths.
\end{remark}

\subsection{Stable complements and estimates on finite trees}
\label{sec:tree-splittings}

Fix a small $\delta>0$ such that every subspace of $T_xM$,
$x\in\overline V_i$, of dimension $d-s_i$ and at distance at most
$\delta$ from $D^u_i(x)$ is contained in the cone $\mathcal C^u_x$ of
Proposition~\ref{lem:nbhds}.  Let $O_i$
and $\sigma$ be given by Lemma~\ref{prop:tree-unstable} for
this $\delta$, denote $O:=\bigcup_iO_i$ and let $\tau(O)$ be a Birkhoff
number of $O$.  We call an edge $a\to p(a)$
\emph{internal} if its two labels lie in the same $O_i$, and
\emph{exceptional} otherwise.  Call a maximal consecutive block of
labels in one $O_i$ a \emph{run}.  By (N1), every exceptional edge
has an endpoint outside $O$, and distinct runs are separated by
a label outside $O$.  Hence, along every path,
\begin{equation}
\label{eq:tree-path-count}
 \#\{\text{exceptional edges}\}\leq2\tau(O),\qquad
 \#\{\text{runs}\}\leq\tau(O)+1 .
\end{equation}

\begin{lem}
\label{prop:tree-splittings}
Assume $f$ satisfies $\AAs$ and $\TCf$.  Then there are constants $C\geq1$ and
$0<\lambda<1$ such that every finite preimage tree carries
subspaces $E^s_a,E^u_a\subset T_{x_a}M$ with the following
properties.
\begin{enumerate}[label=\textup{(\alph*)},leftmargin=10mm]
\item $T_{x_a}M=E^s_a\oplus E^u_a$, and the two projections have
norms at most $C$.
\item $Df(x_a)E^s_a\subset E^s_{p(a)}$ and
$(Df(x_a))^{-1}E^u_{p(a)}\subset E^u_a$ for every node $a$ other
than the root.
\item For every path $a_n,\ldots,a_0$ of length $n$,
\[
 \norm{Df^n(x_{a_n})|_{E^s_{a_n}}}\leq C\lambda^n,
 \qquad
 \norm{(Df^n(x_{a_n}))^{-1}|_{E^u_{a_0}}}\leq C\lambda^n .
\]
\item The spaces $E^u_a$ satisfy \textup{(i)--(iv)} of
Lemma~\ref{prop:tree-unstable}.
\item If $x_a\in\Lambda_i$, then $E^s_a=\mathcal E^s_{x_a}$.
\end{enumerate}
\end{lem}

\begin{proof}
Let $E^u_a$ be the spaces of Lemma~\ref{prop:tree-unstable}.
Then (d) holds, and property (i) of that lemma is the second
inclusion in (b).

\emph{Stable complements.}  At the root $o$, choose
$E^s_o:=\mathcal E^s_{x_o}$ if $x_o\in\Omega(f)$, and
$E^s_o:=(E^u_o)^\perp$ otherwise.  In both cases, condition (a) is satisfied for $o$.  We proceed to define $E^s$ by going from the root to the leaves. If
$E^s_b$ is defined and $p(a)=b$, define
$$
 F:=(Df(x_a))^{-1}E^s_b,\qquad J:=F\cap E^u_a,\qquad
 E^s_a:=F\cap J^\perp .
$$
Equivalently, $E^s_a$ is the orthogonal projection of $(E^u_a)^\perp$
onto $F$.
Since $E^s_b\oplus E^u_b=T_{x_b}M$ and $(Df(x_a))^{-1}E^u_b\subset E^u_a$,
we conclude $F+E^u_a=T_{x_a}M$.  Hence $E^s_a\oplus E^u_a=T_{x_a}M$
and $Df(x_a)E^s_a\subset E^s_b$.

For a node $a$, let $P_a$ be the projection onto $E^s_a$ along
$E^u_a$.  If $p(a)=b$ and $v\in T_{x_a}M$, then $P_av$ is the
orthogonal projection of $(Df(x_a))^{-1}P_bDf(x_a)v$ onto $E^s_a$.  Hence \eqref{eq:a*} implies
\begin{equation}
\label{eq:projection-pullback}
 \norm{P_a}\leq a_*^2\norm{P_b} .
\end{equation}

\emph{Passage near a basic piece.} Let $a_h,\ldots,a_0$ be a path of $h\geq1$
internal edges in $O_i$.  By Lemma~\ref{prop:tree-unstable}(iii)
and the choice of $\delta$, the unstable spaces on this path have
dimension $d-s_i$ and are contained in the cones $\mathcal C^u$.
For every edge
$a\to b$ on the path, the inclusion
$(Df(x_a))^{-1}E^u_b\subset E^u_a$ is therefore an equality, so
$Df(x_a)E^u_a=E^u_b$.  Hence $J=0$ and
$E^s_a=(Df(x_a))^{-1}E^s_b$.
Applying Proposition~\ref{lem:transported-complements} to the orbit segment
$x_{a_h},\ldots,x_{a_0}$, with $U_j=E^u_{a_{h-j}}$ and endpoint
complement $S_h=E^s_{a_0}$, we obtain estimates
\eqref{eq:run-estimates} for this path, with
$P_0=P_{a_h}$ and $P_h=P_{a_0}$.

\emph{Uniform estimates.}  Let $K$ be the constant in
Proposition~\ref{lem:transported-complements}.
By (N2) and \eqref{eq:run-estimates}, along a run
$a_h,\ldots,a_0$ we have
$
 \norm{P_{a_h}}\leq c^2K(1+c^2\norm{P_{a_0}}).
$
For an exceptional edge we use \eqref{eq:projection-pullback}.
The root projections are uniformly bounded by their construction
and Proposition~\ref{prop:basic-piece-splitting}.
By \eqref{eq:tree-path-count}, every path has at most $2\tau(O)$
exceptional edges and $\tau(O)+1$ runs.
Hence all $P_a$ are uniformly bounded, independently of the tree depth.
Since $\norm{\Id-P_a}\leq1+\norm{P_a}$, (a) follows
with a constant $C_1\geq1$ independent of the tree.

Denote $C_{\mathrm{run}}:=c^4KC_1$.
The bound $\norm{P_a}_*\leq c^2C_1$, condition (N2) and the last
two inequalities in \eqref{eq:run-estimates} imply that, along
a run $a_h,\ldots,a_0$ of length $h$,
$$
 \norm{Df^h(x_{a_h})|_{E^s_{a_h}}}\leq C_{\mathrm{run}}\vartheta^h,\qquad
 \norm{(Df^h(x_{a_h}))^{-1}|_{E^u_{a_0}}}\leq C_{\mathrm{run}}\vartheta^h.
$$
By \eqref{eq:a*}, both operator norms along an exceptional
edge are at most $a_*$.
For a path of length $n$ with $r$ runs and $e$ exceptional
edges, using (b) and multiplying these estimates, we obtain the bound
$
 C_{\mathrm{run}}^r a_*^e\vartheta^{n-e}
 =C_{\mathrm{run}}^r(a_*/\vartheta)^e\vartheta^n.
$
Since $r\leq\tau(O)+1$ and $e\leq2\tau(O)$, (c) follows with
$\lambda:=\vartheta$ and a constant $C\geq C_1$ independent of the tree.
This argument is similar to \cite{BergerKocsard}.

\emph{Native stable spaces.}  Let $x_a\in\Lambda_i$.  By invariance
of $\Lambda_i$, every label on the path from $a$ to the root $o$
belongs to $\Lambda_i$.  Along each edge $b\to p(b)$ of this path,
both stable spaces have dimension $s_i$ by (a) and (d).  Hence (b)
and nonsingularity imply
$
 E^s_b=(Df(x_b))^{-1}E^s_{p(b)}.
$
Starting with $E^s_o=\mathcal E^s_{x_o}$ and using Proposition~\ref{prop:basic-piece-splitting},
we obtain $E^s_a=\mathcal E^s_{x_a}$.  This proves (e) and completes
the proof of Lemma~\ref{prop:tree-splittings}.
\end{proof}

\subsection{Descent and local liftability}
\label{sec:descent}

The spaces of Lemma~\ref{prop:tree-splittings} depend on the
tree.  We use a compactness argument to construct a family of splittings on $M$.

\begin{proof}[Proof of Lemma~\ref{lem:AA-TC-GHlift}]
Every orbit segment $x,f(x),\ldots,f^n(x)$ with $x\in\Omega(f)$
is a finite preimage tree, even when labels repeat.
By Lemma~\ref{prop:tree-splittings}(d),(e), its spaces are
the native spaces, so the estimates in (c) hold there with the
same constants $C,\lambda$.  Denote $C':=C^2$.

For $x\in M$ let $\mathcal X_x$ be the
set of pairs $(S,E)$ of subspaces with $T_xM=S\oplus E$ whose two
projections have norms at most $C$.  It is a compact subset of the
finite disjoint union of products of Grassmannians.  Let us equip
$\mathcal X:=\prod_{x\in M}\mathcal X_x$ with the product topology.
By Tychonoff's theorem, $\mathcal X$ is compact.

For $x\in M$ and $n\geq1$, let $\mathcal A_{x,n}\subset\mathcal X$
be the set of all families $(E^s_z,E^u_z)_{z\in M}$ such that
$$
 Df(x)E^s_x\subset E^s_{f(x)},\qquad
 (Df(x))^{-1}E^u_{f(x)}\subset E^u_x,
$$
$$
 \norm{Df^n(x)|_{E^s_x}}\leq C'\lambda^{\,n},\qquad
 \norm{(Df^n(x))^{-1}|_{E^u_{f^n(x)}}}\leq C'\lambda^{\,n},
$$
and the spaces $Df(z)E^u_z$, $z\in f^{-1}(x)$, are in general
position with the constant $\sigma$ of
Lemma~\ref{prop:tree-unstable}.
The set $\mathcal A_{x,n}$ is closed in $\mathcal X$.
Indeed, its defining conditions involve only finitely many
coordinates.  Inclusions and norm inequalities are closed conditions
in the Grassmannians.  By Proposition~\ref{lem:general-position}(c),
general position with constant $\sigma$ is also preserved
under limits.

 Fix $k\geq1$, points
$x_1,\ldots,x_k\in M$ and integers $n_1,\ldots,n_k\geq1$.
Let us prove that
\begin{equation}\label{eq:descent-finite-intersection}
 \bigcap_{j=1}^k\mathcal A_{x_j,n_j}\neq\emptyset .
\end{equation}
Define the finite set 
$
 Y:=\bigcup_{j=1}^k
 \left(\{f^r(x_j):0\leq r\leq n_j\}\cup f^{-1}(x_j)\right) \subset M.
$
Join $x$ to $f(x)$ by an edge whenever both belong to $Y$.
Every vertex of this graph has at most one outgoing edge.
Hence every connected
component is either a tree, directed toward a root, or consists of
one periodic orbit with trees attached to its points.
We treat the components separately.  For $x\notin Y$, take
$(E^s_x,E^u_x)=(T_xM,0)\in\mathcal X_x$.

\emph{A component which is a tree.}  With the points as labels it is
a finite preimage tree in which different nodes have
different labels.  By Lemma~\ref{prop:tree-splittings}
we obtain pairs $(E^s_x,E^u_x)\in\mathcal X_x$ at its points.
For each $x_j$ in this component, the inclusions and the estimates
defining $\mathcal A_{x_j,n_j}$ hold by (b) and (c), since
$x_j,\ldots,f^{n_j}(x_j)$ is a path of the tree and $C\leq C'$.
All preimages of $x_j$ belong to $Y$ and are the children of $x_j$.
The general-position requirement follows from Lemma~\ref{prop:tree-splittings}(d).

\emph{A component containing a periodic orbit.}  Let
$z_0=z,\ z_1=f(z),\ \ldots,\ z_N=z$ be the periodic orbit
contained in a basic piece $\Lambda_i$.  Split the node $z$ into
two nodes with the same label $z$: a root
$z^{\mathrm r}$, which keeps all incoming edges of $z$, and a leaf
$z^{\ell}$, which keeps the outgoing edge to $z_1$.  The result is a
finite preimage tree with root $z^{\mathrm r}$, containing
the path $z^\ell,z_1,\ldots,z_{N-1},z^{\mathrm r}$;
see Figure~\ref{fig:cycle-cut}.
For $N=1$, this path consists of the single edge
$z^\ell\to z^{\mathrm r}$.

\begin{figure}[ht]
\centering
\begin{tikzpicture}[x=1cm,y=1cm,
  every node/.style={font=\small},
  orbit/.style={->,>=stealth,semithick},
  branch/.style={->,>=stealth,draw=black!55},
  vertex/.style={circle,fill=black,inner sep=1.5pt},
  twig/.style={circle,fill=black!55,inner sep=1.2pt},
  copy/.style={circle,draw=black,fill=white,semithick,inner sep=2.2pt}]
 \node[copy,label=right:$z$] (Lz) at (2.2,1.1) {};
 \node[vertex,label=below right:$z_1$] (Lone) at (3.6,-0.1) {};
 \node[vertex,label=below left:$z_{N-1}$] (Llast) at (0.8,-0.1) {};
 \node (Ldots) at (2.2,-1.2) {$\cdots$};
 \draw[orbit] (Lz) to[bend left=12] (Lone);
 \draw[orbit] (Lone) to[out=-100,in=0] (Ldots);
 \draw[orbit] (Ldots) to[out=180,in=-80] (Llast);
 \draw[orbit] (Llast) to[bend left=12] (Lz);
 \node[twig] (La) at (2.2,2.0) {};
 \node[twig] (Lb) at (1.6,2.7) {};
 \node[twig] (Lc) at (2.8,2.7) {};
 \node[twig] (Ld) at (4.6,0.5) {};
 \draw[branch] (Lb)--(La);
 \draw[branch] (Lc)--(La);
 \draw[branch] (La)--(Lz);
 \draw[branch] (Ld)--(Lone);
 \node at (2.2,-1.9) {(a) Original component};
 \node at (5.9,0.2) {$\Longrightarrow$};
 \node[font=\scriptsize] at (5.9,0.65) {split $z$};
 \begin{scope}[xshift=7.1cm]
  \node[copy,label=below:$z^\ell$] (Rleaf) at (0,0) {};
  \node[vertex,label=below:$z_1$] (Rone) at (1.25,0) {};
  \node (Rdots) at (2.4,0) {$\cdots$};
  \node[vertex,label=below:$z_{N-1}$] (Rlast) at (3.65,0) {};
  \node[copy,label=below:$z^{\mathrm r}$] (Rroot) at (5.05,0) {};
  \draw[orbit] (Rleaf)--(Rone);
  \draw[orbit] (Rone)--(Rdots);
  \draw[orbit] (Rdots)--(Rlast);
  \draw[orbit] (Rlast)--(Rroot);
  \node[twig] (Ra) at (5.05,1.2) {};
  \node[twig] (Rb) at (4.45,1.9) {};
  \node[twig] (Rc) at (5.65,1.9) {};
  \node[twig] (Rd) at (1.25,1.2) {};
  \draw[branch] (Rb)--(Ra);
  \draw[branch] (Rc)--(Ra);
  \draw[branch] (Ra)--(Rroot);
  \draw[branch] (Rd)--(Rone);
  \node[font=\scriptsize] at (0,-0.75) {leaf};
  \node[font=\scriptsize] at (5.05,-0.75) {root};
  \node at (2.65,-1.9) {(b) Resulting tree};
 \end{scope}
\end{tikzpicture}
\caption{Replacing a periodic component by a finite preimage tree.
Arrows follow $f$; dots abbreviate the intervening part of the orbit.}
\label{fig:cycle-cut}
\end{figure}
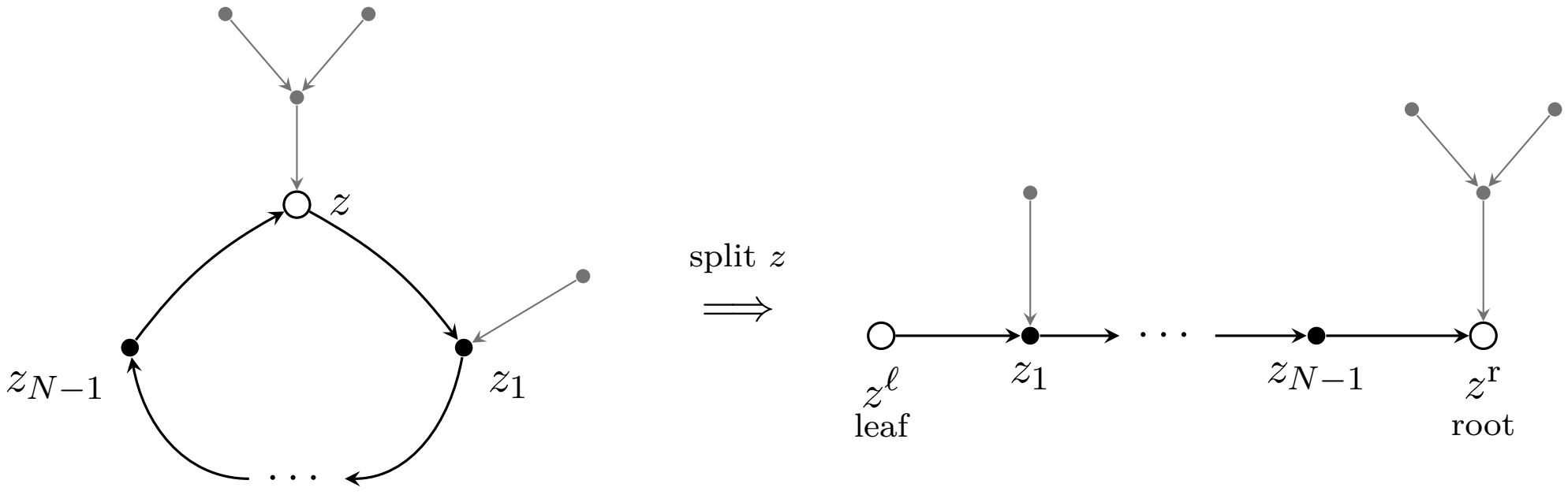

By Lemma~\ref{prop:tree-splittings}(d),(e) applied to the resulting
tree, every node on the path from $z^\ell$ to $z^{\mathrm r}$ carries
the native splitting.  In particular, both copies of $z$ carry the pair
$(\mathcal E^s_z,\mathcal E^u_z)$.  Identifying them therefore defines
a pair $(E^s_x,E^u_x)\in\mathcal X_x$ at every point of the component.
The inclusions follow from Lemma~\ref{prop:tree-splittings}(b),
and the general-position condition follows from part~(d).
When $x_j=z$, we apply part~(d) at $z^{\mathrm r}$, whose children
have precisely the labels in $f^{-1}(z)$.
Consider an orbit segment $x,f(x),\ldots,f^n(x)$ in the component.
It splits into at most two parts: a path of the resulting tree
and a segment on the periodic orbit.
By Lemma~\ref{prop:tree-splittings}(c) and the estimates on
the native spaces, both operator norms on each part of length $m$
are at most $C\lambda^m$.  Multiplying these bounds using
Lemma~\ref{prop:tree-splittings}(b) and $C\geq1$, we obtain
$$
 \norm{Df^n(x)|_{E^s_x}}\leq C^2\lambda^n=C'\lambda^n,\qquad
 \norm{(Df^n(x))^{-1}|_{E^u_{f^n(x)}}}\leq C^2\lambda^n=C'\lambda^n.
$$

Together with the pairs chosen outside $Y$, the families constructed
on all components form an element of $\mathcal X$ belonging to every
$\mathcal A_{x_j,n_j}$.
This proves \eqref{eq:descent-finite-intersection}.

Since the sets $\mathcal A_{x,n}$ are closed in the compact space
$\mathcal X$, \eqref{eq:descent-finite-intersection} implies
$
 \bigcap_{x\in M}\bigcap_{n\geq1}\mathcal A_{x,n}\neq\emptyset .
$
Choose a family $(E^s_x,E^u_x)_{x\in M}$ in this intersection.
By the definition of $\mathcal A_{x,n}$, this family satisfies
(GH2), (GH3) and the uniform general-position condition.  Membership in
$\mathcal X$ implies (GH1) with constant $C\leq C'$.

By Corollary~\ref{cor:reduction}, the family
satisfies (GH-Lift) with constant $C'/\sigma$.  Enlarging the common
constant to $\max\{C',C'/\sigma\}$ preserves (GH1)--(GH3).  Thus the family is a
locally liftable generalized hyperbolic structure with this constant
and rate $\lambda$, and $f$ satisfies $\GHlift$.
Lemma~\ref{lem:AA-TC-GHlift} is proved.
\end{proof}

\section{Linear solvability on finite preimage trees}
\label{sec:joint-finite-trees}

This section carries out Step~1 of the scheme of the proof of
Theorem~\ref{thm:main}.
Here we prove Lemma~\ref{lem:joint-linear-trees}: the inhomogeneous
linear equation on a full finite preimage tree has a linear
solution operator with a bound independent of the depth.
This method continues the author's earlier work on shadowing
\cite{PilyuginTikhomirov,TikhomirovHolder,TikhomirovSkewProducts,MonakovTikhomirov}.

Throughout this section $f:M\to M$ is a nonsingular $C^1$ map satisfying $\GHlift$.
We use the notation of Section~\ref{sec:plan}, the full preimage
trees of Definition~\ref{def:preimage-tree}, and the derivative
bound~$a_*$ of \eqref{eq:a*}.

For $N\geq1$ and $y\in M$ define the products
$$
 Z_f(y):=\prod_{(j,x)\in\Tree_N^f(y)}T_xM,\qquad \qquad  
 \Xi_f(y):=\prod_{\substack{(j,x)\in\Tree_N^f(y), j\geq1}}T_{f(x)}M,
$$
with the maximum norms; we omit $N$ from the notation.  We denote by
$v_{(j,x)}$ the component of an element $v$ of these spaces at the
node $(j,x)$.
The factors of $\Xi_f(y)$ are indexed by the nonroot nodes.
Define the \emph{tree operator}
$\Eop_f(y):Z_f(y)\to\Xi_f(y)$ by
\begin{equation}
\label{eq:tree-operator}
 (\Eop_f(y)v)_{(j,x)}:=v_{(j-1,f(x))}-Df(x)v_{(j,x)},
 \qquad (j,x)\in\Tree_N^f(y),\ j\geq1 .
\end{equation}
The equation $\Eop_f(y)v=w$ is the \emph{inhomogeneous linear
equation on the tree}.  For a diffeomorphism the preimage tree is a
chain, and this is the classical inhomogeneous linear equation along an
orbit \cite{Maizel,Coppel,Pliss,PilyuginCL,ChiconeLatushkin}.

Every point $x\in M$ is a node of level $j$ of the tree with root
$f^j(x)$, for each $0\leq j\leq N$, and the components of the
solutions at these $N+1$ nodes may be different.  Thus solutions on
the trees do not define a
single vector field on $M$; we resolve this issue in
Section~\ref{sec:compatible-local-selection} by averaging over the
levels.

\begin{lem}
\label{lem:joint-linear-trees}
Let $(E^s_x,E^u_x)_{x\in M}$ be a locally liftable generalized
hyperbolic structure for $f$ with constants $C$ and $\lambda$.  There
is a constant $L_{\mathrm{tree}}\geq1$, depending only on $d$, $a_*$,
$C$ and $\lambda$, such that for every $N\geq1$ and every $y\in M$
the tree operator $\Eop_f(y)$ has a linear right inverse
$
 \Rop_f^0(y):\Xi_f(y)\longrightarrow Z_f(y)
$
satisfying
\begin{equation}
\label{eq:joint-exact-tree-solver}
 \Eop_f(y)\Rop_f^0(y)=\Id,\qquad
 \norm{\Rop_f^0(y)}\leq L_{\mathrm{tree}} .
\end{equation}
\end{lem}

We construct the stable components by a recursion from the leaves to the
root; they solve the equation up to errors $\zeta_{(j,x)}$ in the control
spaces $\Kc_x$.  The unstable components are constructed by a recursion
from the root to the leaves and absorb these errors.

\begin{proof}[Proof of Lemma~\ref{lem:joint-linear-trees}]
Let us construct a linear right inverse satisfying
\eqref{eq:joint-exact-tree-solver}.  Define
\begin{equation}
\label{eq:joint-index-constants}
 L_0:=0,\qquad
 L_\ell:=C^2a_*L_{\ell-1}+\frac{C^3}{1-\lambda},
 \qquad 1\leq\ell\leq d,
\end{equation}
and denote
\begin{equation}
\label{eq:joint-solver-constants}
 L_s:=L_d,\qquad
 L_u:=\frac{C}{1-\lambda}\bigl((1+a_*)L_s+a_*\bigr),\qquad
 L_{\mathrm{tree}}:=L_s+L_u .
\end{equation}
We use the projections $P_x$ of (GH1) and the right inverses
$\Sigma_y$ fixed in Definition~\ref{def:local-liftability}.
Fix $N\geq1$, $y\in M$, and $w\in\Xi_f(y)$.

\textbf{Step 1.} Let us construct the stable components and prove
\eqref{eq:joint-control} and \eqref{eq:joint-stable-estimate}.
Proceeding from the leaves to the root, define for every node
$(j,z)\in\Tree_N^f(y)$
\begin{equation}
\label{eq:joint-stable-recursion}
 v^s_{(j,z)}:=
 \begin{cases}
  0,&\text{if }j=N,\\
  \Sigma_z\Bigl(
   \bigl(Df(x)v^s_{(j+1,x)}+P_zw_{(j+1,x)}+\Kc_x\bigr)_{x\in f^{-1}(z)}
  \Bigr),&\text{if }j<N.
 \end{cases}
\end{equation}
Condition~(GH2) implies that the argument of $\Sigma_z$ belongs
to the product in \eqref{eq:star-map}, and hence $v^s_{(j,z)}\in E^s_z$.
The identity $\Upsilon_z\Sigma_z=\Id$ implies
\begin{equation}
\label{eq:joint-control}
 \zeta_{(j,x)}:=v^s_{(j-1,f(x))}-Df(x)v^s_{(j,x)}-P_{f(x)}w_{(j,x)}\in\Kc_x,
 \qquad (j,x)\in\Tree_N^f(y),\ j\geq1 .
\end{equation}

We prove by induction on $\ell$ that for every node $(j,z)$
\begin{equation}
\label{eq:joint-stable-index-bound}
 \abs{v^s_{(j,z)}}\leq L_\ell \norm w
 \qquad\text{whenever }d^s(z)\leq\ell.
\end{equation}
For $\ell=0$, we have $E^s_z=0$ and $v^s_{(j,z)}=0$.
Assume the assertion holds for $\ell-1$, and fix a node $(m,z)$ with
$d^s(z)=\ell$.  By \eqref{eq:index-budget}, a point of index
$\ell>0$ has at most one preimage of the same index.
For such a preimage $x$, equation~\eqref{eq:control-decomposition}
implies $\Kc_x=0$.  Hence \eqref{eq:joint-control} implies
\begin{equation}
\label{eq:joint-equal-index-recursion}
 v^s_{(j-1,f(x))}=Df(x)v^s_{(j,x)}+P_{f(x)}w_{(j,x)}
 \qquad\text{if }d^s(x)=d^s(f(x)).
\end{equation}
Starting at $z_0=z$, follow the preimage of index $\ell$ as long as
it exists and the level is less than $N$.  This defines nodes
$(m,z_0),\ldots,(m+n,z_n)$, where $f(z_{i+1})=z_i$, such that either
$m+n=N$, or $m+n<N$ and all preimages of $z_n$ have index less than
$\ell$.
In the latter case, \eqref{eq:joint-stable-recursion},
conditions~(GH-Lift), (GH1), and \eqref{eq:a*}, together with the
induction hypothesis, imply
\begin{equation}
\label{eq:joint-terminal-bound}
 \abs{v^s_{(m+n,z_n)}}
 \leq C\max_{x\in f^{-1}(z_n)}
       \bigl(a_*\abs{v^s_{(m+n+1,x)}}+C\norm w\bigr)
 \leq C\bigl(a_*L_{\ell-1}+C\bigr)\norm w.
\end{equation}
The same bound holds if $m+n=N$, since $v^s_{(N,z_n)}=0$.
Iterating \eqref{eq:joint-equal-index-recursion}, we obtain
$$
 v^s_{(m,z)}=Df^n(z_n)v^s_{(m+n,z_n)}
       +\sum_{i=0}^{n-1}Df^i(z_i)P_{z_i}w_{(m+i+1,z_{i+1})}.
$$
By (GH1), (GH3), \eqref{eq:joint-index-constants} and \eqref{eq:joint-terminal-bound}, we conclude that
$$
 \abs{v^s_{(m,z)}}
 \leq\left(C^2\lambda^n(a_*L_{\ell-1}+C)
        +C^2\sum_{i=0}^{n-1}\lambda^i\right)\norm w
 \leq\left(C^2a_*L_{\ell-1}
        +C^3\sum_{i=0}^{n}\lambda^i\right)\norm w
 \leq L_\ell \norm w.
$$
The induction hypothesis  implies
\eqref{eq:joint-stable-index-bound} for nodes $(j,z)$ with
$d^s(z)<\ell$.
This completes the induction.  Taking $\ell=d$ and using
\eqref{eq:joint-solver-constants}, we obtain
\begin{equation}
\label{eq:joint-stable-estimate}
 \abs{v^s_{(j,x)}}\leq L_s\norm w\qquad\text{at every node }(j,x).
\end{equation}
This proves the required properties of the stable components.

\textbf{Step 2.} Let us construct the unstable components and estimate
them.  Proceeding from the root to the leaves, define for every node
$(j,x)$
\begin{equation}
\label{eq:joint-unstable-recursion}
 v^u_{(j,x)}:=
 \begin{cases}
  0,&\text{if }j=0,\\
  (Df(x))^{-1}\bigl(v^u_{(j-1,f(x))}+\zeta_{(j,x)}-Q_{f(x)}w_{(j,x)}\bigr),
  &\text{if }j\geq1.
 \end{cases}
\end{equation}
For $j\geq1$ using \eqref{eq:joint-control} denote
$$
 \eta_{(j,x)}:=(Df(x))^{-1}\bigl(\zeta_{(j,x)}-Q_{f(x)}w_{(j,x)}\bigr)
 =(Df(x))^{-1}\bigl(v^s_{(j-1,f(x))}-w_{(j,x)}\bigr)-v^s_{(j,x)}.
$$
Definition~\ref{def:local-liftability}
and (GH2) imply $\zeta_{(j,x)}-Q_{f(x)}w_{(j,x)}\in Df(x)E^u_x$, and hence
$\eta_{(j,x)}\in E^u_x$.
Moreover, \eqref{eq:a*} and \eqref{eq:joint-stable-estimate} imply
\begin{equation}
\label{eq:joint-corrected-bound}
 \abs{\eta_{(j,x)}}\leq a_*(L_s+1)\norm w+L_s\norm w
 =\bigl((1+a_*)L_s+a_*\bigr)\norm w .
\end{equation}
Iterating \eqref{eq:joint-unstable-recursion} along the path from a node
$(j,x)$ to the root and denoting $x_i:=f^i(x)$, we obtain
$$
 v^u_{(j,x)}=\sum_{i=0}^{j-1}(Df^i(x))^{-1}\eta_{(j-i,x_i)} .
$$
Since $\eta_{(j-i,x_i)}\in E^u_{x_i}$ and $C\geq1$, condition (GH3),
\eqref{eq:joint-corrected-bound} and \eqref{eq:joint-solver-constants}
imply
\begin{equation}
\label{eq:joint-unstable-estimate}
 \abs{v^u_{(j,x)}}
 \leq C\sum_{i=0}^{j-1}\lambda^i
       \bigl((1+a_*)L_s+a_*\bigr)\norm w
 \leq L_u\norm w
 \qquad\text{at every node }(j,x).
\end{equation}

\textbf{Step 3.} Let us prove that the map $\Rop_f^0(y)w:=v$, where
$v:=v^s+v^u$, satisfies \eqref{eq:joint-exact-tree-solver}.
Relations \eqref{eq:joint-control} and
\eqref{eq:joint-unstable-recursion} imply
$$
 v_{(j-1,f(x))}-Df(x)v_{(j,x)}
 =\bigl(P_{f(x)}w_{(j,x)}+\zeta_{(j,x)}\bigr)
  +\bigl(Q_{f(x)}w_{(j,x)}-\zeta_{(j,x)}\bigr)
 =w_{(j,x)}.
$$
By \eqref{eq:tree-operator}, we have $\Eop_f(y)v=w$.  The recursions
\eqref{eq:joint-stable-recursion} and \eqref{eq:joint-unstable-recursion}
are linear in $w$, since the maps $\Sigma_z$, $P_z$ and $Q_z$ are fixed.
Hence $\Rop_f^0(y)$ is a linear right inverse of $\Eop_f(y)$.
Inequalities \eqref{eq:joint-stable-estimate} and
\eqref{eq:joint-unstable-estimate} imply
$\norm v\leq(L_s+L_u)\norm w=L_{\mathrm{tree}}\norm w$, which proves
\eqref{eq:joint-exact-tree-solver}.
By \eqref{eq:joint-index-constants} and \eqref{eq:joint-solver-constants},
$L_{\mathrm{tree}}$ depends only on $d$, $a_*$, $C$ and $\lambda$.
Lemma~\ref{lem:joint-linear-trees} is proved.
\end{proof}

\begin{remark}
\label{rem:chains-and-trees}
The vectors $\zeta_{(j,x)}$ distinguish trees from chains.  If $f$ is a
diffeomorphism, one can define
$v^s_{(j-1,f(x))}:=Df(x)v^s_{(j,x)}+P_{f(x)}w_{(j,x)}$.  Then $\zeta_{(j,x)}=0$,
and $v^s$ and $v^u$ are the classical Perron sums of the stable and
unstable components of $w$.

\end{remark}

\section{Compatible approximate solutions}
\label{sec:compatible-tree-solvability}

This section carries out Step~2 of the scheme of the proof of
Theorem~\ref{thm:main}.  The main result is
Lemma~\ref{lem:joint-finite-shadowing}: we construct finite families of
continuous fields that approximately solve a system of linear equations,
are compatible under semiconjugacies, and depend Lipschitz continuously on
the displacement field of $K$.  In
Section~\ref{sec:compatible-local-selection}, we average these fields
to obtain cohomological solution operators.

For a continuous map $\alpha:M\to M$ denote by $\alpha^*TM$ the pullback
bundle with the fibers $T_{\alpha(x)}M$, $x\in M$, and by
$\Cz{\alpha^*TM}$ the space of its continuous sections, that is, of
continuous maps $v:M\to TM$ with $v(x)\in T_{\alpha(x)}M$, with the
supremum norm.  For a continuous map $K:M\to M$ denote
$$
 X_K:=\Cz{K^*TM},\qquad Y_K:=\Cz{(f\circ K)^*TM},\qquad
 X:=X_{\Id},\qquad Y:=Y_{\Id}.
$$
Thus $v\in X_K$ has values
$v(x)\in T_{K(x)}M$, and $w\in Y_K$ has values
$w(x)\in T_{f(K(x))}M$.  Denote by $\precomp K$ precomposition
with $K$, both from $X$ to $X_K$ and from $Y$ to $Y_K$:
$
 (\precomp K\,v)(x)=v(K(x)).
$
For $\mathbf w=(w_1,\ldots,w_N)\in(Y_K)^N$ denote
$\norm{\mathbf w}_\infty:=\max_{1\leq j\leq N}\norm{w_j}_\infty$.
Precomposition of a tuple is understood componentwise.
For continuous maps $\alpha_1,\alpha_2:M\to M$ with
$\dist_\infty(\alpha_1,\alpha_2)<4r_0$ and $v\in\Cz{\alpha_1^*TM}$ define
$
 (\tau_{\alpha_1,\alpha_2}v)(x):=\tau_{\alpha_1(x),\alpha_2(x)}v(x).
$
By (G1), $\tau_{\alpha_1,\alpha_2}$ is an isometry onto
$\Cz{\alpha_2^*TM}$.

\begin{lem}
\label{lem:joint-finite-shadowing}
Let $f:M\to M$ be a nonsingular $C^1$ map satisfying $\GHlift$ with constants $C$ and $\lambda$.
Let $L_{\mathrm{tree}}\geq1$ be the constant of
Lemma~\ref{lem:joint-linear-trees}.  For every integer $N\geq1$
and every $\varepsilon>0$,
there are a $C^1$-neighborhood $\mathcal U_1$ of $f$ and
$\rho_1\in(0,r_0)$, sufficiently small that all transports in the
statement of this lemma are well defined.  Every $g\in\mathcal U_1$ is a nonsingular
covering of degree $q=q(f)$.
There is a family of bounded linear maps
$$
 v_j^{g,K}:(Y_K)^N\longrightarrow X_K,\qquad 0\leq j\leq N,
$$
indexed by all $g\in\mathcal U_1$ and all continuous maps $K$ with
$\dist_\infty(K,\Id)<\rho_1$.  For each such $K$, write $K=\exp k$,
where $k(x):=\log_xK(x)$; then
$\norm k_\infty=\dist_\infty(K,\Id)<\rho_1$.
The family has the following properties:
\begin{enumerate}[label=\textup{(\alph*)},leftmargin=10mm]
\item \emph{Approximate solutions and bounds.}  For every
$\mathbf w\in(Y_K)^N$, the finite family of continuous fields
$v_j:=v_j^{g,K}(\mathbf w)$, $0\leq j\leq N$, satisfies the system
of linear equations
\begin{equation}
\label{eq:joint-level-equations}
 \tau_{K(g(x)),f(K(x))}v_{j-1}(g(x))
 -Df(K(x))v_j(x)=w_j(x)+e_j(x),
 \quad 1\leq j\leq N,\ x\in M,
\end{equation}
with fields $e_j\in Y_K$, and
\begin{equation}
\label{eq:joint-level-bounds}
 \max_{0\leq j\leq N}\norm{v_j}_\infty
 \leq L_{\mathrm{tree}}\norm{\mathbf w}_\infty,
 \qquad
 \max_{1\leq j\leq N}\norm{e_j}_\infty
 \leq\varepsilon\norm{\mathbf w}_\infty.
\end{equation}
\item \emph{Compatibility under semiconjugacies.}  If $f\circ K=K\circ g$, then
\begin{equation}
\label{eq:joint-level-covariance}
 v_j^{g,K}(\mathbf w\circ K)
 =v_j^{f,\Id}(\mathbf w)\circ K
 \qquad(\mathbf w\in Y^N,\ 0\leq j\leq N).
\end{equation}
\item \emph{Lipschitz dependence on $K$.}  Define
$\mathcal V_{g,j}(k):Y^N\to X$ by
\begin{equation}
\label{eq:joint-V-flat}
 \mathcal V_{g,j}(k)\mathbf w
 :=\tau_{K,\Id}\,v_j^{g,K}
       \bigl(\tau_{f,f\circ K}w_1,\ldots,\tau_{f,f\circ K}w_N\bigr).
\end{equation}
There is a constant $C_V>0$, independent of $g$, such that
for $\norm{k_1}_\infty,\norm{k_2}_\infty<\rho_1$,
\begin{equation}
\label{eq:joint-V-lipschitz}
 \max_{0\leq j\leq N}
 \norm{\mathcal V_{g,j}(k_1)-\mathcal V_{g,j}(k_2)}
 \leq C_V\norm{k_1-k_2}_\infty.
\end{equation}
\end{enumerate}
The neighborhood $\mathcal U_1$, the radius $\rho_1$ and the constant
$C_V$ may depend on $N$ and $\varepsilon$.
\end{lem}

We prove (a) and (b) in Subsection~\ref{sec:reference-tree-solvers}
by transporting finitely many reference solvers to nearby trees and
gluing them with a partition of unity.  We prove (c) in
Subsection~\ref{sec:joint-level-lipschitz}.

\subsection{Construction and compatibility}
\label{sec:reference-tree-solvers}

Let $N\geq1$, let $g:M\to M$ be a finite covering, and let $K:M\to M$
be a continuous map with $\dist_\infty(K\circ g,f\circ K)<4r_0$.  For
$y\in M$ define
$$
 Z_{g,K}(y):=\prod_{(j,x)\in\Tree_N^g(y)}T_{K(x)}M,\qquad
 \Xi_{g,K}(y):=
 \prod_{\substack{(j,x)\in\Tree_N^g(y), j\geq1}}T_{f(K(x))}M,
$$
with the maximum norms.  As in Section~\ref{sec:joint-finite-trees}, we
omit $N$ from the notation and denote by $v_{(j,x)}$ the component of
an element $v$ of these spaces at the node $(j,x)$.  Define the tree
operator
$\Eop_{g,K}(y):Z_{g,K}(y)\to\Xi_{g,K}(y)$ by
\begin{equation}
\label{eq:joint-perturbed-edge}
 (\Eop_{g,K}(y)v)_{(j,x)}
 :=\tau_{K(g(x)),f(K(x))}v_{(j-1,g(x))}
   -Df(K(x))v_{(j,x)}.
\end{equation}
For $(g,K)=(f,\Id)$ these are the spaces $Z_f(y)$, $\Xi_f(y)$
and the operator $\Eop_f(y)$.  For $\mathbf w\in(Y_K)^N$ denote by
$\mathbf w|_{\Tree_N^g(y)}\in\Xi_{g,K}(y)$ the element whose
component at the node $(j,x)$ is $w_j(x)$.

We use the following form of the partition of unity theorem; see \cite[Theorem~2.23]{LeeSmoothManifolds}.

\begin{prop}
\label{lem:lipschitz-partition}
Let $U_1,\ldots,U_m$ be a finite open covering of a compact Riemannian
manifold~$M$.  There exist Lipschitz functions $\chi_i:M\to[0,1]$
such that $\sum_{i=1}^m\chi_i=1$ and
$\operatorname{supp}\chi_i\subset U_i$.
\end{prop}

\begin{remark}
A partition of unity replaces the continuous selection used in \cite{TikhomirovDiscontinuousGH}.
The Lipschitz regularity of the partition is used in
Subsection~\ref{sec:joint-level-lipschitz} to prove
Lemma~\ref{lem:joint-finite-shadowing}(c).
\end{remark}

\begin{proof}[Proof of Lemma~\ref{lem:joint-finite-shadowing}(a),(b)]
Fix the $\GHlift$ structure and the constant $L_{\mathrm{tree}}$ of
Lemma~\ref{lem:joint-linear-trees}, and fix an integer $N\geq1$
and $\varepsilon>0$ for the rest of the proof.

\textbf{Step 1.} We choose $\mathcal U_1$, $\rho_1$, the reference trees
and the partition of unity.
Let $r_N$ be given by Lemma~\ref{lem:nearby-trees}.  By uniform
continuity of $Df$ and of the transports, there is $\eta\in(0,r_N/2)$
with $(1+a_*)\eta<r_0$ such that
\begin{equation}
\label{eq:reference-closeness}
 \norm{Df(a)-\tau_{q,f(a)}\,\tau_{f(p),q}\,Df(p)\,\tau_{a,p}}
 \leq\frac{\varepsilon}{L_{\mathrm{tree}}}
 \qquad\text{if }\dist(p,a)\leq\eta,\ \dist(q,f(a))\leq\eta .
\end{equation}
Applying Lemma~\ref{lem:nearby-trees} with $\eta/2$ in place of $\eta$,
we obtain $\delta>0$ and a $C^1$-neighborhood $\mathcal U$ of $f$ such
that the conclusions of the lemma hold for all $g\in\mathcal U$ and all
$y,y_0\in M$ with $\dist(y,y_0)<2\delta$.
Choose a $C^1$-neighborhood $\mathcal U_1\subset\mathcal U$ of $f$ and
$\rho_1\in(0,r_0)$ such that for  $g\in\mathcal U_1$
\begin{equation}
\label{eq:joint-standing}
 \rho_1\leq\min\{\delta,\eta/2\},\qquad
 (1+a_*)\rho_1+\dist_\infty(f,g)<r_0 .
\end{equation}
Let $g\in\mathcal U_1$, and let $K$ be a continuous map with
$\dist_\infty(K,\Id)<\rho_1$.  By \eqref{eq:f-lipschitz} and
\eqref{eq:joint-standing}, the isometries
$\tau_{K,\Id}:X_K\to X$ and $\tau_{f,f\circ K}:Y\to Y_K$
are well defined, and $\dist_\infty(K\circ g,f\circ K)<r_0$.  Hence the
operators $\Eop_{g,K}(y)$ are defined.

Choose finitely many points $y_i\in M$ such that the balls
$B(y_i,\delta)$ cover $M$.  By Proposition~\ref{lem:lipschitz-partition},
choose a Lipschitz partition of unity $(\chi_i)$ with
$\operatorname{supp}\chi_i\subset B(y_i,\delta)$.
Let $\Eop_f(y_i):Z_f(y_i)\to\Xi_f(y_i)$ be the tree
operator \eqref{eq:tree-operator} for this $N$, and let
$\Rop_i^0:=\Rop_f^0(y_i)$ be its right inverse given by
Lemma~\ref{lem:joint-linear-trees}.

\textbf{Step 2.} 
Let $g\in\mathcal U_1$, let $K$ be a continuous map with
$\dist_\infty(K,\Id)<\rho_1$, and let $y\in M$ and an index $i$ satisfy
$\dist(y,y_i)<\delta+\rho_1$.  By \eqref{eq:joint-standing}, we have
$\dist(y,y_i)<2\delta$.  Hence Lemma~\ref{lem:nearby-trees} provides the
correspondence of nodes between $\Tree_N^g(y)$ and $\Tree_N^f(y_i)$.
Below $(j,x)$ and $(j,a)$ denote corresponding nodes of these trees;
for $j\geq1$, the nodes $(j-1,g(x))$ and $(j-1,f(a))$ also correspond.
By the choice of $\delta$ and \eqref{eq:joint-standing},
\begin{equation}
\label{eq:joint-node-distance}
 \dist(x,a)<\frac\eta2,\qquad
 \dist(K(x),a)<\rho_1+\frac\eta2\leq\eta .
\end{equation}
Define the isometries $\mathsf I_i:Z_f(y_i)\to Z_{g,K}(y)$ and
$\mathsf T_i:\Xi_{g,K}(y)\to\Xi_f(y_i)$ by
\begin{equation}
\label{eq:joint-tree-identifications}
 (\mathsf I_iv)_{(j,x)}:=\tau_{a,K(x)}v_{(j,a)},\qquad
 (\mathsf T_iw)_{(j,a)}:=\tau_{K(g(x)),f(a)}\,
       \tau_{f(K(x)),K(g(x))}w_{(j,x)} .
\end{equation}
The composition in the second formula need not equal the direct
transport (Remark~\ref{rem:transport-composition}).  With these two
factors, the transports in the parent terms of
$\mathsf T_i\Eop_{g,K}(y)\mathsf I_i$ cancel exactly: for
$v\in Z_f(y_i)$, the component of
$(\mathsf T_i\Eop_{g,K}(y)\mathsf I_i-\Eop_f(y_i))v$ at $(j,a)$ is
$$
 Df(a)v_{(j,a)}
 -\tau_{K(g(x)),f(a)}\,\tau_{f(K(x)),K(g(x))}\,
  Df(K(x))\,\tau_{a,K(x)}v_{(j,a)} .
$$
By \eqref{eq:joint-node-distance} for the nodes $(j,x)$ and
$(j-1,g(x))$, we can apply \eqref{eq:reference-closeness} with
$p=K(x)$ and $q=K(g(x))$.  Since $\mathsf T_i$ is an isometry and
$\Eop_f(y_i)\Rop_i^0=\Id$, we obtain
\begin{equation}
\label{eq:reference-local-bounds}
 \norm{\Eop_{g,K}(y)\mathsf I_i\Rop_i^0\mathsf T_i-\Id}
 =\norm{\bigl(\mathsf T_i\Eop_{g,K}(y)\mathsf I_i-\Eop_f(y_i)\bigr)\Rop_i^0}
 \leq\frac{\varepsilon}{L_{\mathrm{tree}}}\norm{\Rop_i^0}
 \leq\varepsilon .
\end{equation}

\textbf{Step 3.} We glue the transported solvers and prove (a).
For $g$ and $K$ as in Step~2 and $y\in M$ define
\begin{equation}
\label{eq:joint-transported-solver}
 \Rop_{g,K,y}
 :=\sum_i\chi_i(K(y))\,\mathsf I_i\,\Rop_i^0\,\mathsf T_i
 :\Xi_{g,K}(y)\to Z_{g,K}(y).
\end{equation}
If $\chi_i(K(y))\neq0$, then $\dist(y,y_i)<\delta+\rho_1$, so the $i$-th
term is defined.  Since $\chi_i\geq0$ and $\sum_i\chi_i=1$,
\eqref{eq:joint-exact-tree-solver}, \eqref{eq:reference-local-bounds}
and the isometry property imply
\begin{equation}
\label{eq:joint-glued-bound}
 \norm{\Rop_{g,K,y}}\leq L_{\mathrm{tree}},\qquad
 \norm{\Eop_{g,K}(y)\Rop_{g,K,y}-\Id}\leq\varepsilon .
\end{equation}

For $\mathbf w\in(Y_K)^N$ and $y\in M$ denote by
$$
 u^y:=\Rop_{g,K,y}\,\mathbf w|_{\Tree_N^g(y)}\in Z_{g,K}(y)
$$
the solution of the equation
$\Eop_{g,K}(y)u=\mathbf w|_{\Tree_N^g(y)}$ on the tree $\Tree_N^g(y)$ of
$g$ with root $y$, up to the error estimated in
\eqref{eq:joint-glued-bound}.  For
$0\leq j\leq N$ and $x\in M$ define
\begin{equation}
\label{eq:joint-field-definition}
 v_j^{g,K}(\mathbf w)(x):=u^y_{(j,x)},
 \qquad y:=g^j(x).
\end{equation}
Thus the values $v_0(x),\ldots,v_N(x)$ at one point are read from
$N+1$ possibly different approximate solutions
$u^x,u^{g(x)},\ldots,u^{g^N(x)}$, defined on the trees of $g$ with the
roots $x,g(x),\ldots,g^N(x)$; in general they are different (see
Figure~\ref{fig:field-definition}).

\begin{figure}[ht]
\centering
\begin{tikzpicture}[x=1cm,y=1cm,
  every node/.style={font=\small},
  orbit/.style={->,>=stealth,semithick},
  branch/.style={->,>=stealth,draw=black!55},
  vertex/.style={circle,fill=black,inner sep=1.5pt},
  twig/.style={circle,fill=black!55,inner sep=1.2pt},
  copy/.style={circle,draw=black,fill=white,semithick,inner sep=2.2pt},
  transfer/.style={->,>=stealth,thick}]
 \node[vertex,label=below:{$y=g^j(x)$}] (Ly) at (1.925,0) {};
 \node[vertex,label=left:{$g(x)$}] (Lp) at (0.825,0.9) {};
 \node[twig] (Lq) at (3.025,0.9) {};
 \node[copy,label=left:{$x$}] (Lx) at (0.275,1.8) {};
 \node[twig] (Lb) at (1.375,1.8) {};
 \node[twig] (Lc) at (2.475,1.8) {};
 \node[twig] (Ld) at (3.575,1.8) {};
 \foreach \k in {0,...,7} \node[twig] (Lt\k) at (0.55*\k,2.7) {};
 \draw[orbit] (Lx)--(Lp);
 \draw[orbit] (Lp)--(Ly);
 \draw[branch] (Lq)--(Ly);
 \draw[branch] (Lb)--(Lp);
 \draw[branch] (Lc)--(Lq);
 \draw[branch] (Ld)--(Lq);
 \draw[branch] (Lt0)--(Lx);
 \draw[branch] (Lt1)--(Lx);
 \draw[branch] (Lt2)--(Lb);
 \draw[branch] (Lt3)--(Lb);
 \draw[branch] (Lt4)--(Lc);
 \draw[branch] (Lt5)--(Lc);
 \draw[branch] (Lt6)--(Ld);
 \draw[branch] (Lt7)--(Ld);
 \node[anchor=east] at (-0.45,1.8) {$v_j(x)=u^y_{(j,x)}$};
 \node[anchor=east] at (-0.45,0.9) {$v_{j-1}(g(x))=u^y_{(j-1,g(x))}$};
 \node at (1.925,-1.15) {(a) $\Tree_N^g(y)$, solution $u^y$};
 \draw[transfer] (4.4,2.0)--(6.5,2.0)
   node[midway,above] {$\mathsf T_i$}
   node[midway,below,font=\scriptsize] {forcing};
 \draw[transfer] (6.5,0.7)--(4.4,0.7)
   node[midway,above] {$\mathsf I_i$}
   node[midway,below,font=\scriptsize] {solution};
 \begin{scope}[xshift=7.0cm]
  \node[vertex,label=below:{$y_i$}] (Ry) at (1.925,0) {};
  \node[vertex] (Rp) at (0.825,0.9) {};
  \node[twig] (Rq) at (3.025,0.9) {};
  \node[copy,label=left:{$a$}] (Rx) at (0.275,1.8) {};
  \node[twig] (Rb) at (1.375,1.8) {};
  \node[twig] (Rc) at (2.475,1.8) {};
  \node[twig] (Rd) at (3.575,1.8) {};
  \foreach \k in {0,...,7} \node[twig] (Rt\k) at (0.55*\k,2.7) {};
  \draw[orbit] (Rx)--(Rp);
  \draw[orbit] (Rp)--(Ry);
  \draw[branch] (Rq)--(Ry);
  \draw[branch] (Rb)--(Rp);
  \draw[branch] (Rc)--(Rq);
  \draw[branch] (Rd)--(Rq);
  \draw[branch] (Rt0)--(Rx);
  \draw[branch] (Rt1)--(Rx);
  \draw[branch] (Rt2)--(Rb);
  \draw[branch] (Rt3)--(Rb);
  \draw[branch] (Rt4)--(Rc);
  \draw[branch] (Rt5)--(Rc);
  \draw[branch] (Rt6)--(Rd);
  \draw[branch] (Rt7)--(Rd);
  \node at (1.925,-1.15) {(b) $\Tree_N^f(y_i)$, exact solver $\Rop_i^0$};
 \end{scope}
\end{tikzpicture}
\caption{Definition \eqref{eq:joint-field-definition} of $v_j(x)$, for
$q=2$, $N=3$ and $j=2$.  Panel (b) shows one of the reference trees with
$\chi_i(K(y))\neq0$; the node $(j,a)$ corresponds to $(j,x)$.  Arrows in
the trees follow $g$ and $f$.}
\label{fig:field-definition}
\end{figure}
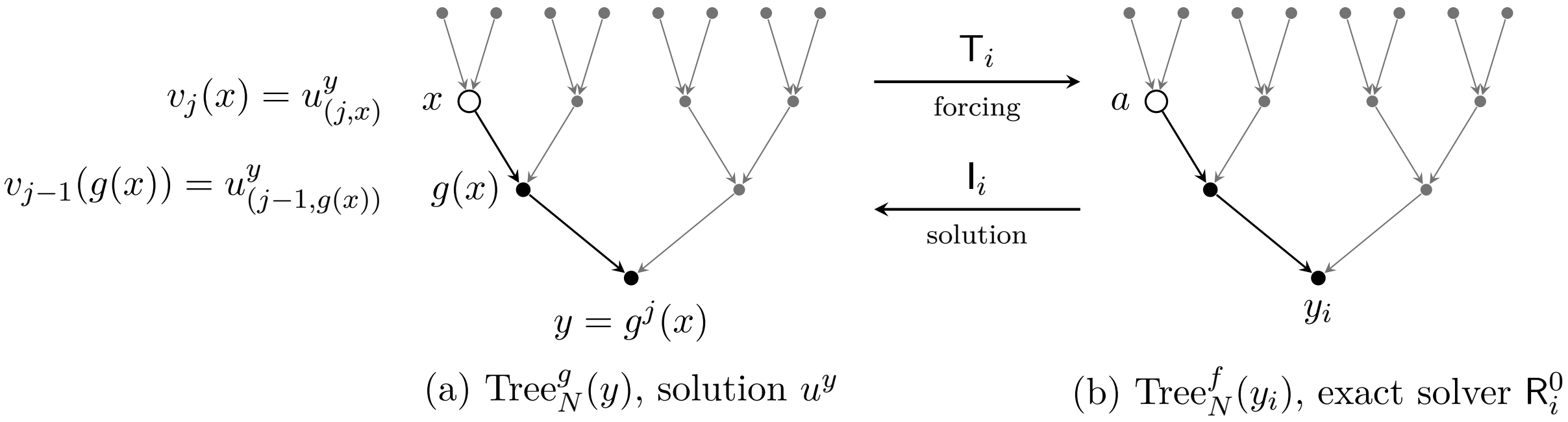

These fields depend linearly on $\mathbf w$.  They are continuous: if
$K(y)\in B(y_i,\delta)$, then the node $(j,a)$ corresponding to $(j,x)$
is locally constant in $x$, and by Lemma~\ref{lem:nearby-trees} the nodes
of $\Tree_N^g(y)$ depend continuously on $y$.  Hence the contribution of
the $i$-th term of \eqref{eq:joint-transported-solver} to
$v_j^{g,K}(\mathbf w)(x)$ is continuous in $x$; since
$\operatorname{supp}\chi_i\subset B(y_i,\delta)$, this contribution
extends continuously by zero.

Let us prove \eqref{eq:joint-level-equations} and
\eqref{eq:joint-level-bounds}.  Denote
$e^y:=\Eop_{g,K}(y)u^y-\mathbf w|_{\Tree_N^g(y)}\in\Xi_{g,K}(y)$.
By \eqref{eq:joint-perturbed-edge}, for every $y\in M$ and every node
$(j,x)\in\Tree_N^g(y)$ with $j\geq1$ we have
\begin{equation}
\label{eq:joint-tree-identity}
 \tau_{K(g(x)),f(K(x))}u^y_{(j-1,g(x))}-Df(K(x))u^y_{(j,x)}
 =w_j(x)+e^y_{(j,x)},
\end{equation}
and \eqref{eq:joint-glued-bound} implies that at every node
$$
 \abs{u^y_{(j,x)}}\leq L_{\mathrm{tree}}\norm{\mathbf w}_\infty,\qquad
 \abs{e^y_{(j,x)}}\leq\varepsilon\norm{\mathbf w}_\infty .
$$
Every pair $(j,x)$ with $1\leq j\leq N$ and $x\in M$ is a node of
exactly one tree, the tree with root $y=g^j(x)$.  Its parent
$(j-1,g(x))$ belongs to the same tree, since $g^{j-1}(g(x))=y$.  Hence
\eqref{eq:joint-field-definition} implies $u^y_{(j,x)}=v_j(x)$ and
$u^y_{(j-1,g(x))}=v_{j-1}(g(x))$, and \eqref{eq:joint-tree-identity} is
\eqref{eq:joint-level-equations} with $e_j(x):=e^y_{(j,x)}$, and the
inequalities above imply \eqref{eq:joint-level-bounds}.  The
residuals $e_j$ are continuous, since the other terms of
\eqref{eq:joint-level-equations} are continuous.
This proves (a).

\textbf{Step 4.} Assume that $f\circ K=K\circ g$.
Let $x\in M$, $y:=g^j(x)$ and $\chi_i(K(y))\neq0$.  Since
$\dist(K(y),y_i)<\delta$, Lemma~\ref{lem:nearby-trees} also provides the
correspondence of nodes between $\Tree_N^f(K(y))$ and $\Tree_N^f(y_i)$.
Let $(n,z)\in\Tree_N^g(y)$.  Then $f^n(K(z))=K(g^n(z))=K(y)$, and hence
$(n,K(z))\in\Tree_N^f(K(y))$.  Let $(n,a)$ and $(n,a')$ be the nodes of
$\Tree_N^f(y_i)$ corresponding to $(n,z)$ and to $(n,K(z))$.  By
the choice of $\delta$ and \eqref{eq:joint-standing},
$$
 \dist(a,a')\leq\dist(a,z)+\dist(z,K(z))+\dist(K(z),a')
 <\frac\eta2+\rho_1+\frac\eta2\leq\frac{3\eta}2<r_N .
$$
Since $f^n(a)=f^n(a')=y_i$ and $f^n$ is injective on $B(a,r_N)$, we
have $a=a'$.  Hence the map $(n,z)\mapsto(n,K(z))$ is a bijection of
$\Tree_N^g(y)$ onto $\Tree_N^f(K(y))$, and the nodes $(n,z)$ and
$(n,K(z))$ correspond to the same node of $\Tree_N^f(y_i)$.  Since
$K(g(z))=f(K(z))$, the isometries
\eqref{eq:joint-tree-identifications} for $(g,K,y)$ and for
$(f,\Id,K(y))$ coincide.  The forcing $\mathbf w\circ K$, where
$\mathbf w\in Y^N$, has the same components on $\Tree_N^g(y)$ as
$\mathbf w$ on $\Tree_N^f(K(y))$.  Since $K(y)=f^j(K(x))$,
\eqref{eq:joint-transported-solver} and
\eqref{eq:joint-field-definition} imply
$$
 v_j^{g,K}(\mathbf w\circ K)(x)
 =\bigl(\Rop_{f,\Id,K(y)}\,\mathbf w|_{\Tree_N^f(K(y))}\bigr)_{(j,K(x))}
 =v_j^{f,\Id}(\mathbf w)(K(x)),
$$
which is \eqref{eq:joint-level-covariance}.  This proves (b).
\end{proof}

\begin{remark}
Gluing finitely many fixed reference solvers with a Lipschitz partition
of unity provides the Lipschitz dependence on $k$ under $C^1$ regularity.
This replaces the smoothing step in the Robbin-Robinson
approach \cite{Robbin,Robinson}; see also
\cite{BergerKocsard,BergerLectures} for the endomorphism case.
\end{remark}

\subsection{Lipschitz dependence on the displacement field}
\label{sec:joint-level-lipschitz}

\begin{proof}[Proof of Lemma~\ref{lem:joint-finite-shadowing}(c)]
The operator $\mathcal V_{g,j}(k)$ depends on $k$ only through the
weights $\chi_i(K(y))$ in \eqref{eq:joint-transported-solver} and
through parallel transports.  The weights are Lipschitz in $k$ because
the partition of unity is Lipschitz, and the transports are also
Lipschitz in $k$.  This is the main argument that is not available in
the general setting of \cite{TikhomirovDiscontinuousGH}.

\textbf{Step 1.} Below we represent $\mathcal V_{g,j}(k)$ by operators on one tree.  Fix
$g\in\mathcal U_1$ and $y\in M$.  For $k\in X$ with
$\norm k_\infty<\rho_1$ and $K=\exp k$ define the weights
$\xi_i(k,y):=\chi_i(\exp_y k(y))$.
All sums below run over the indices $i$ with
$\dist(y,\operatorname{supp}\chi_i)<\rho_1$.
The other weights vanish for every admissible $k$.
For each of these indices $i$ we have $\dist(y,y_i)<\delta+\rho_1$, so
the isometries \eqref{eq:joint-tree-identifications} are defined for
every admissible $k$.  Define the operators
$$
 A(k):=\tau_{K,\Id}\,\Rop_{g,K,y}\,\tau_{f,f\circ K},\qquad
 A_i(k):=\tau_{K,\Id}\,\mathsf I_i\,\Rop_i^0\,\mathsf T_i\,\tau_{f,f\circ K}
$$
from $\Xi_{g,\Id}(y)$ to $Z_{g,\Id}(y)$, where the transports act
componentwise.  These spaces are independent of $k$.  By
\eqref{eq:joint-transported-solver},
\begin{equation}
\label{eq:joint-fixed-tree-solver}
 A(k)=\sum_i\xi_i(k,y)A_i(k).
\end{equation}

By \eqref{eq:joint-V-flat} and \eqref{eq:joint-field-definition},
\begin{equation}
\label{eq:joint-V-representation}
 (\mathcal V_{g,j}(k)\mathbf w)(x)
 =\bigl(A(k)\,\mathbf w|_{\Tree_N^g(y)}\bigr)_{(j,x)},
 \qquad \mathbf w\in Y^N,\ y=g^j(x).
\end{equation}
\begin{remark}
Note that on a flat torus or in Euclidean space, the operators $A_i(k)$ are independent of $k$ and
$K$ enters \eqref{eq:joint-fixed-tree-solver} only through the
weights $\xi_i(k,y)=\chi_i(K(y))$.  On a general manifold, $A_i(k)$
depends on $k$ only through parallel transport.
\end{remark}

\textbf{Step 2.} We prove that there is a constant $L_A$ independent of
$i$, $g$ and $y$ such that
\begin{equation}
\label{eq:joint-local-fixed-bounds}
 \norm{A_i(k)}\leq L_{\mathrm{tree}},\qquad
 \norm{A_i(k_1)-A_i(k_2)}
 \leq L_A\norm{k_1-k_2}_\infty .
\end{equation}
The correspondence of nodes between $\Tree_N^g(y)$ and
$\Tree_N^f(y_i)$ does not depend on $k$.  By
\eqref{eq:joint-tree-identifications}, for $w\in\Xi_{g,\Id}(y)$ and
corresponding nodes $(j,x)$ and $(j,a)$ we have
$$
 (A_i(k)w)_{(j,x)}
 =\mathsf J_{j,x}(k)(\Rop_i^0w')_{(j,a)},\qquad
 w'_{(j,a)}:=\mathsf J'_{j,x}(k)w_{(j,x)},
$$
where $\mathsf J_{j,x}(k)$ and $\mathsf J'_{j,x}(k)$ are the isometries
$$
 \mathsf J_{j,x}(k):=\tau_{K(x),x}\,\tau_{a,K(x)}, \qquad
 \mathsf J'_{j,x}(k):=\tau_{K(g(x)),f(a)}\,
  \tau_{f(K(x)),K(g(x))}\,
  \tau_{f(x),f(K(x))}.
$$
By \eqref{eq:joint-standing} and \eqref{eq:joint-node-distance}, the
endpoints of each of these transports are at distance less than $r_0$.
By (G2), for $K_1=\exp k_1$ and $K_2=\exp k_2$ we have
$\dist(K_1(z),K_2(z))\leq2\norm{k_1-k_2}_\infty$ for all $z\in M$.
Together with \eqref{eq:f-lipschitz}, this implies that all endpoints are
Lipschitz in $k$ with the constant $2a_*$.  By (G1), parallel transport
$\tau_{p,q}$ is smooth on the compact set $\{\dist(p,q)\leq r_0\}$.  Hence
there is a constant $L_{\mathsf J}$, depending only on $M$ and $a_*$,
such that
$$
 \norm{\mathsf J_{j,x}(k_1)-\mathsf J_{j,x}(k_2)},\
 \norm{\mathsf J'_{j,x}(k_1)-\mathsf J'_{j,x}(k_2)}
 \leq L_{\mathsf J}\norm{k_1-k_2}_\infty .
$$
Together with \eqref{eq:joint-exact-tree-solver}, this implies
\eqref{eq:joint-local-fixed-bounds} with
$L_A:=2L_{\mathsf J}L_{\mathrm{tree}}$.

\textbf{Step 3.} 
Define
$
 C_\xi:=2\sum_i\Lip(\chi_i).
$
The partition properties and (G2) imply
\begin{equation}
\label{eq:joint-weight-bounds}
 0\leq\xi_i(k,y)\leq1,\quad \sum_i\xi_i(k,y)=1, \quad
 \sum_i\abs{\xi_i(k_1,y)-\xi_i(k_2,y)}
 \leq C_\xi\norm{k_1-k_2}_\infty .
\end{equation}
We have
$$
 A(k_1)-A(k_2)
 =\sum_i\xi_i(k_1,y)\bigl(A_i(k_1)-A_i(k_2)\bigr)
 +\sum_i\bigl(\xi_i(k_1,y)-\xi_i(k_2,y)\bigr)A_i(k_2).
$$
For the first sum, we use $\sum_i\xi_i(k_1,y)=1$.
By \eqref{eq:joint-local-fixed-bounds}
and \eqref{eq:joint-weight-bounds}, we obtain
$$
 \norm{A(k_1)-A(k_2)}
 \leq C_V\norm{k_1-k_2}_\infty,\qquad
 C_V:=L_A+C_\xi L_{\mathrm{tree}}.
$$
The constant $C_V$ does not depend on $g$, $y$ and $j$.  Hence
\eqref{eq:joint-V-representation} implies \eqref{eq:joint-V-lipschitz},
and item (c) is proved.
Lemma~\ref{lem:joint-finite-shadowing} is proved.
\end{proof}

\section{Compatible cohomological operators}
\label{sec:compatible-local-selection}

This section carries out Step~3 of the scheme of the proof of
Theorem~\ref{thm:main}.  We average the fields constructed in
Lemma~\ref{lem:joint-finite-shadowing}
and obtain compatible approximate right inverses $B_{g,K}$.
A Neumann correction of $B_{f,\Id}$ preserves its range and produces
the exact right inverse $S_f$.
We retain the constant $L_{\mathrm{tree}}$ of
Lemma~\ref{lem:joint-linear-trees} and the spaces of continuous
sections of Section~\ref{sec:compatible-tree-solvability}.
Choose an integer $N$ and define $\theta$ and $L_S$ by
\begin{equation}
\label{eq:joint-theta}
 N\geq16L_{\mathrm{tree}},\qquad
 \theta:=\frac{4L_{\mathrm{tree}}}{N}\leq1/4,\qquad
 L_S:=2L_{\mathrm{tree}} .
\end{equation}
Choose the neighborhood $\mathcal U_1$ and the radius $\rho_1$, satisfying
\eqref{eq:joint-standing}, and the family of linear maps $v_j^{g,K}$ given
by Lemma~\ref{lem:joint-finite-shadowing} for this $N$ and
$\varepsilon:=2L_{\mathrm{tree}}/N$.

Let $g\in\mathcal U_1$ and $\dist_\infty(K,\Id)<\rho_1$.
Define the cohomological operator
\begin{equation}
\label{eq:joint-cohomological}
\Coh_{g,K}:X_K\to Y_K, \qquad (\Coh_{g,K}v)(x)
 :=\tau_{K(g(x)),f(K(x))}v(g(x))-Df(K(x))v(x).
\end{equation}
By \eqref{eq:f-lipschitz},
\begin{equation}
\label{eq:joint-D-bound}
 \norm{\Coh_{g,K}}\leq1+a_* .
\end{equation}
Denote $\Coh_f:=\Coh_{f,\Id}$.

For $k\in X$ with $\norm k_\infty<\rho_1$ denote $K=\exp k$,
that is, $K(x)=\exp_xk(x)$.  For operators $B_{g,K}:Y_K\to X_K$
define their representations on the fixed spaces by
\begin{equation}
\label{eq:joint-B-flat}
 \mathcal B_g(k)
 :=\tau_{K,\Id}\,B_{g,K}\,\tau_{f,f\circ K}:Y\to X.
\end{equation}

\begin{lem}
\label{lem:joint-compatible-solvers}
There is a constant $C_B>0$ with the following properties.
For every $g\in\mathcal U_1$ and every
continuous map $K$ with $\dist_\infty(K,\Id)<\rho_1$ there is a
bounded linear operator $B_{g,K}:Y_K\to X_K$ such that:
\begin{enumerate}[label=\textup{(\alph*)},leftmargin=10mm]
\item \emph{Approximate inverses.}
\begin{equation}
\label{eq:joint-average-bounds}
 \norm{B_{g,K}}\leq L_{\mathrm{tree}},\qquad
 \norm{\Coh_{g,K}B_{g,K}-\Id}\leq\theta .
\end{equation}
\item \emph{Range estimate.}
\begin{equation}
\label{eq:joint-range-estimate}
 \norm v_\infty\leq L_S\norm{\Coh_{g,K}v}_\infty,
 \qquad v\in\ran B_{g,K}.
\end{equation}
\item \emph{Compatibility.}  If $f\circ K=K\circ g$, then
\begin{equation}
\label{eq:joint-pullback}
 B_{g,K}\precomp K=\precomp K B_{f,\Id} .
\end{equation}
\item \emph{Lipschitz dependence on $K$.}  The map $\mathcal B_g$
of \eqref{eq:joint-B-flat} is Lipschitz in the operator norm
\begin{equation}
\label{eq:joint-B-lipschitz}
 \norm{\mathcal B_g(k_1)-\mathcal B_g(k_2)}
 \leq C_B\norm{k_1-k_2}_\infty, \qquad \norm{k_1}_\infty,\norm{k_2}_\infty<\rho_1 .
\end{equation}
\item \emph{Exact right inverse at $f$.}
The operator $\Coh_fB_{f,\Id}$ is invertible on $Y$, and the operator
$S_f:Y\to X$ defined below satisfies
\begin{equation}
\label{eq:joint-S}
 S_f:=B_{f,\Id}\bigl(\Coh_fB_{f,\Id}\bigr)^{-1},\quad
 \Coh_fS_f=\Id_Y,\quad
 \norm{S_f}\leq L_S,\quad
 \ran S_f=\ran B_{f,\Id}.
\end{equation}
\end{enumerate}
\end{lem}

\begin{remark}
\label{rem:unused-exact-inverses}
Similarly we can define exact right inverses
$
 S_{g,K}:=B_{g,K}\bigl(\Coh_{g,K}B_{g,K}\bigr)^{-1}:Y_K\to X_K
$ 
for $g$ and $K$ as in Lemma~\ref{lem:joint-compatible-solvers}.
However, in what follows we use only $S_f$.
\end{remark}

\begin{proof}[Proof of Lemma~\ref{lem:joint-compatible-solvers}]
For $w\in Y_K$, denote
$v_j:=v_j^{g,K}(w,\ldots,w)$, $0\leq j\leq N$, and define
\begin{equation}
\label{eq:joint-average}
 B_{g,K}w:=\frac1N\sum_{j=1}^N v_j.
\end{equation}
By Lemma~\ref{lem:joint-finite-shadowing}(a), $B_{g,K}$ is a linear
operator from $Y_K$ to $X_K$, and \eqref{eq:joint-level-bounds}
implies $\norm{B_{g,K}}\leq L_{\mathrm{tree}}$.  Summing
\eqref{eq:joint-level-equations} over $1\leq j\leq N$ and using
$\sum_{j=1}^N(v_j-v_{j-1})=v_N-v_0$, we obtain
$$
 (\Coh_{g,K}B_{g,K}w-w)(x)
 =\frac1N\sum_{j=1}^N e_j(x)
  +\frac1N\tau_{K(g(x)),f(K(x))}
       (v_N-v_0)(g(x)).
$$
The transports are isometries.  Hence
\eqref{eq:joint-level-bounds}, the choice
$\varepsilon=2L_{\mathrm{tree}}/N$ and \eqref{eq:joint-theta} imply
$$
 \norm{\Coh_{g,K}B_{g,K}w-w}_\infty
 \leq\Bigl(\varepsilon+\frac{2L_{\mathrm{tree}}}{N}\Bigr)\norm w_\infty
 =\theta\norm w_\infty .
$$
This proves \eqref{eq:joint-average-bounds}.

Let us prove (b).  Let $v=B_{g,K}w$.
Inequalities \eqref{eq:joint-average-bounds} imply
$$
 \norm{\Coh_{g,K}v}_\infty\geq(1-\theta)\norm w_\infty,
 \qquad
 \norm v_\infty\leq L_{\mathrm{tree}}\norm w_\infty .
$$
Since $\theta\leq1/4$, we obtain
$$
 \norm v_\infty\leq\frac{L_{\mathrm{tree}}}{1-\theta}
 \norm{\Coh_{g,K}v}_\infty
 \leq L_S\norm{\Coh_{g,K}v}_\infty ,
$$
which is \eqref{eq:joint-range-estimate}.  Item (b) is proved.

If $f\circ K=K\circ g$, then
\eqref{eq:joint-average} and Lemma~\ref{lem:joint-finite-shadowing}(b)
imply \eqref{eq:joint-pullback}, which proves (c).

Let us prove (d).  By \eqref{eq:joint-V-flat},
\eqref{eq:joint-B-flat} and \eqref{eq:joint-average}, the equality holds
$$
 \mathcal B_g(k)w
 =\frac1N\sum_{j=1}^N\mathcal V_{g,j}(k)(w,\ldots,w).
$$
Since $\norm{(w,\ldots,w)}_\infty=\norm w_\infty$,
Lemma~\ref{lem:joint-finite-shadowing}(c) implies
$$
 \norm{\mathcal B_g(k_1)-\mathcal B_g(k_2)}
 \leq\frac1N\sum_{j=1}^N
       \norm{\mathcal V_{g,j}(k_1)-\mathcal V_{g,j}(k_2)}
 \leq C_V\norm{k_1-k_2}_\infty .
$$
Thus \eqref{eq:joint-B-lipschitz} holds with $C_B:=C_V$, which proves
item (d).

Finally, let us prove (e).  By (a),
$
 \norm{\Coh_fB_{f,\Id}-\Id_Y}\leq\theta\leq1/4.
$
The Neumann series implies invertibility and the estimate
$
 \norm{(\Coh_fB_{f,\Id})^{-1}}\leq\frac1{1-\theta}.
$
The definition of $S_f$ therefore implies $\Coh_fS_f=\Id_Y$ and
$
 \norm{S_f}\leq\frac{L_{\mathrm{tree}}}{1-\theta}\leq L_S.
$
Since $(\Coh_fB_{f,\Id})^{-1}$ maps $Y$ onto $Y$, we have
$\ran S_f=\ran B_{f,\Id}$.
Lemma~\ref{lem:joint-compatible-solvers} is proved.
\end{proof}

\begin{remark}
\label{rem:transfer-shadowing}
Consider the operator $\Pullop_f:X\to X$ defined by
$(\Pullop_fv)(x):=(Df(x))^{-1}v(f(x))$.
When $f$ is a diffeomorphism, $\Pullop_f$ is the inverse of
Mather's operator~\cite{Mather}.
For $(g,K)=(f,\Id)$, equation \eqref{eq:joint-level-equations} becomes
$
 v_j-\Pullop_fv_{j-1}=-(Df)^{-1}(w_j+e_j).
$
Applying the Neumann correction used in the proof of
Lemma~\ref{lem:joint-compatible-solvers}(e), 
we conclude that $\Pullop_f$ has finite Lipschitz shadowing
with constant $2a_*L_{\mathrm{tree}}$ independent of $N$.
Compare with \cite[Lemma~4.3, Theorem~2.15]{TikhomirovDiscontinuousGH}.
The operator $\Id-\Pullop_f=-(Df)^{-1}\Coh_f$ is the normalized
operator for coverings in \cite{BergerLectures}.
\end{remark}

\section{The forward semiconjugacy}
\label{sec:forward}

This section carries out Step~4 of the scheme of the proof of
Theorem~\ref{thm:main}.  A contraction using $S_f$ constructs a
continuous map $H=\exp h$ close to the identity, satisfying
$g\circ H=H\circ f$ and $h\in\ran S_f$, with a linear bound on
its displacement.

In Sections~\ref{sec:forward}--\ref{sec:cancellation-completion},
the constant $C_B$ and the operators $B_{g,K}$
are those of Section~\ref{sec:compatible-local-selection}.  We use
the right inverse $S_f$ of
$\Coh_fv=v\circ f-Df\,v$ given by
Lemma~\ref{lem:joint-compatible-solvers}(e).  
For $\rho>0$ denote by
$X(\rho):=\{h\in X:\norm h_\infty\leq\rho\}$ the closed ball of radius
$\rho$ in $X$.
A small field $h\in X$ determines the map $H=\exp h$,
where $H(x)=\exp_xh(x)$.  Since
$\dist(x,\exp_xv)=\abs v$ for $\abs v<r_{\mathrm{inj}}$, for
$\norm h_\infty<\rho_1$ we have
\begin{equation}
\label{eq:displacement-maps}
 \dist_\infty(H,\Id)=\norm h_\infty .
\end{equation}

For $g\in\mathcal U_1$, $x\in M$ and $v\in T_xM$ with
$\abs v<\rho_1$ define
\begin{equation}
\label{eq:Delta-fiber}
 \Delta^g_x(v):=\log_{f(x)}\bigl(g(\exp_xv)\bigr)\in T_{f(x)}M .
\end{equation}
Define the \emph{forward defect} $\mathcal G_g:\{h\in X:\norm h_\infty<\rho_1\} \to Y,$
$$
 \mathcal G_g(h)(x):=h(f(x))-\Delta^g_x(h(x))
 \in T_{f(x)}M,
 \qquad x\in M .
$$
Since $H(f(x))=\exp_{f(x)}h(f(x))$, we have
\begin{equation}
\label{eq:G-zero-meaning}
 \mathcal G_g(h)=0
 \quad\Longleftrightarrow\quad
 g\circ H=H\circ f ,
\end{equation}
and
\begin{equation}
\label{eq:G-zero}
 \mathcal G_g(0)(x)=-\log_{f(x)}(g(x)),\qquad
 \norm{\mathcal G_g(0)}_\infty=\dist_\infty(f,g) .
\end{equation}

\begin{lem}
\label{lem:G-properties}
For every $\varepsilon>0$ there are $\rho_2\in(0,\rho_1)$ and a
$C^1$-neighborhood $\mathcal U_2\subset\mathcal U_1$
of $f$, depending only on $f$ and $\varepsilon$, such that every
$g\in\mathcal U_2$ has the following properties.
\begin{enumerate}[label=\textup{(\roman*)},leftmargin=10mm]
\item For all $x\in M$ and $v,w\in T_xM$ with
$\abs v,\abs w\leq\rho_2$,
\begin{equation}
\label{eq:Delta-remainder}
 \abs{\Delta^g_x(v)-\Delta^g_x(w)-Df(x)(v-w)}
 \leq\varepsilon\abs{v-w}.
\end{equation}
\item For $h\in X$ with $\norm h_\infty\leq\rho_2$,
\begin{equation}
\label{eq:G-expansion}
 \mathcal G_g(h)=\mathcal G_g(0)+\Coh_fh+\mu_g(h),
 \quad
 \mu_g(h)(x):=-\bigl(\Delta^g_x(h(x))-\Delta^g_x(0)-Df(x)h(x)\bigr),
\end{equation}
where $\mu_g(0)=0$ and
$\norm{\mu_g(h)-\mu_g(h')}_\infty\leq\varepsilon\norm{h-h'}_\infty$
for $\norm h_\infty,\norm{h'}_\infty\leq\rho_2$.
\end{enumerate}
\end{lem}

\begin{proof}
Given $\varepsilon>0$, apply Proposition~\ref{prop:geometry}(G4)
to obtain $r$ and $\mathcal U$.  Choose
$
 \rho_2<\min\{\rho_1,r\}.
$
Reducing $\mathcal U_1$ further to a $C^1$-neighborhood
$\mathcal U_2$ of $f$, we may assume that $\mathcal U_2\subset\mathcal U$.
Since $\Delta^g_x=\log_{f(x)}\circ g\circ\exp_x$, part (G4), with
$a=x$ and $y=f(x)$, implies that the derivative of
$v\mapsto\Delta^g_x(v)-Df(x)v$ has norm at most $\varepsilon$ on
the ball of radius $\rho_2$ in $T_xM$.  The mean-value inequality
implies (i).

(ii) The expansion \eqref{eq:G-expansion} and $\mu_g(0)=0$ follow
from the definitions.  Applying (i) for $v=h(x)$ and $w=h'(x)$, we
obtain the required bound for
$\mu_g$.  Lemma~\ref{lem:G-properties} is proved.
\end{proof}

Let $\rho_2$ and $\mathcal U_2$ be as in
Lemma~\ref{lem:G-properties} for
$\varepsilon:=1/(2L_S)$.

\begin{lem}
\label{prop:forward}
Let $g\in\mathcal U_2$ satisfy $2L_S\dist_\infty(f,g)\leq\rho_2$.
Then there is $h\in\ran S_f$ such that
\begin{equation}
\label{eq:forward-conclusion}
 \mathcal G_g(h)=0,
 \qquad
 \norm h_\infty\leq2L_S\dist_\infty(f,g),
\end{equation}
and the map $H:=\exp h$ is continuous and satisfies
$$
 g\circ H=H\circ f,
 \qquad
 \dist_\infty(H,\Id)=\norm h_\infty\leq2L_S\dist_\infty(f,g) .
$$
\end{lem}

\begin{proof}
Consider the closed ball $X(\rho_2)$, and define
$
 \mathcal Q(h):=-S_f\bigl(\mathcal G_g(0)+\mu_g(h)\bigr)$, for
 $h\in X(\rho_2)$,
with $\mu_g$ from Lemma~\ref{lem:G-properties}(ii).  Let us prove that $\mathcal Q$ maps
$X(\rho_2)$ into itself and is a contraction.  By \eqref{eq:joint-S},
\eqref{eq:G-zero} and Lemma~\ref{lem:G-properties}(ii), with
$\mu_g(0)=0$, we have for $h,h'\in X(\rho_2)$,
$$
\begin{gathered}
 \norm{\mathcal Q(h)}_\infty
 \leq L_S\Bigl(\dist_\infty(f,g)+\frac{\rho_2}{2L_S}\Bigr)
 \leq\frac{\rho_2}2+\frac{\rho_2}2=\rho_2 ,\\
 \norm{\mathcal Q(h)-\mathcal Q(h')}_\infty
 \leq L_S\cdot\frac1{2L_S}\norm{h-h'}_\infty=\frac12\norm{h-h'}_\infty .
\end{gathered}
$$
By the Banach fixed point theorem there is a unique
$h\in X(\rho_2)$ with $\mathcal Q(h)=h$.  In particular,
$h\in\ran S_f$,
$$
 \mathcal G_g(h)=\mathcal G_g(0)+\Coh_f\mathcal Q(h)+\mu_g(h)
 =\mathcal G_g(0)-\bigl(\mathcal G_g(0)+\mu_g(h)\bigr)+\mu_g(h)=0,
$$
and
$\norm h_\infty\leq2L_S\dist_\infty(f,g)$, which proves
\eqref{eq:forward-conclusion}.  The identity $g\circ H=H\circ f$ follows from
\eqref{eq:G-zero-meaning}, and $\dist_\infty(H,\Id)=\norm h_\infty$ by
\eqref{eq:displacement-maps}.  Lemma~\ref{prop:forward} is
proved.
\end{proof}

\section{The normalized reverse semiconjugacy}
\label{sec:reverse}

This section carries out Step~5 of the scheme of the proof of
Theorem~\ref{thm:main}.
For $k\in X$ with
$\norm k_\infty<\rho_1$ and $K=\exp k$ define
\begin{equation}
\label{eq:nl-radial-transport}
 b_K(x):=-\log_{K(x)}x=\tau_{x,K(x)}k(x)\in T_{K(x)}M,
 \qquad \norm{b_K}_\infty=\norm k_\infty.
\end{equation}
Below we find a continuous map $K:M\to M$ close to the identity satisfying
the reverse semiconjugacy equation and the \emph{range normalization}
\begin{equation}
\label{eq:reverse-semiconjugacy}
 f\circ K=K\circ g,\qquad b_K\in\ran B_{g,K}.
\end{equation}

For $g\in\mathcal U_1$ and $k\in X$ with $\norm k_\infty<\rho_1$,
let $K=\exp k$.  Define the \emph{reverse defect}
$F_g(k)\in X_g=\Cz{g^*TM}$ by
\begin{equation}
\label{eq:F-def}
 F_g(k)(x):=k(g(x))-\log_{g(x)}(f(K(x)))\in T_{g(x)}M.
\end{equation}
In Section~\ref{sec:forward} the normalization $h\in\ran S_f$ refers to
a fixed subspace.  The range normalization in
\eqref{eq:reverse-semiconjugacy} is
equivalent to $k\in\ran\mathcal B_g(k)$, and this subspace depends on
the unknown $k$.  We therefore introduce an auxiliary field $w\in Y$
and write $k=\mathcal B_g(k)w$, which adds the nonlinear term
$(\mathcal B_g(k)-\mathcal B_g(0))w$.
Accordingly, define the \emph{joint defect}
$\Phi_g(k,w)\in X_g\times X$ by
\begin{equation}
\label{eq:Phi-def}
 \Phi_g(k,w):=\bigl(F_g(k),\,k-\mathcal B_g(k)w\bigr),
 \qquad \norm k_\infty<\rho_1.
\end{equation}
The two components of $\Phi_g$ are the reverse defect and the
range defect.
Since $\norm k_\infty<\rho_1<r_{\mathrm{inj}}$, the definition implies
that $F_g(k)=0$ if and only if $f\circ K=K\circ g$.
If $\Phi_g(k,w)=0$, then $F_g(k)=0$ and $k=\mathcal B_g(k)w$.  Hence
\eqref{eq:joint-B-flat} and \eqref{eq:nl-radial-transport} imply
that $K$ satisfies \eqref{eq:reverse-semiconjugacy}.
At the origin, we have
\begin{equation}
\label{eq:reverse-defect-zero}
 F_g(0)(x)=-\log_{g(x)}f(x),\qquad
 \norm{\Phi_g(0,0)}=\norm{F_g(0)}_\infty=\dist_\infty(f,g).
\end{equation}

\begin{remark}
In the setting $M=\Rr^n$, we have $K(x)=x+k(x)$,
$b_K(x)=k(x)$.  Thus
$$
 F_g(k)=(\Id+k)\circ g-f\circ(\Id+k),\qquad
 \Phi_g(k,w)=\bigl(F_g(k),\,k-B_{g,K}w\bigr),
$$
and the second equation $k=B_{g,K}w$ is the range normalization.
It is related to the nonlinear cohomological equation in
\cite[Section~6.4]{TikhomirovDiscontinuousGH}.
\end{remark}

Denote
\begin{equation}
\label{eq:reverse-constants}
 C_0:=1+2(2+a_*)L_{\mathrm{tree}}>L_S.
\end{equation}
For $g\in\mathcal U_1$, denote
$\widehat{\Coh}_g:=\tau_{f,g}\Coh_{g,\Id}:X\to X_g$, so that
$$
 (\widehat{\Coh}_g u)(x)
 =u(g(x))-\tau_{f(x),g(x)}Df(x)u(x).
$$
Define the linear operator
$$
 \mathcal L_g:X\times Y\to X_g\times X,\qquad
 \mathcal L_g(u,v):=(\widehat{\Coh}_g u,\,u-B_{g,\Id}v).
$$
Let us prove that $\mathcal L_g$ is invertible and that
\begin{equation}
\label{eq:reverse-linear-bound}
 \norm{\mathcal L_g^{-1}}\leq C_0.
\end{equation}
Denote $\Theta_g:=\Coh_{g,\Id}B_{g,\Id}$.
By \eqref{eq:joint-average-bounds} with $K=\Id$ and
$\theta\leq1/4$, $\Theta_g$ is invertible on $Y$ and
$\norm{\Theta_g^{-1}}\leq(1-\theta)^{-1}\leq2$.
For every $(r,s)\in X_g\times X$, the equation
$\mathcal L_g(u,v)=(r,s)$ has the unique solution
$$
 v=\Theta_g^{-1}(\tau_{g,f}r-\Coh_{g,\Id}s),\qquad u=s+B_{g,\Id}v.
$$
Since $\tau_{g,f}$ is an isometry, inequalities \eqref{eq:joint-D-bound} and
\eqref{eq:joint-average-bounds} imply
$$
 \norm v_\infty
 \leq2\bigl(\norm r_\infty+(1+a_*)\norm s_\infty\bigr),
 \qquad
 \norm u_\infty\leq\norm s_\infty+L_{\mathrm{tree}}\norm v_\infty.
$$
Since $L_{\mathrm{tree}}\geq1$, these inequalities and
\eqref{eq:reverse-constants} prove \eqref{eq:reverse-linear-bound}.

For $\rho>0$ denote $Z(\rho):=\{z\in X\times Y:\norm z\leq\rho\}$.

\begin{lem}
\label{lem:reverse-defect}
There are $\rho_3\in(0,\rho_2]$ and a $C^1$-neighborhood
$\mathcal U_3\subset\mathcal U_2$ of $f$ such that every
$g\in\mathcal U_3$ satisfies
\begin{equation}
\label{eq:U3}
 2L_S\dist_\infty(f,g)\leq2C_0\dist_\infty(f,g)<\rho_3
\end{equation}
and
\begin{equation}
\label{eq:reverse-joint-remainder}
 \norm{\Phi_g(z')-\Phi_g(z)-\mathcal L_g(z'-z)}
 \leq\frac1{2C_0}\norm{z'-z},
 \qquad z,z'\in Z(\rho_3).
\end{equation}
\end{lem}

\begin{proof}
Let $r$ be the radius given by Proposition~\ref{prop:geometry}(G4)
for $\varepsilon:=1/(2C_0)$.  Denote
\begin{equation}
\label{eq:rho3}
 \rho_3:=\min\Bigl\{\rho_2,\ r,\ \frac1{4C_0C_B}\Bigr\},
\end{equation}
and choose a $C^1$-neighborhood $\mathcal U_3\subset\mathcal U_2$ of
$f$ such that \eqref{eq:U3} holds for $g\in\mathcal U_3$.

Let us prove \eqref{eq:reverse-joint-remainder}.  Fix
$g\in\mathcal U_3$ and $z=(k,w)$, $z'=(k+u,w+v)$ in $Z(\rho_3)$.
Since $C_0\geq1$, \eqref{eq:U3} implies $\dist_\infty(f,g)<r$.
Applying (G4) with $f$ in place of $g$, $a=x$ and $y=g(x)$, we obtain
$$
 \norm{D(\log_{g(x)}\circ f\circ\exp_x)(\xi)-\tau_{f(x),g(x)}Df(x)}
 \leq\frac1{2C_0},
 \qquad \xi\in T_xM,\ \abs\xi\leq\rho_3.
$$
By \eqref{eq:F-def}, the definition of $\widehat{\Coh}_g$ and the
mean-value inequality, the first component of
$\Phi_g(z')-\Phi_g(z)-\mathcal L_g(z'-z)$ satisfies
$$
 \norm{F_g(k+u)-F_g(k)-\widehat{\Coh}_gu}_\infty
 \leq\frac1{2C_0}\norm u_\infty.
$$
By \eqref{eq:Phi-def} and $B_{g,\Id}=\mathcal B_g(0)$, the second component is
$$
 -(\mathcal B_g(k+u)-\mathcal B_g(k))w
 -(\mathcal B_g(k+u)-\mathcal B_g(0))v.
$$
By \eqref{eq:joint-B-lipschitz} and \eqref{eq:rho3}, its norm
is at most
$$
 C_B\norm u_\infty\norm w_\infty
 +C_B\norm{k+u}_\infty\norm v_\infty
 \leq2C_B\rho_3\norm{z'-z}
 \leq\frac1{2C_0}\norm{z'-z}.
$$
These two bounds imply
\eqref{eq:reverse-joint-remainder}.
Lemma~\ref{lem:reverse-defect} is proved.
\end{proof}

\begin{lem}
\label{prop:final-normalization}
For every $g\in\mathcal U_3$ there are $k_*\in X$ and $w_*\in Y$
such that
\begin{equation}
\label{eq:k-star}
 \Phi_g(k_*,w_*)=0,\qquad
 \max\{\norm{k_*}_\infty,\norm{w_*}_\infty\}
 \leq2C_0\dist_\infty(f,g).
\end{equation}
In particular, the continuous map $K:=\exp k_*$ satisfies
\eqref{eq:reverse-semiconjugacy}.
\end{lem}

\begin{proof}
Fix $g\in\mathcal U_3$ and denote $\delta:=\dist_\infty(f,g)$.
Define
$$
 \mathcal T_g(z):=z-\mathcal L_g^{-1}\Phi_g(z),
 \qquad z\in Z(\rho_3).
$$
Let us prove that $\mathcal T_g$ maps $Z(\rho_3)$ into itself and is
a contraction.  For $z,z'\in Z(\rho_3)$ we have
$$
 \mathcal T_g(z')-\mathcal T_g(z)
 =-\mathcal L_g^{-1}
   \bigl(\Phi_g(z')-\Phi_g(z)-\mathcal L_g(z'-z)\bigr).
$$
Hence \eqref{eq:reverse-linear-bound} and
\eqref{eq:reverse-joint-remainder} imply that $\mathcal T_g$ is
$1/2$-Lipschitz.  By \eqref{eq:reverse-defect-zero} and
\eqref{eq:reverse-linear-bound},
$\norm{\mathcal T_g(0)}\leq C_0\delta$.  Thus \eqref{eq:U3} implies
$$
 \norm{\mathcal T_g(z)}\leq\tfrac12\norm z+C_0\delta<\rho_3,
 \qquad z\in Z(\rho_3).
$$
By the Banach fixed point theorem, $\mathcal T_g$ has a fixed point
$z_*=(k_*,w_*)\in Z(\rho_3)$.  Hence $\Phi_g(z_*)=0$ and
$\norm{z_*}\leq\tfrac12\norm{z_*}+C_0\delta$, that is,
$\norm{z_*}\leq2C_0\delta$.  This proves \eqref{eq:k-star}.  The map
$K=\exp k_*$ is continuous and, since $\Phi_g(z_*)=0$, satisfies
\eqref{eq:reverse-semiconjugacy}.
Lemma~\ref{prop:final-normalization} is proved.
\end{proof}

\section{Cancellation and completion of the proof}
\label{sec:cancellation-completion}

This section carries out Step~6 of the scheme of the proof of
Theorem~\ref{thm:main}.  We first prove $H\circ K=\Id_M$, then show that $K$ is a homeomorphism with inverse $H$, and
complete the quantitative estimate in the theorem.

\subsection{Cancellation by compatibility}
\label{sec:conclusion}

\begin{lem}
\label{lem:cancellation}
Let $g\in\mathcal U_3$, and let $H=\exp h$ and $K=\exp k_*$ be the
maps of Lemmas~\ref{prop:forward}
and~\ref{prop:final-normalization}.  Then
\begin{equation}
\label{eq:cancellation-identity}
 H\circ K=\Id_M .
\end{equation}
\end{lem}

\begin{proof}
By \eqref{eq:U3} and $\rho_3\leq\rho_2$, Lemma~\ref{prop:forward}
applies to $g$.  The bounds \eqref{eq:forward-conclusion} and
\eqref{eq:k-star}, together with \eqref{eq:U3} and
\eqref{eq:nl-radial-transport}, imply
\begin{equation}
\label{eq:reverse-closeness}
 \dist_\infty(K,\Id)=\norm{b_K}_\infty=\norm{k_*}_\infty<\rho_3,\qquad
 \norm h_\infty<\rho_3 .
\end{equation}
Consider the continuous field
$
 z:=h\circ K+b_K\in X_K .
$
  We have
$h\in\ran S_f=\ran B_{f,\Id}$ by
Lemma~\ref{prop:forward} and \eqref{eq:joint-S}; compatibility
\eqref{eq:joint-pullback} places $h\circ K$ in $\ran B_{g,K}$, and
the range normalization in \eqref{eq:reverse-semiconjugacy} places $b_K$
in the same linear
subspace. Hence $z\in\ran B_{g,K}$.

Let us prove that
\begin{equation}
\label{eq:cancellation-defect-bound}
 \norm{\Coh_{g,K}z}_\infty\leq\frac1{2L_S}\norm z_\infty .
\end{equation}
Fix $x\in M$.  Since $\mathcal G_g(h)=0$ and $f\circ K=K\circ g$, the
definition of $\mathcal G_g$ at the point $K(x)$ implies
$$
 \Delta^g_{K(x)}\bigl(h(K(x))\bigr)=h\bigl(f(K(x))\bigr)
 =h\bigl(K(g(x))\bigr).
$$
By \eqref{eq:nl-radial-transport}, we have $\exp_{K(x)}(-b_K(x))=x$.
Hence \eqref{eq:Delta-fiber} implies
$$
 \Delta^g_{K(x)}\bigl(-b_K(x)\bigr)
 =\log_{f(K(x))}g(x)
 =\log_{K(g(x))}g(x)=-b_K(g(x)).
$$
Since $f(K(x))=K(g(x))$, the transport in
\eqref{eq:joint-cohomological} is the identity.  Hence
$$
 (\Coh_{g,K}z)(x)
 =\Delta^g_{K(x)}\bigl(h(K(x))\bigr)-\Delta^g_{K(x)}\bigl(-b_K(x)\bigr)
  -Df(K(x))\bigl(h(K(x))+b_K(x)\bigr).
$$
By \eqref{eq:reverse-closeness} and $\rho_3\leq\rho_2$, estimate
\eqref{eq:Delta-remainder} applies at the base point $K(x)$ to the
vectors $h(K(x))$ and $-b_K(x)$.  With the choice
$\varepsilon=1/(2L_S)$ of Section~\ref{sec:forward}, it implies
\eqref{eq:cancellation-defect-bound}.

Since $z\in\ran B_{g,K}$, the range estimate
\eqref{eq:joint-range-estimate} implies
$$
 \norm z_\infty\leq L_S\norm{\Coh_{g,K}z}_\infty
 \leq\frac12\norm z_\infty .
$$
Thus $z=0$, that is, $h(K(x))=-b_K(x)=\log_{K(x)}x$ for every $x\in M$,
and
$$
 H(K(x))=\exp_{K(x)}h(K(x))=\exp_{K(x)}\log_{K(x)}x=x .
$$
This proves \eqref{eq:cancellation-identity}.
\end{proof}

\subsection{Completion of the conjugacy proof}
\label{sec:completion}

The identity $H\circ K=\Id_M$ implies that $K$ is injective. We use the following.

\begin{prop}[{\cite{ShubGlobal, BuragoBuragoIvanov}}]
\label{lem:onto}
Let $K:M\to M$ be continuous with $\dist_\infty(K,\Id)<r_0$.  Then $K$
is surjective.
\end{prop}

\begin{proof}[Proof of Theorem~\ref{thm:main}]
All constants and neighborhoods of
Sections~\ref{sec:joint-finite-trees}--\ref{sec:cancellation-completion}
are fixed in terms of $f$ and its
locally liftable generalized hyperbolic structure.  Denote
$
 M_0:=2L_S=4L_{\mathrm{tree}} .
$
This constant depends only on $d$, $a_*$ and the constants $C$
and $\lambda$ of the structure.
Fix $\varepsilon>0$.  Reducing $\mathcal U_3$ further to a
$C^1$-neighborhood $\mathcal U$ of $f$, we may assume that
$
 M_0\dist_\infty(f,g)<\varepsilon.
$
Let $g\in\mathcal U$, and let $H$ and $K$ be the continuous
semiconjugacies of Lemmas~\ref{prop:forward}
and~\ref{prop:final-normalization}.
They satisfy $g\circ H=H\circ f$ and $f\circ K=K\circ g$.  By
\eqref{eq:cancellation-identity}, $H\circ K=\Id_M$.  Hence $K$ is
injective.  By \eqref{eq:reverse-closeness},
$\dist_\infty(K,\Id)<\rho_3<r_0$, so
Proposition~\ref{lem:onto} implies that $K$ is surjective.  Since $M$ is
compact and Hausdorff, the continuous bijection $K$ is a homeomorphism
with inverse $H$, and
$$
 \dist_\infty(H,\Id)\leq2L_S\dist_\infty(f,g)
 =M_0\dist_\infty(f,g)<\varepsilon .
$$
This proves \eqref{eq:main-conclusion} and Theorem~\ref{thm:main}.
\end{proof}

\begin{remark}
\label{rem:what-is-used}
The conjugacy $H$ constructed in the proof of Theorem~\ref{thm:main}
depends Lipschitz continuously on $g$ in the uniform metric: for
$g_1,g_2\in\mathcal U_3$, the corresponding conjugacies satisfy
$$
 \dist_\infty(H_1,H_2)\leq8L_S\dist_\infty(g_1,g_2).
$$
Indeed, let $\mathcal Q_1,\mathcal Q_2$ be the contractions in the proof
of Lemma~\ref{prop:forward} for $g_1$ and $g_2$.  By
\eqref{eq:G-expansion}, \eqref{eq:joint-S} and (G2), the inequality
$
 \norm{\mathcal Q_1(h)-\mathcal Q_2(h)}_\infty
 \leq2L_S\dist_\infty(g_1,g_2)
$
holds for $h\in X(\rho_2)$.
Since $\mathcal Q_1$ is $1/2$-Lipschitz, the fixed points $h_i$ of
$\mathcal Q_i$ satisfy
$
 \norm{h_1-h_2}_\infty\leq4L_S\dist_\infty(g_1,g_2),
$
and (G2) implies the estimate for $H_i=\exp h_i$.
We do not assume expansivity or claim uniqueness of the conjugacy.
\end{remark}

\paragraph{Acknowledgement.}
The author thanks S. Yu. Pilyugin for stimulating discussions.

\paragraph{Funding.}
The work was supported by FAPESP grant 2023/07076-4 and the National Council for Scientific and
Technological Development (CNPq), through grants 404123/2023-6 and
403673/2025-9 and a Bolsa de Produtividade em Pesquisa do CNPq -- Nível C.

\paragraph{AI methodology.}
The author developed the overall proof strategy, the key notions and
central constructions.
ChatGPT (OpenAI) and Claude (Anthropic) were used primarily to
accelerate the writing process and literature overview.
Discussions with these tools also contributed ideas for individual
arguments and helped develop and verify details of the proofs.
ChatGPT generated the initial draft section by section following
the author's instructions.
Both tools were also used for editing.

The author wrote the Introduction and completely rewrote the
exposition of the main new arguments in Sections 5.5, 6-8, 11 and
extensively revised Sections 3, 9, 10, 12.
The author edited and verified the mathematical content of every
section. 

The author takes full responsibility for the content of the paper.

\end{document}